\documentclass[11pt]{article}
\usepackage[margin=1in]{geometry}
\usepackage[T1]{fontenc}
\usepackage{lmodern}
\usepackage{amsmath,amssymb,amsthm,mathtools,bm}
\IfFileExists{bbm.sty}{%
	\usepackage{bbm}\newcommand{\ind}{\mathbbm 1}}{%
	\newcommand{\ind}{\boldsymbol 1}}
\usepackage[numbers,square,sort&compress]{natbib}
\usepackage[hidelinks]{hyperref}
\usepackage{enumitem,microtype}
\usepackage{booktabs,multirow,array}
\usepackage{placeins}
\hypersetup{pdftitle={The extent of high excursion clusters of chi-square, t and F random fields: Kac-Rice laws and second-order approximations},pdfauthor={Dan Cheng}}
\numberwithin{equation}{section}
\setlist{itemsep=2pt,topsep=4pt,leftmargin=2em}
\newtheorem{theorem}{Theorem}[section]
\newtheorem{proposition}[theorem]{Proposition}
\newtheorem{lemma}[theorem]{Lemma}
\newtheorem{corollary}[theorem]{Corollary}
\theoremstyle{definition}
\newtheorem{definition}[theorem]{Definition}
\newtheorem{assumption}[theorem]{Assumption}
\theoremstyle{remark}
\newtheorem{remark}[theorem]{Remark}

\newcommand{\R}{\mathbb R}
\newcommand{\E}{\mathbb E}
\newcommand{\Q}{\mathbb Q}
\renewcommand{\P}{\mathbb P}
\newcommand{\Cov}{\operatorname{Cov}}
\newcommand{\Var}{\operatorname{Var}}
\newcommand{\tr}{\operatorname{tr}}
\newcommand{\N}{\mathcal{N}}
\DeclareMathOperator{\vech}{vech}
\newcommand{\one}{\ind}
\newcommand{\La}{\Lambda}
\newcommand{\la}{\lambda}
\newcommand{\De}{\Delta}
\newcommand{\Det}{\widetilde{\Delta}}
\newcommand{\Wt}{\widetilde{W}}
\newcommand{\Leb}{\operatorname{Leb}}
\newcommand{\St}{S^{\rm osc}}
\newcommand{\Vt}{V_{\rm osc}}
\newcommand{\cS}{\mathcal S}
\newcommand{\cSo}{\mathcal S_{\rm osc}}
\newcommand{\cSi}{\mathcal S_\infty}
\newcommand{\Pu}{\P_u^{t_0}}
\newcommand{\Eu}{\E_u^{t_0}}
\newcommand{\dto}{\xrightarrow{\;d\;}}
\newcommand{\Wish}{\mathcal{W}}
\newcommand{\Beta}{\mathrm{Beta}}
\newcommand{\Unif}{\mathrm{Unif}_{N-1}}
\newcommand{\Tf}{\mathcal T}
\newcommand{\pf}{\mathfrak p}
\newcommand{\ff}{\mathfrak f}
\newcommand{\cc}{\mathcal V}
\newcommand{\Gp}{G_\perp}
\newcommand{\Ba}{\mathbb B}
\newcommand{\Cu}{\mathcal C_u}
\newcommand{\pu}{\mathsf p_u}
\newcommand{\gN}{\mathfrak g_N}
\newcommand{\dK}{\mathfrak d}
\newcommand{\dett}{\operatorname{det}_2}
\newcommand{\cG}{\mathfrak G}
\newcommand{\Gc}{\mathfrak c}
\newcommand{\Gl}{\mathfrak c_{\rm law}}
\newcommand{\Gg}{\mathfrak c_{\rm geo}}
\newcommand{\rmax}{\rho^{\max}_u}
\title{The extent of high excursion clusters of $\chi^2$, $t$ and $F$ random fields: Kac--Rice laws and second-order approximations}
\author{Dan Cheng\thanks{School of Mathematical and Statistical Sciences, Arizona State University, Tempe, Arizona, USA. Email: \texttt{chengdan@asu.edu}.}}
\date{}
\begin{document}
	\maketitle
	
	\begin{abstract}
		We study the extent (Lebesgue measure) of high excursion clusters of $\chi^2$, $t$ and $F$ random fields, which are built pointwise from independent smooth Gaussian fields and can be nonstationary. The cluster of a local maximum above a high level $u$ is considered under the peak-conditional (Palm) distribution. We show that the cluster is convex and contains no other local maximum outside an event of small probability. For a suitable osculating ellipsoid at the peak, the Kac--Rice formula gives the exact law of its extent, called the Kac--Rice law. We prove that the Kac--Rice laws approximate the law of the true extent as $u\to\infty$, with explicit rates in the Kolmogorov distance. Further, we derive second-order approximations, whose errors are of smaller order if the sample paths are sufficiently smooth and, for $t$ and $F$ fields, the number of denominator degrees of freedom is sufficiently large. We also obtain rates for the calibrated limit laws of Friston et al.\ and Cao, which are used in practice and had been justified only heuristically. Simulations illustrate the theory and compare the approximations.
	\end{abstract}
	
	
	
	\section{Introduction}\label{sec:intro}
	
	Cluster extent inference thresholds a statistic map at a level $u$ and assesses the size of the connected components, or \emph{clusters}, of the excursion set \citep{Friston1994,Worsley1996}. The map is usually not Gaussian: it is a $\chi^2$, $t$ or $F$ map computed pointwise from independent smooth Gaussian fields, whose roughness typically varies in space. The distribution of the \emph{extent} (Lebesgue measure) of a single cluster of such a field is therefore a basic object, both in the geometry of random fields \citep{Adler1981,Adler2007,Azais2009} and in applications to brain imaging \citep{Hayasaka2003,Hayasaka2004}.
	
	The classical theory concerns the limit $u\to\infty$ for stationary fields. For Gaussian fields, the limit laws of the extent of a high excursion are due to \citet{Rice1958}, \citet{Kac1959}, \citet{Nosko1969,Nosko1987} and \citet{Adler1981}. \citet{Aronowich1986,Aronowich1988} treated $\chi^2$ processes and surfaces, and \citet{Cao1999} obtained the limit laws for $\chi^2$, $t$ and $F$ fields in any dimension, together with the curvature and the height distribution at high extrema. For practical use, \citet{Friston1994} for Gaussian fields and \citet{Cao1999} for $\chi^2$, $t$ and $F$ fields recommended correcting the mean of the limit law with the help of the expected Euler characteristic \citep{Worsley1994}; see also \citep{CaoWorsley2001,Hayasaka2003}. We call the corrected laws \emph{calibrated limit laws}. The limit laws are first-order statements for stationary fields without rates of convergence, their proofs use the representation of the field near the peak over the whole cluster without a detailed justification, and the calibrated laws rest on heuristics.
	
	For smooth Gaussian fields, stationary or not, \citet{CHS} developed a peak-based theory. Clusters and local maxima are closely linked: at a high level a cluster typically contains exactly one local maximum, so a cluster can be selected through its peak and studied under the \emph{peak-conditional}, or Palm, distribution given a local maximum at $t_0$ above $u$; see also \citep{Cheng2015} for the height of a local maximum. In \citep{CHS} three approximations are compared with the \emph{true law}, the peak-conditional law of the extent of the cluster, as $u\to\infty$: the exact law of the extent of the osculating ellipsoid at the peak, called the \emph{Kac--Rice law}, and the limit law have errors of order $u^{-2}$ with explicit leading terms, and a second-order approximation has error $O(u^{-3})$. The errors are measured in the Kolmogorov distance.
	
	The present paper develops the corresponding theory for $\chi^2$, $t$ and $F$ fields on $\R^N$. The structure of a high peak differs between the classes. For a $\chi^2$ field the vector of component values is large at $t_0$, and the cluster is, to leading order, that of a Gaussian field at level $\sqrt u$, with a diameter of order $u^{-1/2}$. For a $t$ field the peak is created by the denominator: all denominator components nearly vanish at $t_0$, the height of the peak is asymptotically Pareto, and the cluster has a diameter of order $u^{-1}$ and a shape governed by a random matrix, the gradient of the denominator. The probability that this matrix is nearly singular is only polynomially small in $u$, and it limits the attainable rates when the number $\nu$ of degrees of freedom is close to the dimension $N$; the exponent $\pf=(\nu-N+2)/2$ appears throughout. An $F$ field with one numerator degree of freedom is the square of a $t$ field, and general $F$ fields, whose peaks have the same structure, are treated in Section~\ref{sec:F}. Our main results are as follows; the rates are for $u\to\infty$ and for sufficiently smooth sample paths.
	
	\emph{1. Peak conditioning and localization.} The peak-conditional law is the Palm distribution of the point process of local maxima above $u$, and the limit of the conditional laws given a local maximum in a shrinking ball (Propositions~\ref{prop:palm} and~\ref{prop:palmcluster}). In the proof the critical points are represented as zeros of a Gaussian field on a larger parameter space, to which the classical Rice formula applies. Outside an event of peak-conditional probability $O(e^{-cu})$ for $\chi^2$ fields and $O(u^{-\pf})$ for $t$ fields, the cluster is convex and contains no other local maximum (Theorem~\ref{thm:local}).
	
	\emph{2. Kac--Rice laws and limit laws.} The extents of the osculating ellipsoids of $\sqrt Y$ for a $\chi^2$ field $Y$ and of $-1/\Tf^2$ for a $t$ field $\Tf$ have explicit laws for every $u>0$, the Kac--Rice laws, which can be evaluated by Monte Carlo (Theorem~\ref{thm:KR}). They and the limit laws of \citet{Cao1999}, which we extend to nonstationary fields, approximate the true laws with errors $O(u^{-1})$ for $\chi^2$ fields and $O(u^{-2})$ for $t$ fields with $\nu\ge N+2$ (Theorems~\ref{thm:chi2true} and~\ref{thm:Ftrue}, Corollaries~\ref{cor:chi2limit} and~\ref{cor:Flimit}). The leading constants are explicit, also for the calibrated limit laws (Corollaries~\ref{cor:lead}, \ref{cor:chi2cal} and~\ref{cor:Fcal}). 
	
	\emph{3. Second-order approximations.} The error of the limit law has two sources, the law of the height and curvature at the peak and the geometry of the cluster, which is not exactly an ellipsoid. Correcting both gives second-order approximations with errors $O(u^{-3/2})$ for $\chi^2$ fields and $O(u^{-3})$ for $t$ fields with $\nu\ge N+4$ (Theorems~\ref{thm:chi2true} and~\ref{thm:Ftrue}). For $\chi^2$ fields the second-order approximation has the closed form $\exp\{-v+Q(v)/u\}$ with a quadratic polynomial $Q$ in the standardized extent $v$, and it is also accurate in relative terms for small tail probabilities. For $t$ fields it is the limit law plus a correction of order $u^{-2}$, which is explicit for isotropic fields (Proposition~\ref{prop:explicit}).
	
	The paper is organized as follows. Section~\ref{sec:prelim} introduces the setting, and Section~\ref{sec:idea} studies the local structure at a high peak. Section~\ref{sec:general} contains the main results. Section~\ref{sec:conseq} treats the limit laws, the leading constants, the calibrated limit laws and $F$ fields. Section~\ref{sec:sim} gives a numerical illustration and Section~\ref{sec:disc} the conclusion. Appendix~\ref{sec:palmcluster} justifies peak conditioning, and Appendix~\ref{sec:proofs} contains the remaining proofs.
	
	\section{Preliminaries}\label{sec:prelim}
	
	\subsection{Setting and assumptions}\label{sec:setting}
	
	The gradient and Hessian of a random field $X$ are denoted by $\nabla X$ and $\nabla^2X$, and its second partial derivatives by $X_{ij}$. For a symmetric matrix $M$, $M\prec0$ ($M\succ0$) means that $M$ is negative (positive) definite, $|M|=|\det M|$, and $\la_{\min}(M)$ is the smallest eigenvalue. $\|\cdot\|$ is the Euclidean norm of a vector and the operator norm of a matrix, and $\|\cdot\|_{\rm F}$ the Frobenius norm. For a function $f$ of class $C^j$, possibly vector-valued, the $j$th derivative $\nabla^jf(t)$ is a symmetric $j$-linear form, whose arguments are written in square brackets. Its value $\nabla^jf(t)[\zeta^{\otimes j}]$ when all $j$ arguments are equal to a vector $\zeta$ is the $j$th derivative of $\varsigma\mapsto f(t+\varsigma\zeta)$ at $\varsigma=0$, and $\|\nabla^jf(t)\|=\sup_{\|e\|=1}\|\nabla^jf(t)[e^{\otimes j}]\|$. $\Ba(t,\varepsilon)$ and $\overline{\Ba}(t,\varepsilon)$ are the open and closed balls of radius $\varepsilon$ centred at $t$, $\omega_N=\pi^{N/2}/\Gamma(\frac N2+1)$ is the volume of the unit ball of $\R^N$, and $\Unif$ is the uniform probability measure on the sphere $\mathbb S^{N-1}$. We write $\phi_d$, $\phi_\La$ and $p_{\chi^2_d}$ for the densities of the laws $\N(0,I_d)$, $\N(0,\La)$ and $\chi^2_d$, $\Wish_N(d,\Sigma)$ for the Wishart law of $N\times N$ matrices with $d$ degrees of freedom and scale $\Sigma$, $E\sim\mathrm{Exp}(1)$ for a standard exponential variable, $(\cdot)_+$ for the positive part, and $\vech(M)$ for the vector of the entries $M_{ij}$, $i\le j$, of a symmetric matrix.
	
	$C$ and $c$ denote positive constants, which may change from line to line and do not depend on $u$, on the arguments of tail functions or on random variables, and $\iota$ is a small positive constant. The letters $e$ (a unit vector), $M$ (a symmetric matrix), $\varsigma$ (a real variable), $\varepsilon>0$ and $q$ (an exponent) have a local meaning. The arguments of tail functions are denoted by $v$ for the standardized extents \eqref{eq:V} of $\chi^2$ fields and by $s$ for all other extents. Rates and $O$-terms are for $u\to\infty$, with the field, $t_0$ and the numbers of degrees of freedom fixed. The \emph{Kolmogorov distance} between two laws on $[0,\infty]$ is the supremum over $s\ge0$ of the absolute difference of their tail functions, that is, of the probabilities of exceeding $s$; we use the same term when a tail function is replaced by an approximation.
	
	For $t$ fields $Z_0$, $z_0$, $G_0$ and $\De_0$ refer to the numerator, and for $F$ fields (Section~\ref{sec:F} and Appendix~\ref{sec:proofs-F}) a prime marks the numerator. Otherwise $t'$ is a second point, and a prime on a function denotes its derivative. A hat marks quantities in rotated coordinates of the component index, and a tilde marks whitened quantities, that is, those in coordinates in which the gradient of a component field at the peak has covariance $I_N$. The subscript $[j]$ denotes the homogeneous part of degree $j$ of a Taylor expansion, and the label ${\rm osc}$ refers to the osculating ellipsoid. Quantities with the same role for the two classes of fields, such as $\widehat G$, $\Wt$, $K$, $\Omega_u$ and $\mathcal L_u$, are denoted by the same letter and defined separately for each class.
	
	\begin{assumption}[Nondegeneracy]\label{ass:basic}
		$Z=(Z_1,\dots,Z_n)$ consists of independent copies of a centred Gaussian field $X=\{X(t),\,t\in T\}$ on an open set $T\subset\R^N$ with $\Var X(t)=1$ for all $t\in T$, and:
		\begin{enumerate}[label=(\roman*),leftmargin=2em]
			\item (local) for every $t\in T$, the Gaussian vector formed by $X(t)$, $\nabla X(t)$ and $X_{ij}(t)$, $1\le i\le j\le N$, is nondegenerate;
			\item (global) for all $t\ne t'$ in $T$, the Gaussian vector formed by these variables at $t$ and at $t'$ is nondegenerate.
		\end{enumerate}
	\end{assumption}
	
	\begin{assumption}[Smoothness]\label{ass:smooth}
		The sample paths of $X$ are almost surely of class $C^2$ on $T$, and there is $\eta\in(0,1]$ such that for every compact $\mathcal K\subset T$ there is a constant $C_{\mathcal K}$ with
		\[
		\E\big[\big(X_{ij}(t)-X_{ij}(t')\big)^2\big]\le C_{\mathcal K}\|t-t'\|^{2\eta},\qquad t,t'\in\mathcal K,\ 1\le i\le j\le N.
		\]
	\end{assumption}
	
	Assumption~\ref{ass:smooth} holds with $\eta=1$ when the sample paths of $X$ are of class $C^3$. Results that use expansions of higher order assume, in addition, that the sample paths of $X$ are of class $C^4$ or $C^5$; we then say that the field has $C^4$ or $C^5$ paths. When the paths are of class $C^j$, the covariances of the derivatives of $X$ of order at most $j$ are continuous on $T\times T$, and the suprema over compact sets of these derivatives have Gaussian tails by Fernique's theorem. Unless stated otherwise, no stationarity is assumed.
	
	We write $r(t,t')=\E[X(t)X(t')]$ and $\La(t)=\Cov(\nabla X(t))$, which is positive definite, and $\La=\La(t_0)$ at the fixed location $t_0$. Differentiating $\E[X(t)^2]\equiv1$ twice gives $\E[X(t)\nabla X(t)]=0$ and $\E[X(t)\nabla^2X(t)]=-\La(t)$. Hence, by Gaussian regression,
	\begin{equation}\label{eq:hessrep}
		\nabla^2X(t)=-X(t)\La(t)+\Xi_t[\nabla X(t)]+\De(t),
	\end{equation}
	where $\Xi_t$ is a deterministic linear map, with $\Xi_t=0$ for stationary fields, and the \emph{Hessian fluctuation} $\De(t)$ is a centred Gaussian symmetric matrix independent of $(X(t),\nabla X(t))$, with covariance $\Sigma_\De(t)=\Cov(\nabla^2X(t)\mid X(t),\nabla X(t))$. We write $\Det$ for a random matrix with the law of $\La^{-1/2}\De(t_0)\La^{-1/2}$, the \emph{whitened} fluctuation, and
	\[
	\sigma^2=\Var(\tr\Det),\qquad\tau^2=\E\tr(\Det^2).
	\]
	For stationary fields $\tau^2=\sigma^2+N(N-1)$, because the fourth derivatives of the covariance function are symmetric in their indices, and for every \emph{squared exponential covariance} $r(t,t')=e^{-c\|t-t'\|^2}$, $c>0$, one has $\sigma^2=2N$ and $\tau^2=N(N+1)$.
	
	We consider two classes of fields built from $Z$:
	\begin{enumerate}[label=(\roman*),leftmargin=2em]
		\item the $\chi^2$ field with $n$ degrees of freedom, $Y(t)=\sum_{i=1}^nZ_i(t)^2$;
		\item the $t$ field with $\nu$ degrees of freedom, $\Tf(t)=Z_0(t)/(\|D(t)\|^2/\nu)^{1/2}$ with $D=(Z_1,\dots,Z_\nu)$, where the components are indexed by $0,1,\dots,\nu$ instead of $1,\dots,n$, so $n=\nu+1$.
	\end{enumerate}
	The $F$ field with $(k,m)$ degrees of freedom is treated in Section~\ref{sec:F}. The denominator of a $t$ field vanishes on the common zero set of $\nu$ independent smooth Gaussian fields. By Bulinskaya's lemma \citep[Proposition 6.11]{Azais2009} this set is almost surely empty when $\nu>N$. We therefore assume $\nu>N$ for $t$ fields throughout; then $\Tf$ has $C^2$ paths. The rates for $t$ fields involve the exponent
	\begin{equation}\label{eq:pf}
		\pf=\frac{\nu-N+2}2\ge\frac32 .
	\end{equation}
	
	In definitions and statements that concern both classes, $Y$ denotes either of the two fields; in statements about $\chi^2$ fields it is the $\chi^2$ field. For $u>0$ and $t_0\in T$ with $Y(t_0)\ge u$, the \emph{cluster} $\Cu(t_0)$ is the connected component of the excursion set $\{t\in T:Y(t)\ge u\}$ containing $t_0$, and its \emph{extent} is
	\begin{equation}\label{eq:S}
		S_u(t_0)=\Leb\big(\Cu(t_0)\big)\in[0,\infty].
	\end{equation}
	The value $\infty$ is possible on unbounded domains; by Theorem~\ref{thm:local} it has small peak-conditional probability. The extent is a random variable. Indeed, with full peak-conditional probability $u$ is a regular value of $Y$ (proof of Proposition~\ref{prop:palmcluster}), and then $\Cu(t_0)$ has the same volume as the connected component of the open set $\{Y>u\}$ that contains $t_0$. This volume is a lower semicontinuous, hence Borel measurable, function of $t_0$ and of the path $t\mapsto Y(t)$ with respect to uniform convergence on compact sets, because every compact connected subset of this component remains in $\{Y>u\}$ under small uniform perturbations of the path.
	
	As for Gaussian fields, a cluster whose closure is a compact subset of $T$ contains at least one local maximum, its highest point, and by Theorem~\ref{thm:local} the cluster of a local maximum at a high level contains no other local maximum, except on an event of small probability. We therefore study a cluster through its peak.
	
	\subsection{The peak-conditional law}\label{sec:palm}
	
	Each field is $Y=g(Z)$ for a smooth function $g$ on an open subset of $\R^n$: $g(z)=\|z\|^2$ for $\chi^2$ fields and $g(z)=\sqrt\nu\,z_0/\|z_D\|$ with $z=(z_0,z_D)\in\R\times\R^\nu$ for $t$ fields. Writing $\mathbf G=\nabla Z(t_0)\in\R^{n\times N}$, with rows $\nabla Z_i(t_0)^\top$,
	\begin{equation}\label{eq:chainrule}
		\nabla Y(t_0)=\mathbf G^\top\nabla g(Z(t_0)),\qquad
		\nabla^2Y(t_0)=\mathbf G^\top\nabla^2 g(Z(t_0))\,\mathbf G+\sum_{i=1}^n\partial_ig(Z(t_0))\,\nabla^2Z_i(t_0).
	\end{equation}
	
	\begin{lemma}\label{lem:gradient}
		Let Assumptions~\ref{ass:basic}(i) and~\ref{ass:smooth} hold, let $z$ be such that $\nabla g(z)\ne0$, and let $e=\nabla g(z)/\|\nabla g(z)\|$. Conditionally on $Z(t_0)=z$, the rows of $\mathbf G$ are i.i.d.\ $\N(0,\La)$; the vector $\mathbf G^\top e\sim\N(0,\La)$ is independent of $(I_n-ee^\top)\mathbf G$; $\nabla Y(t_0)=\|\nabla g(z)\|\,\mathbf G^\top e$; and the conditional density of $\nabla Y(t_0)$ at $0$ is $(2\pi)^{-N/2}|\La|^{-1/2}\|\nabla g(z)\|^{-N}$.
	\end{lemma}
	
	\begin{proof}
		Since $X(t_0)$ and $\nabla X(t_0)$ are uncorrelated, the rows of $\mathbf G$ are i.i.d.\ $\N(0,\La)$ given $Z(t_0)$. An orthogonal change of basis in $\R^n$ with first vector $e$ maps $\mathbf G$ to a matrix with the same law, whose first row is $(\mathbf G^\top e)^\top$. The remaining statements follow from \eqref{eq:chainrule}.
	\end{proof}
	
	The event that $t_0$ is a local maximum has probability zero, and conditioning on it must be defined through a limit. As in \citep{CHS}, the Kac--Rice formula suggests the following definition. The Kac--Rice weight $|\nabla^2Y(t_0)|$ is accompanied here by the factor $\|\nabla g\|^{-N}$, which is, up to a constant, the density at zero of the gradient given the component values.
	
	\begin{definition}\label{def:palm}
		Let $\E[\,\cdot\mid\nabla Y(t_0)=0]$ denote expectation under the law in which $Z(t_0)$ has its Gaussian law and, given $Z(t_0)=z$, the whole field $Z$ has its Gaussian regression law given $\mathbf G^\top e=0$, with $e$ as in Lemma~\ref{lem:gradient}. For $u>0$ and bounded measurable functionals $\Upsilon$ of $Z$, set
		\begin{equation}\label{eq:palm}
			\Eu[\Upsilon(Z)]=\frac{\E\big[\,\|\nabla g(Z(t_0))\|^{-N}\,|\nabla^2Y(t_0)|\,\one\{Y(t_0)>u,\ \nabla^2Y(t_0)\prec0\}\,\Upsilon(Z)\;\big|\;\nabla Y(t_0)=0\big]}{\E\big[\,\|\nabla g(Z(t_0))\|^{-N}\,|\nabla^2Y(t_0)|\,\one\{Y(t_0)>u,\ \nabla^2Y(t_0)\prec0\}\;\big|\;\nabla Y(t_0)=0\big]},
		\end{equation}
		and let $\Pu$ be the corresponding probability measure, the \emph{peak-conditional} or \emph{Palm} distribution at $t_0$ above level $u$. We write
		\begin{equation}\label{eq:intensity}
			\begin{split}
				\rmax(t_0)=(2\pi)^{-N/2}|\La(t_0)|^{-1/2}\;\E\big[\,&\|\nabla g(Z(t_0))\|^{-N}\,|\nabla^2Y(t_0)|\\
				&\times\one\{Y(t_0)>u,\ \nabla^2Y(t_0)\prec0\}\;\big|\;\nabla Y(t_0)=0\big].
			\end{split}
		\end{equation}
	\end{definition}
	
	The denominator of \eqref{eq:palm} is positive and finite for all $u>0$ by Lemmas~\ref{lem:chi2dec} and~\ref{lem:tFpalm} below. For $g(z)=z$ the definition reduces to the one for Gaussian fields. The next proposition justifies the name and the interpretation of $\Pu$ as ``the law of $Z$ given that $t_0$ is a local maximum of $Y$ with height above $u$''. For $\varepsilon>0$ with $\overline{\Ba}(t_0,\varepsilon)\subset T$ let
	\[
	\mathcal M_u(\varepsilon)=\big\{t\in\Ba(t_0,\varepsilon):\nabla Y(t)=0,\ \nabla^2Y(t)\prec0,\ Y(t)>u\big\}
	\]
	be the set of local maxima of $Y$ in $\Ba(t_0,\varepsilon)$ above $u$.
	
	\begin{proposition}\label{prop:palm}
		Let Assumptions~\ref{ass:basic} and~\ref{ass:smooth} hold, let $Y$ be a $\chi^2$ field or a $t_\nu$ field with $\nu>N$, and let $u>0$.
		\begin{enumerate}[label=(\roman*),leftmargin=2em]
			\item $\rmax$ is continuous on $T$, and for every compact $\mathcal K\subset T$ and every bounded Borel function $\Upsilon(t,Z)\ge0$ of the location and the path,
			\begin{equation}\label{eq:campbell}
				\E\sum_{t\in\mathcal K:\ \nabla Y(t)=0,\ \nabla^2Y(t)\prec0,\ Y(t)>u}\Upsilon(t,Z)=\int_{\mathcal K}\rmax(t)\,\E_u^{t}[\Upsilon(t,Z)]\,dt .
			\end{equation}
			\item Let $t_0\in T$ and let $\mathcal O\subset\R\times\R^{N(N+1)/2}$ be an open set whose boundary has Lebesgue measure zero. Then
			\begin{equation}\label{eq:palmlim}
				\lim_{\varepsilon\to0}\P\big(\exists\,t\in\mathcal M_u(\varepsilon):(Y(t),\vech\nabla^2Y(t))\in\mathcal O\;\big|\;\mathcal M_u(\varepsilon)\ne\emptyset\big)=\Pu\big((Y(t_0),\vech\nabla^2Y(t_0))\in\mathcal O\big),
			\end{equation}
			and $\P(\#\mathcal M_u(\varepsilon)\ge2\mid\mathcal M_u(\varepsilon)\ne\emptyset)\to0$ as $\varepsilon\to0$.
		\end{enumerate}
	\end{proposition}
	
	By \eqref{eq:campbell}, $\rmax$ is the intensity of the point process of local maxima above $u$ and $\P_u^{t}$ its Palm distribution, in the version that is continuous in $t$. The proof is given in Appendix~\ref{sec:palmcluster}, where \eqref{eq:palmlim} is also extended to the cluster extent (Proposition~\ref{prop:palmcluster}) and where the peak-conditional law is compared with the law of a cluster that is counted once (Proposition~\ref{prop:cluster}).
	
	\section{Local structure at a high peak and the osculating ellipsoid}\label{sec:idea}
	
	As in the Gaussian case, the cluster of a high local maximum is approximated by an ellipsoid whose extent is an explicit function of the values, gradients and Hessians of the components at the peak, and the Kac--Rice formula gives the exact law of this extent. Two features are new. First, the clusters of $Y$ are unchanged when $Y$ is replaced by an increasing function of $Y$, but osculating ellipsoids are not, so the transformation has to be chosen. Second, the peak-conditional law of the jet at the peak involves the gradients of the components, which do not vanish at a critical point of $Y$.
	
	\subsection{The components near a peak}\label{sec:decomp}
	
	Write $\varrho(t)=r(t_0+t,t_0)$. Gaussian regression of $X(t_0+t)$ on the \emph{jet} $(X(t_0),\nabla X(t_0),\De(t_0))$ gives the classical decomposition into a conditional mean and an independent residual, the Slepian model \citep{Kac1959}.
	
	\begin{lemma}[Decomposition at a point]\label{lem:slepdec}
		Let Assumptions~\ref{ass:basic} and~\ref{ass:smooth} hold and fix $t_0\in T$. Then, for $t_0+t\in T$,
		\begin{equation}\label{eq:slepdec}
			X(t_0+t)=X(t_0)\,\varrho(t)+\varrho_1(t)^\top\nabla X(t_0)+\varrho_2(t)[\De(t_0)]+X^\circ(t),
		\end{equation}
		where $\varrho_1(t)\in\R^N$ and the linear map $\varrho_2(t)$ from symmetric matrices to $\R$ are deterministic, $X^\circ$ is a centred Gaussian field independent of the jet, and
		\begin{gather*}
			\varrho(0)=1,\quad\nabla\varrho(0)=0,\quad\nabla^2\varrho(0)=-\La,\qquad\varrho_1(0)=0,\quad\nabla\varrho_1(0)=I_N,\\
			\varrho_2(0)=0,\quad\nabla\varrho_2(0)=0,\quad\nabla^2\varrho_2(0)[M]=M\ \text{ for symmetric }M,
		\end{gather*}
		and $X^\circ$, $\nabla X^\circ$ and $\nabla^2X^\circ$ vanish at $0$. The functions $\varrho$, $\varrho_1$ and $\varrho_2$ are of class $C^2$ with locally H\"older continuous second derivatives of order $\eta$, and of class $C^j$ if the paths of $X$ are of class $C^j$; $X^\circ$ satisfies the condition of Assumption~\ref{ass:smooth}, and has $C^j$ paths if $X$ has. For stationary fields $\varrho$ and $\varrho_2$ are even and $\varrho_1=-\La^{-1}\nabla\varrho$ is odd. Under $\Pu$, the residuals $Z_1^\circ,\dots,Z_n^\circ$ of the components are independent copies of $X^\circ$, independent of the jets of $Z_1,\dots,Z_n$.
	\end{lemma}
	
	\begin{proof}
		The coefficient of $X(t_0)$ is $\varrho(t)$ because $\nabla X(t_0)$ and $\De(t_0)$ are uncorrelated with $X(t_0)$. The values of the coefficients at $0$ follow by differentiating \eqref{eq:slepdec} at $t=0$ and using \eqref{eq:hessrep}; the second derivative $\nabla^2\varrho_1(0)$ is given by $\Xi_{t_0}$. The coefficients are linear combinations of covariances between $X(t_0+t)$ and the jet, which gives their regularity by the Cauchy--Schwarz inequality; for stationary fields the covariances of $X(t_0+t)$ with $X(t_0)$ and $\nabla^2X(t_0)$ are even in $t$ and that with $\nabla X(t_0)$ is $-\nabla\varrho(t)$. Finally, the conditioning on $\mathbf G^\top e=0$ and the weight in \eqref{eq:palm} are functions of the jets, so they do not change the conditional law of the residuals given the jets.
	\end{proof}
	
	We next describe the law of the jets at a peak for the two classes.
	
	\emph{$\chi^2$ fields.} Let $x=\sqrt{Y(t_0)}=\|Z(t_0)\|$, and let
	\begin{equation}\label{eq:y}
		y=\sqrt u\,\big(\sqrt{Y(t_0)}-\sqrt u\big),\qquad\text{so that }x=\sqrt u\,\Big(1+\frac yu\Big),
	\end{equation}
	be the scaled overshoot of the $\chi$ field $\sqrt Y$ above $\sqrt u$. Let $\mathbf R$ be an orthogonal $n\times n$ matrix, a measurable function of $Z(t_0)$, with $\mathbf RZ(t_0)=x\,\mathbf e_1$, where $\mathbf e_1$ is the first unit vector of $\R^n$, and let $\widehat X(t)=\mathbf RZ(t_0+t)$. Since $\|\widehat X\|=\|Z(t_0+\cdot)\|$, the cluster $\Cu(t_0)$ is the translate by $t_0$ of the cluster of $\|\widehat X\|$ above $\sqrt u$ containing $0$.
	
	\begin{lemma}\label{lem:chi2dec}
		Let $Y$ be a $\chi^2_n$ field and let Assumptions~\ref{ass:basic} and~\ref{ass:smooth} hold. Under $\Pu$, for $t_0+t\in T$,
		\[
		\widehat X_1(t)=x\,\varrho(t)+\varrho_2(t)[\widehat\De_1]+\widehat X_1^\circ(t),\qquad
		\widehat X_j(t)=\varrho_1(t)^\top\widehat G_j+\varrho_2(t)[\widehat\De_j]+\widehat X_j^\circ(t),\quad 2\le j\le n .
		\]
		Let $\widehat G\in\R^{(n-1)\times N}$ be the matrix with rows $\widehat G_j^\top$, $2\le j\le n$, $\Wt=\La^{-1/2}\widehat G^\top\widehat G\La^{-1/2}$ ($\Wt=0$ if $n=1$), and for $\chi^2$ fields take $\Det=\La^{-1/2}\widehat\De_1\La^{-1/2}$, which under the reference measure below has the law introduced in Section~\ref{sec:setting}. Then
		\begin{equation}\label{eq:chi2hess}
			-\nabla^2\sqrt Y(t_0)=\sqrt u\,\La^{1/2}H_u\La^{1/2},\qquad H_u=\Big(1+\frac yu\Big)I_N-\frac{\Det}{\sqrt u}-\frac{\Wt}{u+y},
		\end{equation}
		and under $\Pu$ the variables $(y,\widehat\De_1,\widehat G)$ have density proportional to
		\begin{equation}\label{eq:chi2palm}
			\Big(1+\frac yu\Big)^{n-1}e^{-y-y^2/(2u)}\,\det(H_u)\,\one\{H_u\succ0\},\qquad y>0,
		\end{equation}
		with respect to the product measure $dy\otimes\N(0,\Sigma_\De)\otimes\N(0,\La)^{\otimes(n-1)}$; in particular $\Wt\sim\Wish_N(n-1,I_N)$ under the reference measure. The matrices $\widehat\De_2,\dots,\widehat\De_n$ are i.i.d.\ $\N(0,\Sigma_\De)$, the components of $\widehat X^\circ$ are i.i.d.\ copies of $X^\circ$, and $(y,\widehat\De_1,\widehat G)$, $(\widehat\De_j)_{j\ge2}$ and $\widehat X^\circ$ are independent.
	\end{lemma}
	
	The $n-1$ gradients orthogonal to $Z(t_0)$ are unconstrained at a critical point and flatten the peak through the Wishart term of $H_u$. This term is of order $u^{-1}$, so to first order $\sqrt Y$ behaves near its peak like a Gaussian field at level $\sqrt u$. Compared with the Gaussian case, the Palm density contains the additional factor $(1+y/u)^{n-1}$, from the density of the $\chi$ distribution.
	
	\emph{$t$ fields.} For the numerator write $z_0=Z_0(t_0)$, $A=z_0^2$ and $G_0=\nabla Z_0(t_0)\in\R^N$, and for the denominator $G=\nabla D(t_0)\in\R^{\nu\times N}$. Let $\De_0$ and $\De_j$, $1\le j\le\nu$, be the Hessian fluctuations of $Z_0$ and $D_j=Z_j$ at $t_0$, and set
	\begin{equation}\label{eq:scaled}
		D(t_0)=\frac\alpha u,\qquad B=1-\Big(\frac u{\Tf(t_0)}\Big)^2=1-\frac{\|\alpha\|^2}{\nu A},\qquad\gamma=\frac{G_0}{z_0}.
	\end{equation}
	Thus $\gamma$ is the gradient of $\log Z_0$ at $t_0$, and if $z_0>0$, then $\Tf(t_0)=u(\nu A)^{1/2}/\|\alpha\|>u$ if and only if $\|\alpha\|^2<\nu A$, that is, $B\in(0,1]$. Let $\Gp=(I_\nu-\alpha\alpha^\top/\|\alpha\|^2)G$, let $\widehat G\in\R^{(\nu-1)\times N}$ be its coordinate matrix in an orthonormal basis of $\alpha^\perp$, chosen measurably in $\alpha$, and let $W=\widehat G^\top\widehat G=\Gp^\top\Gp$.
	
	\begin{lemma}\label{lem:tFpalm}
		Let $\Tf$ be a $t_\nu$ field with $\nu>N$ and let Assumptions~\ref{ass:basic} and~\ref{ass:smooth} hold. At a critical point $t_0$ of $\Tf$ with $z_0>0$, $G=\Gp+u^{-1}\alpha\gamma^\top$ and $\nabla^2(1/\Tf^2)(t_0)=\frac2{\nu A}M_u$ with
		\begin{equation}\label{eq:Mw}
			M_u=W+\frac{J_1}u+\frac{J_2}{u^2},\qquad J_1=\sum_{j=1}^\nu\alpha_j\De_j,\qquad J_2=-\frac{\|\alpha\|^2}{z_0}\De_0 .
		\end{equation}
		Under $\Pu$, the variables $\vartheta=(z_0,\alpha,\widehat G,G_0,\De_0,\dots,\De_\nu)$ have density proportional to
		\begin{equation}\label{eq:qw}
			\pu(\vartheta)=\phi_1(z_0)\,\|\alpha\|^{-N}\one\{z_0>0,\,\|\alpha\|^2<\nu A\}\,\exp\Big\{-\frac{\|\alpha\|^2}{2u^2}\big(1+\gamma^\top\La^{-1}\gamma\big)\Big\}\det(M_u)\,\one\{M_u\succ0\}
		\end{equation}
		with respect to $\mu$, the product of Lebesgue measure in $(z_0,\alpha)$ and of the unconditional Gaussian laws of the other variables; under $\mu$ the rows of $\widehat G$ and the vector $G_0$ are i.i.d.\ $\N(0,\La)$.
	\end{lemma}
	
	At a high peak $\|D(t_0)\|=\|\alpha\|/u$ is of order $u^{-1}$, while $z_0$, $G$, $G_0$ and the fluctuations are of order one. The peak is thus created by a simultaneous near-zero of the $\nu$ denominator components, and its curvature is governed by $W$, the Gram matrix of the denominator gradients. The proofs of Lemmas~\ref{lem:chi2dec} and~\ref{lem:tFpalm} are given in Appendix~\ref{sec:proofs-idea}.
	
	\subsection{The osculating ellipsoid and its Kac--Rice law}\label{sec:oscKR}
	
	The clusters of $Y$ above $u$ are the clusters of $\Psi=h(Y)$ above $h(u)$ for every increasing function $h$. We use
	\begin{equation}\label{eq:Psi}
		\Psi=\sqrt Y\ \text{ for $\chi^2$ fields},\qquad\Psi=-\frac1{\Tf^2}\ \text{ for $t$ fields},
	\end{equation}
	where in the second case $\Psi$ is considered on $\{\Tf>0\}$. The first choice makes the field nearly Gaussian (Lemma~\ref{lem:chi2dec}). For the second, if the numerator is frozen at its value at $t_0$ and $D$ is linearized, then $1/\Tf(t)^2$ becomes the quadratic function $\|D(t_0)+G(t-t_0)\|^2/(\nu A)$; its limit appears in \citet[Theorem 3.4]{Cao1999}, who also observed that at high levels the reciprocal of an $F$ field, and hence that of the square of a $t$ field, is locally quadratic (his Theorem 3.5(a) and the comments following it).
	
	At a local maximum $t_0$ with $Y(t_0)>u$ and $\nabla^2Y(t_0)\prec0$, also $\nabla^2\Psi(t_0)\prec0$, and replacing $\Psi$ by its second-order Taylor polynomial replaces the cluster by the \emph{osculating ellipsoid}
	\begin{equation}\label{eq:ellipsoid}
		\mathcal E_u(t_0)=\Big\{t\in\R^N:-\tfrac12(t-t_0)^\top\nabla^2\Psi(t_0)(t-t_0)\le\Psi(t_0)-h(u)\Big\},
	\end{equation}
	whose volume is the \emph{osculating extent}
	\begin{equation}\label{eq:St}
		\St_u(t_0)=\frac{\omega_N\big(2(\Psi(t_0)-h(u))\big)^{N/2}}{|\nabla^2\Psi(t_0)|^{1/2}} .
	\end{equation}
	By \eqref{eq:chi2hess}, and by Lemma~\ref{lem:tFpalm} and $u^{-2}-\Tf(t_0)^{-2}=B/u^2$, for $\chi^2$ fields and for $t$ fields respectively,
	\begin{equation}\label{eq:Stexpl}
		\St_u(t_0)=\frac{\omega_N(2y)^{N/2}}{u^{N/2}\,|\La|^{1/2}\det(H_u)^{1/2}},\qquad
		\St_u(t_0)=\frac{\omega_N(\nu AB)^{N/2}}{u^N\det(M_u)^{1/2}} .
	\end{equation}
	The choice of $\Psi$ matters. Since $\nabla^2h(Y)=h'(Y)\nabla^2Y$ at a critical point, \eqref{eq:St} with $\Psi=\Tf$ gives $\{2/(\varsigma(\varsigma+1))\}^{N/2}\,\St_u(t_0)$ with $\varsigma=\Tf(t_0)/u>1$. This factor does not tend to one as $u\to\infty$, because $\varsigma$ has a Pareto limit law (Theorem~\ref{thm:peaklimit}), so the ellipsoid of $\Tf$ itself does not give the correct limit law. For $\chi^2$ fields the corresponding factor for $\Psi=Y$, $\{(\sqrt{Y(t_0)}+\sqrt u)/(2\sqrt{Y(t_0)})\}^{N/2}$, tends to one.
	
	The peak-conditional law of $\St_u(t_0)$ is called the \emph{Kac--Rice law}. It depends on the location only through $\La(t_0)$ and $\Sigma_\De(t_0)$. The following theorem gives it in a form suited to computation; we use whitened coordinates, in which $\La=I_N$.
	
	\begin{theorem}\label{thm:KR}
		Let Assumptions~\ref{ass:basic} and~\ref{ass:smooth} hold and let $s>0$. In the numerators below the integrand is defined to be zero off $\{H_u\succ0\}$ and $\{M_u\succ0\}$, respectively, where the determinant under the square root may be negative.
		\begin{enumerate}[label=(\roman*),leftmargin=2em]
			\item For a $\chi^2_n$ field, let $y\sim\mathrm{Exp}(1)$, $\Det$ and $\Wt\sim\Wish_N(n-1,I_N)$ be independent, let $H_u$ be as in \eqref{eq:chi2hess} and $\Omega_u=(1+y/u)^{n-1}e^{-y^2/(2u)}\det(H_u)\one\{H_u\succ0\}$. Then
			\[
			\Pu\big(\St_u(t_0)>s\big)=\frac{\E\big[\Omega_u\,\one\{\omega_N(2y)^{N/2}>s\,u^{N/2}|\La|^{1/2}\det(H_u)^{1/2}\}\big]}{\E[\Omega_u]} .
			\]
			\item For a $t_\nu$ field, let the following variables be independent: $A\sim\chi^2_{\nu+1-N}$, $B\sim\Beta(1,\frac{\nu-N}2)$, $W\sim\Wish_N(\nu-1,I_N)$, $G_0\sim\N(0,I_N)$, and $\Det_0$, $\Det_1$ with the law of $\Det$. Let $\|\alpha\|^2=\nu A(1-B)$, let $M_u$ be given by \eqref{eq:Mw} with $J_1=\|\alpha\|\Det_1$ and $J_2=-A^{-1/2}\|\alpha\|^2\Det_0$, and let $\Omega_u=\exp\{-\frac{\|\alpha\|^2}{2u^2}(1+A^{-1}\|G_0\|^2)\}\det(M_u)\one\{M_u\succ0\}$. Then
			\[
			\Pu\big(\St_u(t_0)>s\big)=\frac{\E\big[\Omega_u\,\one\{\omega_N(\nu AB)^{N/2}>s\,u^N|\La|^{1/2}\det(M_u)^{1/2}\}\big]}{\E[\Omega_u]} .
			\]
		\end{enumerate}
	\end{theorem}
	
	\begin{proof}
		(i) is Lemma~\ref{lem:chi2dec} and \eqref{eq:Stexpl}. For (ii), replace $X(t)$ by $X(t_0+\La^{-1/2}(t-t_0))$, which makes $\La=I_N$ and multiplies extents by $|\La|^{1/2}$. The density $\phi_1(z_0)\|\alpha\|^{-N}\one\{z_0>0,\|\alpha\|^2<\nu A\}$ in \eqref{eq:qw} gives, in polar coordinates, a uniform direction of $\alpha$, $\|\alpha\|^2/(\nu A)\sim\Beta(\frac{\nu-N}2,1)$, that is, $B\sim\Beta(1,\frac{\nu-N}2)$, and the density of $A=z_0^2$ is proportional to $p_{\chi^2_1}(A)A^{(\nu-N)/2}\propto p_{\chi^2_{\nu+1-N}}(A)$; these variables are independent. Given $\alpha$, $\sum_j\alpha_j\De_j$ has the law of $\|\alpha\|\Det_1$. The remaining factors of \eqref{eq:qw} are $\Omega_u$.
	\end{proof}
	
	The Kac--Rice laws retain, at every finite level, the exact law of the height of the peak and of the curvature, including the random fluctuations of the Hessians. They are evaluated by Monte Carlo: draw the variables of Theorem~\ref{thm:KR} independently, give draws for which $H_u$ or $M_u$ is not positive definite the weight zero before any square root is evaluated, and replace the two expectations by sample means. The weights $\Omega_u$ have finite moments of every order, and the laws of the variables do not depend on $u$, so one set of draws can be used for all levels. By Proposition~\ref{prop:palm}, $\Pu(\St_u(t_0)>s)$ is the limit of the probability that a local maximum above $u$ in a small neighbourhood of $t_0$ has osculating extent exceeding $s$, given that such a local maximum exists.
	
	\subsection{Localization}\label{sec:local}
	
	For $c>0$ let $\mathcal E_u^{(c)}(t_0)=\{t_0+c(t-t_0):t\in\mathcal E_u(t_0)\}$ be the concentric ellipsoid with axes multiplied by $c$.
	
	\begin{theorem}[Localization]\label{thm:local}
		Let Assumptions~\ref{ass:basic} and~\ref{ass:smooth} hold and fix $t_0\in T$.
		\begin{enumerate}[label=(\roman*),leftmargin=2em]
			\item For a $\chi^2_n$ field there are $R_1>0$ with $\overline{\Ba}(t_0,2R_1)\subset T$ and $c>0$ such that the event
			\[
			\mathcal L_u=\big\{\nabla^2Y(t)\prec0\text{ for }\|t-t_0\|\le2R_1,\quad Y(t)<u\text{ for }R_1\le\|t-t_0\|\le2R_1\big\}
			\]
			satisfies $\Pu(\mathcal L_u^c)=O(e^{-cu})$ as $u\to\infty$, and on $\mathcal L_u$ the cluster $\Cu(t_0)$ is contained in $\Ba(t_0,R_1)$.
			\item For a $t_\nu$ field with $\nu>N$ there are events $\mathcal L_u$ with $\Pu(\mathcal L_u^c)=O(u^{-\pf})$, $\pf=\frac{\nu-N+2}2$, on which $\mathcal E_u^{(2)}(t_0)\subset T$, $\Tf>0$ and $1/\Tf^2$ is strictly convex on $\mathcal E_u^{(2)}(t_0)$, and $\Tf<u$ on $\mathcal E_u^{(2)}(t_0)\setminus\mathcal E_u^{(3/2)}(t_0)$, so that $\Cu(t_0)\subset\mathcal E_u^{(3/2)}(t_0)$.
		\end{enumerate}
		On $\mathcal L_u$ the cluster $\Cu(t_0)$ is convex, $t_0$ is the only local maximum in $\Cu(t_0)$, and every ray from $t_0$ meets $\partial \Cu(t_0)$ exactly once. In particular
		\[
		\Pu\big(\Cu(t_0)\text{ contains a local maximum other than }t_0\big)=\begin{cases}O(e^{-cu})&\text{for $\chi^2$ fields},\\O(u^{-(\nu-N+2)/2})&\text{for $t$ fields}.\end{cases}
		\]
	\end{theorem}
	
	Part (i) is proved in Appendix~\ref{sec:proofs-local} and part (ii) in Appendix~\ref{sec:proofs-Fgeom}. For $\chi^2$ fields the exponential rate is that of a Gaussian field at level $\sqrt u$ \citep{CHS}, and merged clusters do not affect any expansion in powers of $u^{-1}$. For $t$ fields the exceptional event is that $\la_{\min}(W)$ is at most of order $u^{-1}$: then the cluster is long in the weakest direction of the denominator gradients, over which the linearization of the denominator fails. Under the peak-conditional law, $W$ is asymptotically $\Wish_N(\nu+1,\La)$ distributed (Theorem~\ref{thm:peaklimit}), and $\P(\la_{\min}(W)<\varepsilon)$ is of order $\varepsilon^{(\nu-N+2)/2}$. We do not claim that the bound $O(u^{-\pf})$ for the probability of several local maxima is sharp.
	
	\subsection{Two sources of error}\label{sec:errors}
	
	\emph{The law error} is the error in computing the distribution of a given statistic. For the osculating extent it vanishes, because the Kac--Rice formula gives the exact law. The limit law is only the limit of the Kac--Rice law as $u\to\infty$. Its law error is of order $u^{-1}$ for $\chi^2$ fields and, for $t$ fields, $O(u^{-2})$ if $\nu\ge N+2$ and $O(u^{-3/2})$ if $\nu=N+1$; it comes from the density of the height and from the fluctuations of the curvature at the peak.
	
	\emph{The geometric error} arises because the true cluster is not the ellipsoid: near the peak, $\Psi$ has cubic and quartic Taylor terms. The first-order effect of the cubic term is odd in the direction from the peak and integrates to zero, and what remains is of the same relative order as the law error. For $\chi^2$ fields these terms come from the correlation function of the components, exactly as in the Gaussian case. For $t$ fields they come mainly from the curvature of the denominator components and from the gradient of the numerator over the cluster, and they are random. A more accurate computation of the Kac--Rice law cannot reduce the geometric error, because this is an error in the statistic, not in its distribution. The second-order approximations of Section~\ref{sec:truerate} correct both errors; Table~\ref{tab:summary} in Section~\ref{sec:disc} gives a summary.
	
	\section{Second-order theory for the extent}\label{sec:general}
	
	This section contains the main results, which describe, as $u\to\infty$, how far the Kac--Rice laws and the second-order approximations are from the true law, that is, the law of $S_u(t_0)$ under $\Pu$. Section~\ref{sec:rate} compares the Kac--Rice laws with the limit laws, Section~\ref{sec:geom} compares the true and osculating extents, and Section~\ref{sec:truerate} combines the two into bounds for the distance to the true law and derives the second-order approximations. For $\chi^2$ fields we use the \emph{standardized extents}
	\begin{equation}\label{eq:V}
		V=\Big(\frac{u^{N/2}S_u(t_0)\,|\La|^{1/2}}{\omega_N2^{N/2}}\Big)^{2/N},\qquad
		\Vt=\Big(\frac{u^{N/2}\St_u(t_0)\,|\La|^{1/2}}{\omega_N2^{N/2}}\Big)^{2/N}=y\det(H_u)^{-1/N},
	\end{equation}
	whose limit law is $\mathrm{Exp}(1)$, and for $t$ fields the \emph{scaled extents}
	\begin{equation}\label{eq:cS}
		\cS=u^N|\La|^{1/2}S_u(t_0),\qquad\cSo=u^N|\La|^{1/2}\St_u(t_0).
	\end{equation}
	Statistics without a mark are those of the true cluster.
	
	For $t$ fields the smallest eigenvalue of $W$ determines how many terms of an expansion in powers of $u^{-1}$ are available: the event that $W$ is nearly singular limits every error bound to the order $u^{-\pf}$, with $\pf=\frac{\nu-N+2}2$ as in \eqref{eq:pf}. The error bounds therefore have the form $O(u^{-\min\{q,\pf\}})$, which is $O(u^{-q})$ if and only if $\nu\ge N+2q-2$.
	
	\subsection{Second-order expansion of the Kac--Rice laws}\label{sec:rate}
	
	\begin{theorem}[Peak-conditional limit]\label{thm:peaklimit}
		Let Assumptions~\ref{ass:basic} and~\ref{ass:smooth} hold and fix $t_0\in T$. As $u\to\infty$, under $\Pu$:
		\begin{enumerate}[label=(\roman*),leftmargin=2em]
			\item for a $\chi^2_n$ field, $(y,\Det,\Wt)$ converges in total variation to a vector of independent variables with laws $\mathrm{Exp}(1)$, the unconditional law of $\Det$, and $\Wish_N(n-1,I_N)$;
			\item for a $t_\nu$ field, $\vartheta$ converges in total variation to the law $\Pi_\infty$ whose density with respect to $\mu$ is proportional to $\mathsf p_\infty(\vartheta)=\phi_1(z_0)\|\alpha\|^{-N}\one\{z_0>0,\|\alpha\|^2<\nu A\}\det W$, the limit of \eqref{eq:qw}. Under $\Pi_\infty$ the variables $A\sim\chi^2_{\nu+1-N}$, $B\sim\Beta(1,\frac{\nu-N}2)$, $W\sim\Wish_N(\nu+1,\La)$, $\alpha/\|\alpha\|$, $G_0$ and the fluctuations are independent, $\alpha/\|\alpha\|$ is uniform, $G_0$ and the fluctuations have their unconditional laws, and, given $W$ and $\alpha$, $\widehat G=UW^{1/2}$ with $U$ uniform on the $(\nu-1)\times N$ matrices with orthonormal columns. In particular the heights of high peaks are asymptotically Pareto:
			\[
			\Pu\big(\Tf(t_0)>\varsigma u\big)\to\varsigma^{-(\nu-N)},\qquad\varsigma\ge1 .
			\]
		\end{enumerate}
	\end{theorem}
	
	The proof is given in Appendix~\ref{sec:proofs-rate}. For stationary fields the exponential and the Pareto limit of the heights are Theorem 2.4(a) and (b) of \citet{Cao1999}, and his Theorems 2.1(a) and 2.2 give the limits of the curvature at the peak, which for $t$ fields is the law of $W/A$. The limit of the scaled osculating extent follows from \eqref{eq:Stexpl}: for $\chi^2$ fields $\Vt\dto E$, and for $t$ fields
	\begin{equation}\label{eq:Sinf}
		\cSo\dto\cSi=\frac{\omega_N(\nu AB)^{N/2}}{\det(\Wt)^{1/2}},\qquad\Wt=\La^{-1/2}W\La^{-1/2}\sim\Wish_N(\nu+1,I_N),
	\end{equation}
	with $A\sim\chi^2_{\nu+1-N}$, $B\sim\Beta(1,\frac{\nu-N}2)$ and $\Wt$ independent. By the Bartlett decomposition \citep[Theorem 3.2.14]{Muirhead1982}, $\det\Wt$ has the law of $\prod_{i=1}^NW_i$ with independent $W_i\sim\chi^2_{\nu+2-i}$. Let $P_\infty(s)=\P(\cSi>s)$ and let $f_\infty$ be the density of $\cSi$.
	
	The next theorem gives the second-order expansion of the Kac--Rice law for $\chi^2$ fields. Let
	\begin{equation}\label{eq:cNn}
		c_{N,n}(v)=v^2\Big(\frac{\sigma^2}{2N^2}-\frac32\Big)+v\Big(N-1+2(n-1)+\frac{\tau^2}{2N}-\frac{\sigma^2}{N}-\frac{\sigma^2}{2N^2}\Big).
	\end{equation}
	For $n=1$ this is the corresponding coefficient for Gaussian fields \citep{CHS}.
	
	\begin{theorem}\label{thm:chi2rate}
		Let $Y$ be a $\chi^2_n$ field and let Assumptions~\ref{ass:basic} and~\ref{ass:smooth} hold. For every $v_*>0$, uniformly in $0\le v\le v_*\sqrt u$,
		\[
		\Pu(\Vt>v)=\exp\Big\{-v+\frac{c_{N,n}(v)}u\Big\}\bigg(1+O\Big(\frac{(1+v)^3}{u^2}\Big)\bigg).
		\]
		Consequently, if $\sigma^2\le3N^2$, that is, if the coefficient of $v^2$ in $c_{N,n}$ is not positive,
		\[
		\sup_{v\ge0}\bigg|\Pu(\Vt>v)-\exp\Big\{-v+\frac{c_{N,n}(v)}u\Big\}\bigg|=O(u^{-2}),
		\]
		and otherwise the same bound holds for the supremum over $0\le v\le v_*\sqrt u$. In all cases
		\[
		\sup_{v\ge0}\big|\Pu(\Vt>v)-e^{-v}\big|=\frac{\sup_{v\ge0}e^{-v}|c_{N,n}(v)|}u+O(u^{-2}).
		\]
	\end{theorem}
	
	The proof is given in Appendix~\ref{sec:proofs-rate}. There are no terms of order $u^{-1/2}$ and $u^{-3/2}$, because the law of $\Det$ is symmetric. The degrees of freedom enter only through the term $2(n-1)v$. It has two equal sources: the Wishart term flattens the peak, with $\E\tr\Wt/N=n-1$, and the factor $(1+y/u)^{n-1}$ in \eqref{eq:chi2palm} makes high overshoots more likely. For later use we note that, for a fixed quadratic polynomial $\mathsf q$ with $\mathsf q(0)=0$,
	\begin{equation}\label{eq:lin}
		\exp\Big\{-v+\frac{\mathsf q(v)}u\Big\}=e^{-v}\Big(1+\frac{\mathsf q(v)}u\Big)+O(u^{-2})\qquad\text{uniformly in }0\le v\le\sqrt u .
	\end{equation}
	
	For $t$ fields the expansion involves the law $\Pi_\infty$ of Theorem~\ref{thm:peaklimit} and the constant $\beta=\frac{\nu-N-2}2=\pf-2$. In whitened coordinates, in which $\La=I_N$, let
	\begin{equation}\label{eq:ell}
		\begin{split}
			\ell_1&=\tr\big((\tfrac12I_N-\beta W^{-1})J_1\big),\\
			\ell_2&=\tr\big((\tfrac12I_N-\beta W^{-1})J_2\big)-\frac\beta2\tr\big((W^{-1}J_1)^2\big)-\frac{\|\alpha\|^2}2\big(1+\|\gamma\|^2\big),
		\end{split}
	\end{equation}
	and define
	\begin{equation}\label{eq:Glaw}
		\Gl(s)=\E_{\Pi_\infty}\big[\big(\ell_2+\tfrac12\ell_1^2\big)\big(\one\{\cSi>s\}-P_\infty(s)\big)\big],\qquad s\ge0 .
	\end{equation}
	
	\begin{theorem}\label{thm:Frate}
		Let $\Tf$ be a $t_\nu$ field with $\nu>N$ and let Assumptions~\ref{ass:basic} and~\ref{ass:smooth} hold. Then $\sup_{s\ge0}|\Pu(\cSo>s)-P_\infty(s)|=O(u^{-\min\{2,\pf\}})$, that is, $O(u^{-2})$ if $\nu\ge N+2$ and $O(u^{-3/2})$ if $\nu=N+1$.
		If $\nu\ge N+3$, then $\Gl$ is finite and bounded, and
		\[
		\sup_{s\ge0}\bigg|\Pu(\cSo>s)-P_\infty(s)-\frac{\Gl(s)}{u^2}\bigg|=O(u^{-\min\{4,\pf\}}).
		\]
	\end{theorem}
	
	The proof is given in Appendix~\ref{sec:proofs-rate}. Its key is that the event $\{\cSo>s\}$ can be written as $\{\det M_u<\mathsf b_s\}$ with $\mathsf b_s$ independent of $u$; after a translation in the space of symmetric matrices the level enters only through a smooth density. As before, the terms of odd order vanish by symmetry. The remainder is $O(u^{-4})$ if $\nu\ge N+6$. For $\nu=N+2$ the theorem gives the rate $u^{-2}$ but no coefficient.
	
	For $\nu=N+1$ the rate $u^{-3/2}$ cannot be improved in general, even for the exact law of the osculating extent. Let $N=1$ and $\nu=2$, so that $\pf=\frac32$, and let $s=\varsigma\sqrt u$ with a fixed $\varsigma>0$. In Theorem~\ref{thm:KR}(ii) $W\sim\chi^2_1$, whose density is $(2\pi\varepsilon)^{-1/2}(1+O(\varepsilon))$ as $\varepsilon\to0$, $\E[\Omega_u]\to\E W=1$, and $\cSo>s$ means $0<M_u<8AB/(\varsigma^2u)$. The substitution $M_u=\varepsilon/u$, that is, $W=\mathsf w/u$ with $\mathsf w=\varepsilon-J_1-J_2/u$, gives, as $u\to\infty$ and with $(\cdot)_+^{-1/2}=0$ for nonpositive arguments,
	\[
	u^{3/2}\,\Pu(\cSo>s)\to\frac1{\sqrt{2\pi}}\,\E\int_0^{8AB/\varsigma^2}\varepsilon\,(\varepsilon-J_1)_+^{-1/2}\,d\varepsilon,\qquad
	u^{3/2}P_\infty(s)\to\frac1{\sqrt{2\pi}}\,\E\int_0^{8AB/\varsigma^2}\varepsilon^{1/2}\,d\varepsilon .
	\]
	To justify the first limit, condition on $(A,B,J_2)$, given which $J_1$ is a centred Gaussian variable whose standard deviation is a positive constant times $\|\alpha\|$, and integrate over $\mathsf w>0$ instead of $J_1$. As $u\to\infty$ the density of $J_1$ at $\varepsilon-\mathsf w-J_2/u$ converges to its value at $\varepsilon-\mathsf w$, and since this density is at most $C\|\alpha\|^{-1}$, splitting the integral at $\mathsf w=\|\alpha\|$ gives $\E[(\varepsilon-J_1-J_2/u)_+^{-1/2}\mid A,B,J_2]\le C\|\alpha\|^{-1/2}$ uniformly in $\varepsilon$, $J_2$ and $u$. The remaining factors, $e^{-\mathsf w/(2u)}$ and the exponential in $\Omega_u$, are at most one and tend to one, and $\E[(AB)^2\|\alpha\|^{-1/2}]<\infty$, so dominated convergence applies. The same bound shows that the first limit is $O(\varsigma^{-4})$ as $\varsigma\to\infty$, whereas the second is a positive multiple of $\varsigma^{-3}$. Hence for a sufficiently large fixed $\varsigma$ the two laws differ at $s=\varsigma\sqrt u$ by an amount of exact order $u^{-3/2}$.
	
	\subsection{The geometric error}\label{sec:geom}
	
	The comparison of the cluster with its osculating ellipsoid can be reduced to a deterministic statement. Let $\Psi$ be the transformed field \eqref{eq:Psi}, let $L$ be a matrix with $-L^\top\nabla^2\Psi(t_0)L=2(\Psi(t_0)-h(u))I_N$, and put
	\begin{equation}\label{eq:ff}
		\ff(\xi)=\frac{\Psi(t_0+L\xi)-h(u)}{\Psi(t_0)-h(u)}
	\end{equation}
	for all $\xi\in\R^N$ with $t_0+L\xi\in T$ and, for $t$ fields, $\Tf(t_0+L\xi)>0$. Then $\ff(0)=1$, $\nabla\ff(0)=0$ and $\nabla^2\ff(0)=-2I_N$, the osculating ellipsoid is the image of the unit ball under $\xi\mapsto t_0+L\xi$, and $S_u(t_0)/\St_u(t_0)$ is the volume of the component of $\{\ff\ge0\}$ containing $0$, divided by $\omega_N$.
	
	\begin{lemma}\label{lem:cap}
		Let $\ff$ be a $C^2$ function on the closed ball $\overline{\Ba}(0,2)\subset\R^N$ with $\ff(0)=1$, $\nabla\ff(0)=0$ and $\nabla^2\ff(0)=-2I_N$, let $\mathsf h(\xi)=\ff(\xi)-1+\|\xi\|^2$, and suppose that $\sup_{\overline{\Ba}(0,2)}\|\nabla^2\mathsf h\|\le\varepsilon$ with $\varepsilon\le\frac14$. There is a constant $C$ depending only on $N$ such that the following hold.
		\begin{enumerate}[label=(\roman*),leftmargin=2em]
			\item $\ff$ is strictly concave on $\overline{\Ba}(0,2)$ and negative on $\{\frac32\le\|\xi\|\le2\}$; the set $\cc=\{\xi\in\overline{\Ba}(0,2):\ff(\xi)\ge0\}$ is a convex subset of $\{\|\xi\|<\frac32\}$, every ray from $0$ meets $\partial\cc$ exactly once, and $|\Leb(\cc)/\omega_N-1|\le C\varepsilon$.
			\item If $\mathsf h=\mathsf h_3+\mathsf h_*$ with a homogeneous cubic polynomial $\mathsf h_3$, and $|\mathsf h_3|\le\varepsilon_3\le1$ on $\mathbb S^{N-1}$ and $|\mathsf h_*|\le\varepsilon_*\le1$ on $\overline{\Ba}(0,2)$, then $|\Leb(\cc)/\omega_N-1|\le C(\varepsilon_3^2+\varepsilon_*)$.
			\item If $\mathsf h=\mathsf h_3+\mathsf h_4+\mathsf h_*$ with $\mathsf h_3$, $\varepsilon_3$ as in (ii), a homogeneous quartic polynomial $\mathsf h_4$ with $|\mathsf h_4|\le\varepsilon_3^2$ on $\mathbb S^{N-1}$, and $|\mathsf h_*|\le\varepsilon_*\le1$ on $\overline{\Ba}(0,2)$, then
			\[
			\bigg|\frac{\Leb(\cc)}{\omega_N}-1-\frac{N(N+4)}8\int\mathsf h_3(\theta)^2\,\Unif(d\theta)-\frac N2\int\mathsf h_4(\theta)\,\Unif(d\theta)\bigg|\le C(\varepsilon_3^3+\varepsilon_*).
			\]
		\end{enumerate}
	\end{lemma}
	
	\begin{proof}
		(i) On $\overline{\Ba}(0,2)$, $\nabla^2\ff\preceq-(2-\varepsilon)I_N$ and $|\mathsf h(\xi)|\le\frac\varepsilon2\|\xi\|^2\le\frac18\|\xi\|^2$, so $\ff(\xi)\le1-\frac78\|\xi\|^2<0$ for $\|\xi\|\ge\frac32$. Hence $\cc$ is a superlevel set of a strictly concave function on a convex set, contained in $\{\|\xi\|<\frac32\}$. Along a ray, $\ff$ is strictly concave with zero derivative at $0$, hence strictly decreasing, and it changes sign exactly once, in the direction $\theta$ at the point $\xi=(1+\varsigma)^{1/2}\theta$ with $\varsigma=\varsigma(\theta)$, say. The equation $\ff(\xi)=0$ reads $\varsigma=\mathsf h((1+\varsigma)^{1/2}\theta)$, so $|\varsigma|\le\frac98\varepsilon$. In polar coordinates $\Leb(\cc)/\omega_N=\int(1+\varsigma)^{N/2}\,d\Unif$, which gives the bound.
		
		(ii) Now $\varsigma=\mathsf h_3(\theta)(1+\varsigma)^{3/2}+\mathsf h_*((1+\varsigma)^{1/2}\theta)$, so $|\varsigma|\le C(\varepsilon_3+\varepsilon_*)$, $\varsigma=\mathsf h_3(\theta)+O(\varepsilon_3^2+\varepsilon_*)$ and $(1+\varsigma)^{N/2}=1+\frac N2\mathsf h_3(\theta)+O(\varepsilon_3^2+\varepsilon_*)$. The integral of the odd function $\mathsf h_3$ vanishes.
		
		(iii) Iterating once more, $\varsigma=\mathsf h_3(1+\varsigma)^{3/2}+\mathsf h_4(1+\varsigma)^2+\mathsf h_*((1+\varsigma)^{1/2}\theta)=\mathsf h_3+\frac32\mathsf h_3^2+\mathsf h_4+O(\varepsilon_3^3+\varepsilon_*)$, where $\mathsf h_3$ and $\mathsf h_4$ are evaluated at $\theta$ and the uniform bound $|\mathsf h_*|\le\varepsilon_*$ is used for the last term. Hence $(1+\varsigma)^{N/2}=1+\frac N2\varsigma+\frac{N(N-2)}8\varsigma^2+O(|\varsigma|^3)=1+\frac N2(\mathsf h_3+\mathsf h_4)+\frac{N(N+4)}8\mathsf h_3^2+O(\varepsilon_3^3+\varepsilon_*)$, and it remains to integrate over the sphere.
	\end{proof}
	
	\emph{$\chi^2$ fields.} Let $\tilde r(\tilde t)=r(t_0+\La^{-1/2}\tilde t,t_0)$ be the correlation of a component at the peak in whitened coordinates, and define
	\begin{equation}\label{eq:kappa4}
		\bar\varkappa_3^2=\int\big(\nabla^3\tilde r(0)[\theta^{\otimes3}]\big)^2\,\Unif(d\theta),\qquad
		\bar\varkappa_4=\int\nabla^4\tilde r(0)[\theta^{\otimes4}]\,\Unif(d\theta),
	\end{equation}
	which exist when the paths are of class $C^3$ and $C^4$, respectively. Differentiating $\Var X\equiv1$ three times along the line $\varsigma\mapsto t_0+\varsigma\La^{-1/2}\theta$ gives \[ \nabla^3\tilde r(0)[\theta^{\otimes3}]=-\frac32\,\frac d{d\varsigma}\,\theta^\top\La^{-1/2}\La\big(t_0+\varsigma\La^{-1/2}\theta\big)\La^{-1/2}\theta\,\Big|_{\varsigma=0}, \] so $\bar\varkappa_3$ is determined by the derivative of $\La(t)$ at $t_0$ and vanishes for stationary fields. For stationary fields the form $\nabla^4\tilde r(0)$ is symmetric with entries $\E[\widetilde X_{i_1i_2}\widetilde X_{i_3i_4}]$, where $\widetilde X_{ij}$ are the entries of the whitened Hessian $\La^{-1/2}\nabla^2X(t_0)\La^{-1/2}$, so $N(N+2)\,\bar\varkappa_4$ is three times the variance of the trace of this matrix. By \eqref{eq:hessrep} this variance is $\sigma^2+N^2$, and hence $\bar\varkappa_4=3(\sigma^2+N^2)/(N(N+2))$. In particular $\bar\varkappa_4=3$ for every squared exponential covariance.
	
	\begin{theorem}[Geometric error, $\chi^2$ fields]\label{thm:chi2geom}
		Let $Y$ be a $\chi^2_n$ field, let Assumptions~\ref{ass:basic} and~\ref{ass:smooth} hold, and let $y=\sqrt u(\sqrt{Y(t_0)}-\sqrt u)$. There are events $\mathcal G_u$ with $\Pu(\mathcal G_u^c)=O(e^{-cu})$, a constant $C$, and a random variable $K\ge1$, a function of the variables $\Det$, $\widehat G$, $(\widehat\De_j)_{j\ge2}$ and $\widehat X^\circ$ of Lemma~\ref{lem:chi2dec} with a Gaussian tail uniformly in $u\ge1$, such that on $\mathcal G_u$:
		\begin{enumerate}[label=(\roman*),leftmargin=2em]
			\item with $\eta$ as in Assumption~\ref{ass:smooth}, $|S_u(t_0)/\St_u(t_0)-1|\le C(y/u)^{\eta/2}$;
			\item if the paths are of class $C^4$, $|S_u(t_0)/\St_u(t_0)-1|\le Cy/u$;
			\item if the paths are of class $C^5$,
			\[
			\Big|\frac{S_u(t_0)}{\St_u(t_0)}-1-\frac N2\,\gN\,\frac yu\Big|\le C\,\frac{y^{3/2}+yK}{u^{3/2}},\qquad
			\gN=\frac{\bar\varkappa_4}6+\frac{(N+4)\,\bar\varkappa_3^2}{18}.
			\]
		\end{enumerate}
	\end{theorem}
	
	The coefficient $\frac N2\gN$ is that of the Gaussian case \citep{CHS}; the factor $\frac N2$ is separated because $\gN$ is the corresponding coefficient for the standardized extent $V$. Thus the components orthogonal to $Z(t_0)$ change the osculating ellipsoid, but not the relative geometric error to second order.
	
	\emph{$t$ fields.} The geometric error is now determined by the Taylor expansion of
	\begin{equation}\label{eq:uF}
		\nu A\,\Big(\frac u{\Tf(t_0+u^{-1}\La^{-1/2}\zeta)}\Big)^2=\nu A(1-B)+\zeta^\top M_u\zeta+\frac{\mathsf c_3(\zeta)}u+\frac{\mathsf c_4(\zeta)}{u^2}+\cdots,\qquad\zeta\in\R^N,
	\end{equation}
	where $M_u$ is in whitened coordinates and $\mathsf c_3$ and $\mathsf c_4$ are the leading terms, as $u\to\infty$, of the cubic and quartic Taylor coefficients. They can be written down explicitly. In whitened coordinates let
	\begin{equation}\label{eq:p23}
		\begin{split}
			D_{[2]}(\zeta)&=\tfrac12\big(\zeta^\top(\De_j+\Xi_{t_0}[G_{\perp,j}])\zeta\big)_{j\le\nu},\\
			D_{[3]}(\zeta)&=\tfrac16\big(\nabla^3\varrho_1(0)[\zeta^{\otimes3}]^\top G_{\perp,j}+\nabla^3\varrho_2(0)[\zeta^{\otimes3}][\De_j]+\nabla^3D_j^\circ(0)[\zeta^{\otimes3}]\big)_{j\le\nu},
		\end{split}
	\end{equation}
	where $G_{\perp,j}^\top$ is the $j$th row of $\Gp$ and $D_j^\circ=Z_j^\circ$ is the residual field of $D_j$ in Lemma~\ref{lem:slepdec}. Thus $D_{[2]}$ and $D_{[3]}$ are the quadratic and cubic Taylor terms of $D$ at $t_0$ without the terms that vanish as $u\to\infty$, that is, those proportional to $D(t_0)=u^{-1}\alpha$ and to $G-\Gp=u^{-1}\alpha\gamma^\top$. Then
	\begin{equation}\label{eq:c34}
		\begin{split}
			\mathsf c_3(\zeta)&=2\,\Gp\zeta\cdot D_{[2]}(\zeta)-2\|\Gp\zeta\|^2(\gamma\cdot\zeta),\\
			\mathsf c_4(\zeta)&=\|D_{[2]}(\zeta)\|^2+2\,\Gp\zeta\cdot D_{[3]}(\zeta)-4(\gamma\cdot\zeta)\big(\Gp\zeta\cdot D_{[2]}(\zeta)\big)\\
			&\quad+\|\Gp\zeta\|^2\big(3(\gamma\cdot\zeta)^2-z_0^{-1}\zeta^\top\nabla^2Z_0(t_0)\zeta\big),
		\end{split}
	\end{equation}
	and we define
	\begin{equation}\label{eq:cG}
		\cG=\nu AB\int\Big(\frac{N(N+4)}8\,\mathsf c_3(W^{-1/2}\theta)^2-\frac N2\,\mathsf c_4(W^{-1/2}\theta)\Big)\Unif(d\theta).
	\end{equation}
	
	\begin{theorem}[Geometric error, $t$ fields]\label{thm:Fgeom}
		Let $\Tf$ be a $t_\nu$ field with $\nu>N$ and let Assumptions~\ref{ass:basic} and~\ref{ass:smooth} hold. In whitened coordinates let
		\[
		K=\frac{\Theta^2(1+\|\widehat G\|_{\rm F})^2}{\la_{\min}(W)},\qquad\Theta=1+z_0+\|G_0\|+\sum_{j=0}^\nu\|\De_j\|+\Theta^\circ,
		\]
		where $\Theta^\circ\ge0$ is a random variable, constructed from the residual fields in the proof (for $C^2$ paths on an extended probability space), that for each $u$ is independent of $\vartheta$ under $\Pu$, whose law does not depend on $u$ and which has a Gaussian tail. There are constants $c_0,C>0$ with $\Pu(K>c_0u)=O(u^{-\pf})$ such that, on $\{K\le c_0u\}$:
		\begin{enumerate}[label=(\roman*),leftmargin=2em]
			\item with $\eta$ as in Assumption~\ref{ass:smooth} ($\eta=1$ for $C^3$ paths), $|S_u(t_0)/\St_u(t_0)-1|\le C(K/u)^{1+\eta}$;
			\item if the paths are of class $C^4$, then $|\cG|\le CK^2$ and $|S_u(t_0)/\St_u(t_0)-1-u^{-2}\cG|\le C(K/u)^3$.
		\end{enumerate}
	\end{theorem}
	
	The proofs of Theorems~\ref{thm:chi2geom} and~\ref{thm:Fgeom} are given in Appendices~\ref{sec:proofs-chi2geom} and~\ref{sec:proofs-Fgeom}. For $t$ fields one derivative less is needed than for Gaussian and $\chi^2$ fields: the denominator $D$ itself is of order $u^{-1}$ on the cluster, and in the expansion of $\|D\|^2$ the highest derivative of $D$ is multiplied by $D$.
	
	\subsection{The distributional error and second-order approximations}\label{sec:truerate}
	
	We now combine the two errors.
	
	\emph{$\chi^2$ fields.} Let
	\begin{equation}\label{eq:Q}
		Q(v)=c_{N,n}(v)+\gN v^2=a_Nv^2+\big(b_N+2(n-1)\big)v,
	\end{equation}
	with $a_N=\frac{\sigma^2}{2N^2}-\frac32+\gN$ and $b_N=N-1+\frac{\tau^2}{2N}-\frac{\sigma^2}N-\frac{\sigma^2}{2N^2}$ the coefficients of the Gaussian case. For stationary fields, for which $\bar\varkappa_3=0$ and $\tau^2=\sigma^2+N(N-1)$, these are
	\begin{equation}\label{eq:aNbN}
		a_N=\frac{(N+1)\sigma^2-N^2(N+3)}{N^2(N+2)},\qquad b_N=\frac{3N^2(N-1)-(N+1)\sigma^2}{2N^2},
	\end{equation}
	and for every squared exponential covariance $a_N=-(N-1)/N$ and $b_N=\frac{3N-5}2-\frac1N$. The coefficient $a_N$ can be positive: for $N=1$ and the covariance $\frac12e^{-(t-t')^2}+\frac12e^{-2(t-t')^2}$ one has $\Var X'(t)=3$, $\Var X''(t)=30$, $\sigma^2=\frac{30}9-1=\frac73$ and $a_1=\frac29$. Then $\exp\{-v+Q(v)/u\}$ tends to infinity as $v\to\infty$ at every fixed $u$. We therefore fix $v_*>0$ and define the \emph{second-order approximation} for $\chi^2$ fields by
	\[
	P^{\rm 2nd}_u(v)=\exp\Big\{-v+\frac1u\Big(Q(v)-(a_N)_+\big(v-v_*\sqrt u\,\big)_+^2\Big)\Big\},\qquad v\ge0 .
	\]
	If $a_N\le0$, this is $\exp\{-v+Q(v)/u\}$. If $a_N>0$, it is the same for $v\le v_*\sqrt u$, and beyond $v_*\sqrt u$ the exponent is continued by its tangent; the slope of the tangent is $-1+O(u^{-1/2})$. If $u>b_N+2(n-1)+2(a_N)_+v_*\sqrt u$, which holds for all large $u$, the exponent is strictly decreasing and $P^{\rm 2nd}_u$ is a tail function. For smaller $u$ it can exceed one: for $N=1$ and a squared exponential covariance $a_1=0$ and $b_1=-2$, and $P^{\rm 2nd}_u(v)>1$ for all $v>0$ if $u<2(n-2)$.
	
	\begin{theorem}[Distributional error, $\chi^2$ fields]\label{thm:chi2true}
		Let $Y$ be a $\chi^2_n$ field, let Assumptions~\ref{ass:basic} and~\ref{ass:smooth} hold, and fix $t_0\in T$.
		\begin{enumerate}[label=(\roman*),leftmargin=2em]
			\item With $\eta$ as in Assumption~\ref{ass:smooth} ($\eta=1$ for $C^3$ paths), $\sup_{v\ge0}|\Pu(V>v)-\Pu(\Vt>v)|=O(u^{-\eta/2})$.
			\item If the paths are of class $C^4$, the supremum in (i) is $O(u^{-1})$.
			\item If the paths are of class $C^5$, then for every $v_*>0$, uniformly in $0\le v\le v_*\sqrt u$,
			\begin{equation}\label{eq:chi2tail}
				\Pu(V>v)=\exp\Big\{-v+\frac{Q(v)}u\Big\}\bigg(1+O\Big(\frac{(1+v)^{5/2}}{u^{3/2}}\Big)\bigg).
			\end{equation}
			Consequently, for either sign of $a_N$ and with the same $v_*$ in the definition of $P^{\rm 2nd}_u$,
			\[
			\sup_{v\ge0}\big|\Pu(V>v)-P^{\rm 2nd}_u(v)\big|=O(u^{-3/2}).
			\]
		\end{enumerate}
	\end{theorem}
	
	By \eqref{eq:chi2tail} the error of the logarithm of $P^{\rm 2nd}_u$ is $O((1+v)^{5/2}u^{-3/2})$ uniformly in $0\le v\le v_*\sqrt u$. In this range it is accurate for small tail probabilities as well, whereas for $v=v_*\sqrt u$
	\[
	\frac{\Pu(V>v)}{e^{-v}}\to e^{a_Nv_*^2},\qquad\frac{\Pu(V>v)}{\Pu(\Vt>v)}\to e^{\gN v_*^2}.
	\]
	For $v>v_*\sqrt u$ only the absolute error is controlled. For either sign of $a_N$, \eqref{eq:chi2tail} and \eqref{eq:lin} give the linear form
	\begin{equation}\label{eq:chi2lin}
		\Pu(V>v)=e^{-v}\Big(1+\frac{Q(v)}u\Big)+O(u^{-3/2})\qquad\text{uniformly in }v\ge0,
	\end{equation}
	because for $v>\sqrt u$ every term is $O(e^{-c\sqrt u})$.
	
	\emph{$t$ fields.} For $\nu\ge N+3$ let $\Gc(s)=\Gl(s)+\Gg(s)$, $s\ge0$, with $\Gg(0)=0$ and
	\begin{equation}\label{eq:Ggeo}
		\Gg(s)=-s\,\frac{d}{ds}\,\E_{\Pi_\infty}\big[\cG\,\one\{\cSi>s\}\big]=sf_\infty(s)\,\E_{\Pi_\infty}\big[\cG\mid\cSi=s\big],\qquad s>0,
	\end{equation}
	where the residual terms $\nabla^3D_j^\circ(0)$ in $\cG$, which are centred and independent of $\vartheta$, may be omitted. The value at $s=0$ is defined separately because the derivative can be unbounded as $s\downarrow0$, but $\Gg(s)\to0$ as $s\downarrow0$ (Appendix~\ref{sec:proofs-Ftrue}).
	
	\begin{theorem}[Distributional error, $t$ fields]\label{thm:Ftrue}
		Let $\Tf$ be a $t_\nu$ field with $\nu>N$, let Assumptions~\ref{ass:basic} and~\ref{ass:smooth} hold, and fix $t_0\in T$.
		\begin{enumerate}[label=(\roman*),leftmargin=2em]
			\item With $\eta$ as in Assumption~\ref{ass:smooth} ($\eta=1$ for $C^3$ paths), $\sup_{s\ge0}|\Pu(\cS>s)-\Pu(\cSo>s)|=O(u^{-\min\{1+\eta,\pf\}})$. In particular, the supremum is $O(u^{-2})$ for $C^3$ paths if $\nu\ge N+2$.
			\item If the paths are of class $C^4$ and $\nu\ge N+3$, then $\Gc$ is finite and bounded, and
			\begin{equation}\label{eq:Ftrue}
				\sup_{s\ge0}\bigg|\Pu(\cS>s)-P_\infty(s)-\frac{\Gc(s)}{u^2}\bigg|=O(u^{-\min\{3,\pf\}}).
			\end{equation}
			The error is $O(u^{-3})$ if $\nu\ge N+4$ and $O(u^{-5/2})$ if $\nu=N+3$.
		\end{enumerate}
	\end{theorem}
	
	The proofs of Theorems~\ref{thm:chi2true} and~\ref{thm:Ftrue} are given in Appendices~\ref{sec:proofs-chi2geom} and~\ref{sec:proofs-Ftrue}. Theorem~\ref{thm:Ftrue} is the counterpart of Theorem~\ref{thm:chi2true}: in the linear form \eqref{eq:chi2lin} the functions $e^{-v}$, $e^{-v}c_{N,n}(v)$ and $e^{-v}\gN v^2$ play the roles of $P_\infty$, $\Gl$ and $\Gg$. We call $P_\infty+u^{-2}\Gc$ the \emph{second-order expansion} for $t$ fields; the second-order approximation derived from it is defined at the end of this section. The theorem controls the absolute error; relative accuracy for very small tail probabilities is not claimed, since the tail of $\cSi$ is only polynomial, $\P(\cSi>s)\asymp s^{-(\nu-N+2)}$ as $s\to\infty$, with contributions from nearly singular $W$, for which the expansion in $u^{-1}$ is not valid.
	
	For isotropic component fields the conditional expectations of $\ell_2+\frac12\ell_1^2$ and of $\cG$ given $(A,B,W)$ are explicit. Write $r(t,t')=r_{\rm iso}(\|t-t'\|^2)$ and $\kappa=-r_{\rm iso}'(0)/\sqrt{r_{\rm iso}''(0)}$, so that in whitened coordinates $\nabla^4\tilde r(0)$ has the entries $\kappa^{-2}(\delta_{i_1i_2}\delta_{i_3i_4}+\delta_{i_1i_3}\delta_{i_2i_4}+\delta_{i_1i_4}\delta_{i_2i_3})$; $\kappa=1$ for squared exponential covariances, and for $N=1$ every stationary field is covered, with
	\begin{equation}\label{eq:kappa1d}
		\kappa^{-2}=\frac{\Var X''(t_0)}{3\,(\Var X'(t_0))^2}.
	\end{equation}
	
	\begin{proposition}[Explicit coefficient]\label{prop:explicit}
		Let the component field $X$ be stationary and isotropic with $C^4$ paths and satisfy Assumptions~\ref{ass:basic} and~\ref{ass:smooth}, and let $\nu\ge N+3$. Let $B\sim\Beta(1,\frac{\nu-N}2)$ and $W\sim\Wish_N(\nu+1,I_N)$ be independent, $\beta=\frac{\nu-N-2}2$ as above, $\mathsf t_1=\tr W^{-1}$, $\mathsf t_2=\tr W^{-2}$, and
		\begin{align*}
			\bar\ell(A,B,W)&=\nu(1-B)\bigg[A\Big\{\tfrac{\kappa^{-2}-1}2\big(\tfrac N2-\beta\mathsf t_1\big)^2+\kappa^{-2}\big(\tfrac N4-\beta\mathsf t_1+\beta^2\mathsf t_2\big)\\
			&\qquad\qquad-\tfrac\beta2\big((2\kappa^{-2}-1)\mathsf t_2+\kappa^{-2}\mathsf t_1^2\big)-\tfrac12\Big\}-\tfrac N2\bigg],\\
			\bar\cG(A,B,W)&=\nu B\bigg[A\Big\{\frac{(N+4-\nu)(3\kappa^{-2}-1)}{8(N+2)}\big(\mathsf t_1^2+2\mathsf t_2\big)+\frac{\kappa^{-2}-1}2\,\mathsf t_1\Big\}+\frac{N+1}2\,\mathsf t_1\bigg].
		\end{align*}
		With $A\sim\chi^2_{\nu+1-N}$ independent of $(B,W)$, $p_{\chi^2_{\nu+1-N}}$ its density, and
		\[
		A_s=\frac{\det(W)^{1/N}}{\nu B}\Big(\frac s{\omega_N}\Big)^{2/N},
		\]
		one has $P_\infty(s)=\P(A>A_s)$, $s f_\infty(s)=\frac2N\E[A_s\,p_{\chi^2_{\nu+1-N}}(A_s)]$ and
		\[
		\Gl(s)=\E\big[\bar\ell(A,B,W)\big(\one\{A>A_s\}-P_\infty(s)\big)\big],\qquad
		\Gg(s)=\frac2N\,\E\big[\bar\cG(A_s,B,W)\,A_s\,p_{\chi^2_{\nu+1-N}}(A_s)\big].
		\]
	\end{proposition}
	
	The proof is given in Appendix~\ref{sec:proofs-Ftrue}. Since $\bar\ell$ is affine in $A$, the expectation over $A$ in $\Gl$ is given by incomplete gamma functions. The functions $P_\infty$ and $\Gc$ depend only on $N$, $\nu$ and $\kappa$, and not on $u$, so they can be computed once for all levels, by quadrature for $N\le3$ or, in every dimension, by replacing the expectations over $B$ and $W$ by sample means. For stationary fields that are not isotropic, explicit formulas follow in the same way in whitened coordinates, with the terms containing $\kappa^{-2}$ replaced by contractions of $\nabla^4\tilde r(0)$ with $I_N$ and $W^{-1}$.
	
	The second-order expansion $P_\infty+u^{-2}\Gc$ has a uniformly small absolute error, but it need not be a tail function, and it can be negative. For example, let $N=1$, $\nu=5$ and $\kappa=1$. Then $A\sim\chi^2_5$, $B\sim\Beta(1,2)$, $W\sim\chi^2_6$, $\bar\ell=5(1-B)(-\frac A4-\frac AW-\frac12)$ and $\bar\cG=5B/W$, and $\cSi>s$ if and only if $W<20AB/s^2$. Expanding the $\chi^2_6$ density $\frac1{16}\varsigma^2e^{-\varsigma/2}$ at zero gives
	\[
	P_\infty(s)=5250\,s^{-6}+O(s^{-8}),\qquad\Gc(s)=-\tfrac{875}2\,s^{-4}+O(s^{-6}),\qquad s\to\infty,
	\]
	so for every fixed $u$ the expansion is negative for all sufficiently large $s$, to leading order for $s>\sqrt{12}\,u$. We therefore define the \emph{second-order approximation} for $t$ fields by
	\[
	P^{\rm 2nd}_u(s)=\sup_{\varsigma\ge s}\,\min\big\{1,\max\{0,P_\infty(\varsigma)+u^{-2}\Gc(\varsigma)\}\big\},\qquad s\ge0,
	\]
	which takes values in $[0,1]$ and is nonincreasing. Since the true tail function has these two properties, neither clipping to $[0,1]$ nor passing to the upper envelope increases the supremum of the absolute error, so \eqref{eq:Ftrue} implies $\sup_{s\ge0}|\Pu(\cS>s)-P^{\rm 2nd}_u(s)|=O(u^{-\min\{3,\pf\}})$.
	
	In applications an observed extent $S$ is first converted into $v=\frac12u|\La|^{1/N}(S/\omega_N)^{2/N}$ for a $\chi^2$ field, or into $s=u^N|\La|^{1/2}S$ for a $t$ field, with $\La=\La(t_0)$ known or estimated from the components \citep{Taylor2007}, and $\Pu(S_u(t_0)>S)$ is then approximated by $P^{\rm 2nd}_u(v)$ or $P^{\rm 2nd}_u(s)$, respectively. For nonstationary fields $\La(t_0)$ varies with the location, so clusters at different locations should be compared through these probabilities and not through their extent.
	
	\section{Limit laws, calibrated limit laws and error constants}\label{sec:conseq}
	
	This section derives the consequences of Section~\ref{sec:general} and extends the results for $t$ fields to $F$ fields.
	
	\subsection{Limit laws}\label{sec:limit}
	
	\begin{corollary}[Weibull limit law for $\chi^2$ fields]\label{cor:chi2limit}
		Let $Y$ be a $\chi^2_n$ field, let Assumptions~\ref{ass:basic} and~\ref{ass:smooth} hold, fix $t_0\in T$ and let $E\sim\mathrm{Exp}(1)$. Under $\Pu$, as $u\to\infty$,
		\[
		u^{N/2}S_u(t_0)\dto\frac{\omega_N2^{N/2}}{|\La|^{1/2}}\,E^{N/2},
		\]
		and, uniformly in $s\ge0$,
		\begin{equation}\label{eq:chi2lim}
			\Pu\big(S_u(t_0)>s\big)=\exp\Big(-\frac{u\,|\La|^{1/N}s^{2/N}}{2\,\omega_N^{2/N}}\Big)+O(u^{-\eta/2}),
		\end{equation}
		with $\eta$ as in Assumption~\ref{ass:smooth} ($\eta=1$ for $C^3$ paths). The error is $O(u^{-1})$ for $C^4$ paths, and for $C^5$ paths its leading term is explicit (Corollary~\ref{cor:lead}).
	\end{corollary}
	
	\begin{corollary}[Limit law for $t$ fields]\label{cor:Flimit}
		Let $\Tf$ be a $t_\nu$ field with $\nu>N$, let Assumptions~\ref{ass:basic} and~\ref{ass:smooth} hold and fix $t_0\in T$. Under $\Pu$, as $u\to\infty$, $u^NS_u(t_0)\dto|\La|^{-1/2}\cSi$ with $\cSi$ as in \eqref{eq:Sinf}, and, uniformly in $s\ge0$,
		\begin{equation}\label{eq:Flim}
			\Pu\big(S_u(t_0)>s\big)=P_\infty\big(u^N|\La|^{1/2}s\big)+O(u^{-\min\{1+\eta,\pf\}}).
		\end{equation}
		For $C^3$ paths and $\nu\ge N+2$ the error is $O(u^{-2})$, and for $C^4$ paths and $\nu\ge N+3$ its leading term is explicit (Corollary~\ref{cor:lead}).
	\end{corollary}
	
	\begin{proof}[Proof of Corollaries~\ref{cor:chi2limit} and~\ref{cor:Flimit}]
		The map $s\mapsto v$ in \eqref{eq:V} is strictly increasing and turns the right-hand side of \eqref{eq:chi2lim} into $e^{-v}$. The distance between the true law and the Kac--Rice law is bounded by Theorem~\ref{thm:chi2true}(i) and (ii), and the distance between the Kac--Rice law and $e^{-v}$ is $O(u^{-1})$ by Theorem~\ref{thm:chi2rate}. For $t$ fields use Theorems~\ref{thm:Ftrue}(i) and~\ref{thm:Frate} and $1+\eta\le2$. Convergence in distribution follows because the bounds are uniform.
	\end{proof}
	
	At first order the limit laws depend on the field only through the local roughness $\La(t_0)$. For stationary fields they are Theorems 4.1(a) and 4.2 of \citet{Cao1999}, with the same constants; the exponential variable in his Theorem 4.1(a) has mean two. Table~\ref{tab:classical} lists the sources. Corollaries~\ref{cor:chi2limit} and~\ref{cor:Flimit} extend these laws to nonstationary fields, add uniform rates, and, through Theorem~\ref{thm:local}, justify the use of the local representation of the field over the whole cluster in \citep[(4.1)]{Cao1999}. The smoothness condition \citep[(2.4)]{Cao1999} for stationary components is Assumption~\ref{ass:smooth} with $\eta=1$, and under it the errors are $O(u^{-1/2})$ for $\chi^2$ fields and $O(u^{-\min\{2,\pf\}})$ for $t$ fields. The corollaries support, at first order, the local rescaling by $\La(t_0)$ that is used for nonstationary images \citep{Hayasaka2004}.
	
	\begin{table}[ht]
		\centering\footnotesize
		\caption{Limit laws for the extent of a cluster, with $\La=\La(t_0)$. The classical results are for stationary fields; the results given in the last column do not require stationarity. The variables $E$, $A$, $B$ and $\Wt$ are in each row those of the result cited in the last column.}\label{tab:classical}
		\renewcommand{\arraystretch}{1.25}
		\begin{tabular}{>{\raggedright\arraybackslash}p{1.4cm}>{\raggedright\arraybackslash}p{6.5cm}>{\raggedright\arraybackslash}p{4.4cm}>{\raggedright\arraybackslash}p{2.4cm}}
			\toprule
			Field & Limit law & Classical source & Nonstationary, with rates\\
			\midrule
			$\chi^2_n$ & $u^{N/2}S\to\omega_N2^{N/2}|\La|^{-1/2}E^{N/2}$ & \citet{Aronowich1986,Aronowich1988} for $N\le2$, \citet[Thm.~4.1(a)]{Cao1999} & Cor.~\ref{cor:chi2limit}\\
			\midrule
			$t_\nu$ & $u^NS\to\omega_N|\La|^{-1/2}(\nu AB)^{N/2}\det(\Wt)^{-1/2}$ & \citet[Thm.~4.2]{Cao1999} & Cor.~\ref{cor:Flimit}\\
			\midrule
			$F_{k,m}$ & $u^{N/2}S\to\omega_N|\La|^{-1/2}(\frac mkAB)^{N/2}\det(\Wt)^{-1/2}$ & \citet[Thm.~4.3]{Cao1999} & Thm.~\ref{thm:F}\\
			\bottomrule
		\end{tabular}
	\end{table}
	
	By \eqref{eq:Sinf}, independence, and the moments of the $\chi^2$ and Beta laws,
	\begin{equation}\label{eq:ESinf}
		\E\cSi=(\pi\nu)^{N/2}\,\frac{\Gamma(\frac{\nu-N}2+1)}{\Gamma(\frac\nu2+1)}.
	\end{equation}
	As $\nu\to\infty$, $A/\nu\to1$, $\nu B\dto2E$ and $W_i/\nu\to1$ in probability, so the limit law of the $t_\nu$ field tends to that of a Gaussian field, $\omega_N2^{N/2}|\La|^{-1/2}E^{N/2}$.
	
	\subsection{Leading errors and their constants}\label{sec:leading}
	
	\begin{corollary}\label{cor:lead}
		Let Assumptions~\ref{ass:basic} and~\ref{ass:smooth} hold and fix $t_0\in T$.
		\begin{enumerate}[label=(\alph*),leftmargin=2em]
			\item For a $\chi^2_n$ field with $C^5$ paths,
			\begin{align*}
				\sup_{v\ge0}\big|\Pu(V>v)-e^{-v}\big|&=\frac{\dK^{\rm lim}_{N,n}}u+O(u^{-3/2}),\qquad \dK^{\rm lim}_{N,n}=\sup_{v\ge0}e^{-v}|Q(v)|,\\
				\sup_{v\ge0}\big|\Pu(V>v)-\Pu(\Vt>v)\big|&=\frac{4|\gN|e^{-2}}u+O(u^{-3/2}).
			\end{align*}
			\item For a $t_\nu$ field with $\nu\ge N+3$ and $C^4$ paths,
			\begin{align*}
				\sup_{s\ge0}\big|\Pu(\cS>s)-P_\infty(s)\big|&=\frac{\sup_{s\ge0}|\Gc(s)|}{u^2}+O(u^{-\min\{3,\pf\}}),\\
				\sup_{s\ge0}\big|\Pu(\cS>s)-\Pu(\cSo>s)\big|&=\frac{\sup_{s\ge0}|\Gg(s)|}{u^2}+O(u^{-\min\{3,\pf\}}).
			\end{align*}
		\end{enumerate}
	\end{corollary}
	
	\begin{proof}
		By the triangle inequality for the supremum norm it suffices to insert the expansions. For (a), \eqref{eq:chi2lin} gives the first statement; by Theorem~\ref{thm:chi2rate} and \eqref{eq:lin} the same expansion holds for $\Vt$ with $c_{N,n}$ in place of $Q$, and $\sup_{v\ge0}v^2e^{-v}=4e^{-2}$. (b) is Theorem~\ref{thm:Ftrue}(ii) together with Theorem~\ref{thm:Frate}.
	\end{proof}
	
	We now compare the constants for components with a squared exponential covariance, including the constants of the calibrated limit laws of Section~\ref{sec:cal}. For $\chi^2$ fields the constant of the Kac--Rice law is $4\gN e^{-2}=2e^{-2}=0.271$ for all $n$ and $N$: this law takes the effect of the $n-1$ orthogonal components and of the curvature at the peak into account exactly, and what remains is the geometric error, whose coefficient $\gN=\frac12$ does not depend on the dimension. In contrast, $\dK^{\rm lim}_{N,n}$ is asymptotically linear in $n$ and, for $n\ge2$, grows with $N$; for $n=3$ it equals $0.736$, $1.299$, $1.854$, $2.406$ and $2.957$ for $N=1,\dots,5$. The constant $\dK^{\rm cal}_N$ of the calibrated limit law does not depend on $n$ but grows with $N$ (Corollary~\ref{cor:chi2cal}). Evaluating the suprema at $v=1$ gives
	\[
	\dK^{\rm lim}_{N,n}\ge\frac{3N-7+4(n-1)}{2e},\qquad\dK^{\rm cal}_N\ge\frac{N-1}{2e},
	\]
	and for $N\ge3$ both bounds are at least $e^{-1}>2e^{-2}$. Hence in three and more dimensions the Kac--Rice law is to leading order more accurate than the limit law and the calibrated limit law, for every $n$, and its advantage grows with the dimension. The same was found for Gaussian fields \citep{CHS}.
	
	For $t$ fields the constants depend on $\nu$ as well. We computed them from Proposition~\ref{prop:explicit}, by numerical inversion of the Mellin transforms of $\Gl$ and $\Gg$, which are known in closed form, for $N\le5$ and $N+3\le\nu\le80$. In one and two dimensions the calibrated limit law has the smallest constant for all these $\nu$. In higher dimensions the Kac--Rice law has the smallest constant for $12\le\nu\le24$ if $N=3$, for $\nu\ge13$ if $N=4$ and for $\nu\ge15$ if $N=5$; otherwise the limit law has the smallest constant for $\nu\in\{N+3,N+4\}$ and the calibrated limit law for the remaining $\nu$. For $\nu$ close to $N+3$ the constant of the Kac--Rice law is large, because nearly singular denominator gradients increase the geometric error; for $N=5$ it is $3.378$ for $\nu=8$ and $0.123$ for $\nu=20$. As $\nu$ grows, the numerical values approach those of a Gaussian field $X$: they approach $\dK^{\rm lim}_{N,1}$ for the limit law, $\dK^{\rm cal}_N$ for the calibrated limit law and $4e^{-2}=0.541$ for the Kac--Rice law. The last value is that of the osculating ellipsoid of $-1/X^2$, the counterpart of $-1/\Tf^2$; it is twice the value for the ellipsoid of $X$, because the ratio $\{X(t_0)(X(t_0)+u)/(2u^2)\}^{N/2}$ of the two osculating extents changes $\gN=\frac12$ to $\frac12-\frac32=-1$.
	
	\begin{remark}[Cancellation of the leading term]\label{rem:cancel}
		For stationary component fields, \eqref{eq:aNbN} shows that $Q\equiv0$ if and only if $\sigma^2=N^2(N+3)/(N+1)$ and $N+2n=5$, that is, for $(N,n,\sigma^2)=(3,1,\frac{27}2)$, the Gaussian case of \citep{CHS}, and for $(N,n,\sigma^2)=(1,2,2)$. The latter holds for every $\chi^2_2$ process on the line whose component process is stationary with $\kappa=1$ in \eqref{eq:kappa1d}, in particular for every squared exponential covariance; for $C^5$ paths the Rayleigh limit law of the length of its excursions then has error $O(u^{-3/2})$. In all other cases $\dK^{\rm lim}_{N,n}>0$ and the error of the Weibull limit law is of exact order $u^{-1}$. The leading term for the Kac--Rice law of a stationary $\chi^2$ field never vanishes, because $\gN=\bar\varkappa_4/6>0$.
	\end{remark}
	
	\subsection{Calibrated limit laws}\label{sec:cal}
	
	\citet{Friston1994} approximated the law of the extent of a cluster of a Gaussian field by a law with the shape of the limit law and a scale chosen such that its mean is the ratio of the expected excursion volume and the expected number of clusters, the latter approximated by the leading term of the expected Euler characteristic. The identity behind it, that the expected volume equals the expected number of clusters times their mean extent, is the fundamental identity of the Poisson clumping heuristic \citep{Aldous1989}; an exact form for bounded clusters, each represented by its highest peak, is \eqref{eq:volid} in Appendix~\ref{sec:clusterlaw}. \citet[Section 4.2]{Cao1999} adopted the device for $\chi^2$, $t$ and $F$ fields, with the expected Euler characteristic itself, and it is used in software for $t$ maps \citep{Hayasaka2003}. To define it, let
	\begin{equation}\label{eq:EC}
		\rho_N(u)=(2\pi)^{-N/2}|\La|^{-1/2}\,\E\big[\,\|\nabla g(Z(t_0))\|^{-N}\det\big(-\nabla^2Y(t_0)\big)\one\{Y(t_0)>u\}\;\big|\;\nabla Y(t_0)=0\big],
	\end{equation}
	the intensity \eqref{eq:intensity} without the restriction to negative definite Hessians. This is the interior term of the Kac--Rice formula for the expected Euler characteristic of the excursion set, the $N$-dimensional Euler characteristic density \citep{Worsley1994,Adler2007}. For large $u$ it is positive (Lemma~\ref{lem:EC}), and the \emph{calibrated limit law} is then the limit law, rescaled so that its mean is $\P(Y(t_0)\ge u)/\rho_N(u)$.
	
	\begin{lemma}\label{lem:EC}
		Let Assumptions~\ref{ass:basic} and~\ref{ass:smooth} hold.
		\begin{enumerate}[label=(\roman*),leftmargin=2em]
			\item The intensity of local maxima satisfies $\rmax(t_0)=\rho_N(u)(1+O(e^{-cu}))$ for $\chi^2$ fields and $\rmax(t_0)=\rho_N(u)(1+O(u^{-\pf}))$ for $t$ fields.
			\item For a $\chi^2_n$ field with stationary components,
			\[
			\frac{\rho_N(u)}{\P(\chi^2_n\ge u)}=\frac{|\La|^{1/2}u^{N/2}}{(2\pi)^{N/2}}\Big\{1+\frac N2\,\frac{5-2n-N}u+O(u^{-2})\Big\}.
			\]
			\item For a $t_\nu$ field with $\nu>N$ and stationary components,
			\[
			\mathfrak m_u:=u^N|\La|^{1/2}\,\frac{\P(\Tf(t_0)\ge u)}{\rho_N(u)}=\E\cSi\,\Big\{1+\frac{\mathfrak m}{u^2}+O(u^{-4})\Big\},\qquad
			\mathfrak m=\frac{\nu N\{(N-3)\nu+2(N-2)\}}{2(\nu+2)(\nu-N+2)} .
			\]
		\end{enumerate}
	\end{lemma}
	
	The proof is given in Appendix~\ref{sec:proofs-EC}. The leading term of (iii) says that the mean of the limit law is the limit of the ratio of the expected excursion volume to the expected number of peaks, which is consistent with \eqref{eq:Sinf} and \eqref{eq:volid}.
	
	\begin{corollary}[Calibrated limit law, $\chi^2$ fields]\label{cor:chi2cal}
		Let $Y$ be a $\chi^2_n$ field whose component field is stationary with $C^5$ paths and satisfies Assumptions~\ref{ass:basic} and~\ref{ass:smooth}, and let
		\[
		P^{\rm cal}_u(s)=\exp\bigg\{-\bigg(\frac{\Gamma(\frac N2+1)\,\rho_N(u)\,s}{\P(\chi^2_n\ge u)}\bigg)^{2/N}\bigg\}.
		\]
		With $v=u|\La|^{1/N}s^{2/N}/(2\omega_N^{2/N})$ and $a_N$ as in \eqref{eq:aNbN},
		\begin{equation}\label{eq:chi2cal}
			\sup_{s\ge0}\Big|\Pu\big(S_u(t_0)>s\big)-P^{\rm cal}_u(s)-\frac{a_N}u\,e^{-v}\Big(v^2-\frac{N+2}2\,v\Big)\Big|=O(u^{-3/2}).
		\end{equation}
		Consequently $\sup_s|\Pu(S_u(t_0)>s)-P^{\rm cal}_u(s)|=\dK^{\rm cal}_Nu^{-1}+O(u^{-3/2})$ with $\dK^{\rm cal}_N=|a_N|\sup_{v\ge0}e^{-v}|v^2-\frac{N+2}2v|$, which does not depend on $n$. The error is $O(u^{-3/2})$ if and only if $\sigma^2=N^2(N+3)/(N+1)$. For squared exponential covariances $\dK^{\rm cal}_N=0$, $0.231$, $0.419$, $0.600$ and $0.780$ for $N=1,\dots,5$.
	\end{corollary}
	
	\begin{proof}
		Since $\omega_N^{2/N}=\pi/\Gamma(\frac N2+1)^{2/N}$, Lemma~\ref{lem:EC}(ii) gives $-\log P^{\rm cal}_u(s)=v\{1+(5-2n-N)u^{-1}+O(u^{-2})\}$, where the $O$-term does not depend on $v$. Hence $P^{\rm cal}_u(s)=e^{-v}\{1-(5-2n-N)vu^{-1}\}+O(u^{-2})$ uniformly in $v\ge0$. Subtracting this from \eqref{eq:chi2lin} gives the coefficient $e^{-v}\{a_Nv^2+(b_N+2(n-1)+5-2n-N)v\}=e^{-v}\{a_Nv^2+(b_N+3-N)v\}$ of $u^{-1}$, and $b_N+3-N=-\frac{N+2}2a_N$ by \eqref{eq:aNbN}.
	\end{proof}
	
	\begin{corollary}[Calibrated limit law, $t$ fields]\label{cor:Fcal}
		Let $\Tf$ be a $t_\nu$ field with $\nu\ge N+3$ whose component field is stationary with $C^4$ paths and satisfies Assumptions~\ref{ass:basic} and~\ref{ass:smooth}, and let $P^{\rm cal}_u(s)=P_\infty(s\,\E\cSi/\mathfrak m_u)$ be the calibrated limit law of $\cS$. Then
		\[
		\sup_{s\ge0}\bigg|\Pu(\cS>s)-P^{\rm cal}_u(s)-\frac{\Gc(s)-\mathfrak m\,s f_\infty(s)}{u^2}\bigg|=O(u^{-\min\{3,\pf\}}),
		\]
		and the Kolmogorov distance is $\dK^{\rm cal}u^{-2}+O(u^{-\min\{3,\pf\}})$ with $\dK^{\rm cal}=\sup_{s\ge0}|\Gc(s)-\mathfrak m sf_\infty(s)|$.
	\end{corollary}
	
	\begin{proof}
		By Proposition~\ref{prop:explicit}, whose formulas for $P_\infty$ and $sf_\infty$ do not require isotropy, $sf_\infty(s)=\frac2N\E[A_s\,p_{\chi^2_{\nu+1-N}}(A_s)]$ is bounded and, as a function of $\log s$, has a bounded derivative, because $A_s$ is proportional to $s^{2/N}$ and the function $\varsigma\mapsto\varsigma\,p_{\chi^2_{\nu+1-N}}(\varsigma)$ and its derivative with respect to $\log\varsigma$ are bounded. Hence $P_\infty(e^{-\varsigma}s)=P_\infty(s)+\varsigma\,sf_\infty(s)+O(\varsigma^2)$ uniformly in $s$ as $\varsigma\to0$, and $\log(\mathfrak m_u/\E\cSi)=\mathfrak mu^{-2}+O(u^{-4})$ by Lemma~\ref{lem:EC}(iii). The claim follows from Theorem~\ref{thm:Ftrue}(ii).
	\end{proof}
	
	The calibration can only correct the second-order term along the scale direction $sf_\infty(s)$, which corresponds to $\frac2Nve^{-v}$ for $\chi^2$ fields. For $\chi^2$ fields this direction contains the whole effect of the degrees of freedom, and what remains is the term $a_N(v^2-\frac{N+2}2v)$ of the Gaussian case. For $t$ fields whose components have a squared exponential covariance, the constant $\dK^{\rm cal}$ is smaller than that of the limit law in all cases computed in Section~\ref{sec:leading}, except for $\nu\in\{N+3,N+4\}$ if $N\ge3$. This helps to explain the good accuracy of the calibrated laws in practice, where $N\le3$, although they are not second-order exact in general.
	
	\subsection{\texorpdfstring{$F$}{F} fields}\label{sec:F}
	
	The $F$ field with $(k,m)$ degrees of freedom, $m>N$, is $F(t)=m\|Z'(t)\|^2/(k\|D(t)\|^2)$, where $Z'=(Z_1,\dots,Z_k)$, $D=(Z_{k+1},\dots,Z_{k+m})$ and $n=k+m$. For $k=1$ and $m=\nu$, $F=\Tf^2$. For general $k$ the peaks have the same structure, and the results for $t$ fields carry over with the level $\sqrt u$ in place of $u$ and $m$ in place of $\nu$. The osculating ellipsoid is that of $\Psi=-1/F$, and in this subsection
	\[
	\pf=\frac{m-N+2}2,\qquad\cS=u^{N/2}|\La|^{1/2}S_u(t_0),\qquad\cSo=u^{N/2}|\La|^{1/2}\St_u(t_0).
	\]
	Let $z'=Z'(t_0)$, $A=\|z'\|^2$, $G'=\nabla Z'(t_0)\in\R^{k\times N}$ and $D(t_0)=u^{-1/2}\alpha$, let $\De'_i$ be the Hessian fluctuation of $Z'_i$ at $t_0$, and define $G$, $\Gp$, $\widehat G$, $W$ and $\De_j$ as in Section~\ref{sec:decomp}. With $B=1-u/F(t_0)=1-k\|\alpha\|^2/(mA)$ and $\gamma=A^{-1}G'^\top z'$ one has $\nabla^2(1/F)(t_0)=\frac{2k}{mA}M_u$ at a critical point of $F$, as in Lemma~\ref{lem:tFpalm}, where
	\begin{equation}\label{eq:MF}
		M_u=W+\frac{J_1}{\sqrt u}+\frac{J_2}u,\quad J_1=\sum_{j=1}^m\alpha_j\De_j,\quad J_2=\|\alpha\|^2\Big\{\gamma\gamma^\top-\frac1A\Big(G'^\top G'+\sum_{i=1}^kz'_i\De'_i\Big)\Big\}.
	\end{equation}
	The limit variable is
	\begin{equation}\label{eq:SinfF}
		\cSi=\omega_N\Big(\frac{mAB}k\Big)^{N/2}\det(\Wt)^{-1/2},\ \ A\sim\chi^2_{k+m-N},\ \ B\sim\Beta(1,\tfrac{m-N}2),\ \ \Wt\sim\Wish_N(m+1,I_N),
	\end{equation}
	with independent $A$, $B$ and $\Wt$, and $P_\infty$ denotes its tail function.
	
	\begin{theorem}[$F$ fields]\label{thm:F}
		Let $F$ be an $F_{k,m}$ field with $m>N$, let Assumptions~\ref{ass:basic} and~\ref{ass:smooth} hold and fix $t_0\in T$.
		\begin{enumerate}[label=(\roman*),leftmargin=2em]
			\item Proposition~\ref{prop:palm} and the statements of Theorem~\ref{thm:local} for $t$ fields hold for $F$, the latter with the bound $O(u^{-\pf/2})$ for the exceptional probability.
			\item The Kac--Rice law $\Pu(\cSo>s)=\E[\Omega_u\one\{\omega_N(mAB/k)^{N/2}>s\det(M_u)^{1/2}\}]/\E[\Omega_u]$ holds, with the integrand of the numerator defined to be zero off $\{M_u\succ0\}$, $\Omega_u=e^{-\|\alpha\|^2(1+\|\gamma\|^2)/(2u)}\det(M_u)\one\{M_u\succ0\}$ and $\|\alpha\|^2=\frac mkA(1-B)$, where in whitened coordinates the following variables are independent: $A$ and $B$ as in \eqref{eq:SinfF}, $W\sim\Wish_N(m-1,I_N)$, $z'/\sqrt A$ uniform on $\mathbb S^{k-1}$, $G'$ with i.i.d.\ $\N(0,1)$ entries, and $\De'_1,\dots,\De'_k$ and $J_1/\|\alpha\|$ with the law of $\Det$.
			\item The Kolmogorov distances of the law of $\cS$ to the Kac--Rice law and to the limit law are $O(u^{-\min\{1+\eta,\pf\}/2})$, with $\eta$ as in Assumption~\ref{ass:smooth}; for $C^3$ paths ($\eta=1$) and $m\ge N+2$ they are $O(u^{-1})$. The distance between the Kac--Rice law and the limit law is $O(u^{-\min\{2,\pf\}/2})$.
			\item For $C^4$ paths and $m\ge N+3$ there is a bounded function $\Gc$, which does not depend on $u$, with
			\[
			\sup_{s\ge0}\bigg|\Pu(\cS>s)-P_\infty(s)-\frac{\Gc(s)}u\bigg|=O(u^{-\min\{3,\pf\}/2}),
			\]
			which is $O(u^{-3/2})$ if $m\ge N+4$.
		\end{enumerate}
	\end{theorem}
	
	The changes in the proofs are described in Appendix~\ref{sec:proofs-F}. For stationary fields the limit law is Theorem 4.3 of \citet{Cao1999}. As for $t$ fields, $\Gc$ is the sum of a coefficient for the law error and one for the geometric error, and clipping $P_\infty+u^{-1}\Gc$ to $[0,1]$ and passing to the nonincreasing upper envelope gives a second-order approximation with the error bound in (iv). Explicit coefficients for isotropic fields and the calibrated limit law can be obtained as in Proposition~\ref{prop:explicit} and Corollary~\ref{cor:Fcal}; we omit them.
	
	\section{Numerical illustration}\label{sec:sim}
	
	We illustrate the theorems for components with the squared exponential covariance $e^{-\|t-t'\|^2}$, for which $\La=2I_N$, $\kappa=1$, $\sigma^2=2N$ and $\bar\varkappa_4=3$. The simulated peak-conditional law of the extent is compared with the Kac--Rice law (KR, Theorem~\ref{thm:KR}), the limit law (L, Corollaries~\ref{cor:chi2limit} and~\ref{cor:Flimit}), the calibrated limit law (CL, Corollaries~\ref{cor:chi2cal} and~\ref{cor:Fcal}) and the second-order approximation $P^{\rm 2nd}_u$ of Section~\ref{sec:truerate} (2nd). For the $\chi^2$ fields considered here $a_N\le0$, so $P^{\rm 2nd}_u(v)=\exp\{-v+Q(v)/u\}$; for the $t$ fields $P^{\rm 2nd}_u$ differs from the second-order expansion $P_\infty+u^{-2}\Gc$ only in the far tail, by at most $3\times10^{-4}$. The jets at the peak are drawn from the law of Lemmas~\ref{lem:chi2dec} and~\ref{lem:tFpalm} by importance resampling, and the residual fields are drawn independently of them (Lemma~\ref{lem:slepdec}) as series with independent Gaussian coefficients. The extent of the component containing $t_0$ is computed by quadrature along rays from $t_0$ or, if the component is not star-shaped, on a grid. With $10^4$ to $4\times10^5$ draws and the osculating extents of the same draws as control variates, the standard errors of the estimated tail probabilities are at most $0.0023$. Rankings of distances that differ by less than this, such as $0.0010$ and $0.0016$ for $N=1$ and the $t_{12}$ field at $u=6$, are therefore not resolved by the simulation.
	
	\begin{table}[ht]
		\centering\small
		\caption{Kolmogorov distances between the simulated peak-conditional law of the extent and the Kac--Rice law (KR), the limit law (L), the calibrated limit law (CL) and the second-order approximation (2nd). For each field the smallest estimate in each row is in bold.}\label{tab:ks}
		\begin{tabular}{crccccrcccc}
			\toprule
			& \multicolumn{5}{c}{$\chi^2_3$ fields} & \multicolumn{5}{c}{$t_{12}$ fields}\\
			\cmidrule(lr){2-6}\cmidrule(lr){7-11}
			$N$ & $u$ & KR & L & CL & 2nd & $u$ & KR & L & CL & 2nd\\
			\midrule
			\multirow{3}{*}{1} & 9 & 0.0648 & 0.0621 & \textbf{0.0224} & 0.0331 & 3 & 0.0123 & 0.0513 & \textbf{0.0092} & 0.0176\\
			& 16 & 0.0264 & 0.0371 & \textbf{0.0059} & 0.0124 & 4 & 0.0075 & 0.0317 & \textbf{0.0039} & 0.0071\\
			& 25 & 0.0141 & 0.0259 & \textbf{0.0024} & 0.0052 & 6 & 0.0046 & 0.0150 & \textbf{0.0010} & 0.0016\\
			\midrule
			\multirow{3}{*}{2} & 12.25 & 0.0632 & 0.1080 & \textbf{0.0161} & 0.0182 & 4 & 0.0104 & \textbf{0.0051} & 0.0184 & 0.0153\\
			& 16 & 0.0367 & 0.0810 & \textbf{0.0116} & \textbf{0.0116} & 6 & \textbf{0.0031} & 0.0035 & 0.0062 & 0.0043\\
			& 25 & 0.0171 & 0.0515 & 0.0081 & \textbf{0.0049} & 8 & \textbf{0.0013} & 0.0027 & 0.0030 & 0.0015\\
			\midrule
			\multirow{3}{*}{3} & 16 & 0.0573 & 0.1340 & 0.0324 & \textbf{0.0180} & 5 & 0.0243 & 0.0281 & 0.0254 & \textbf{0.0196}\\
			& 25 & 0.0226 & 0.0803 & 0.0188 & \textbf{0.0046} & 6 & 0.0143 & 0.0172 & 0.0154 & \textbf{0.0111}\\
			& 36 & 0.0121 & 0.0551 & 0.0131 & \textbf{0.0024} & 8 & 0.0061 & 0.0074 & 0.0065 & \textbf{0.0042}\\
			\midrule
			\multirow{3}{*}{4} & 16 & 0.0906 & 0.2062 & 0.0653 & \textbf{0.0468} & 6 & 0.0371 & 0.0452 & 0.0321 & \textbf{0.0278}\\
			& 25 & 0.0250 & 0.1119 & 0.0301 & \textbf{0.0079} & 8 & 0.0159 & 0.0208 & 0.0135 & \textbf{0.0108}\\
			& 36 & 0.0124 & 0.0746 & 0.0195 & \textbf{0.0031} & 10 & 0.0084 & 0.0116 & 0.0069 & \textbf{0.0050}\\
			\midrule
			\multirow{3}{*}{5} & 25 & 0.0330 & 0.1513 & 0.0449 & \textbf{0.0184} & 8 & 0.0327 & 0.0395 & 0.0259 & \textbf{0.0243}\\
			& 36 & 0.0136 & 0.0966 & 0.0273 & \textbf{0.0058} & 10 & 0.0196 & 0.0239 & 0.0149 & \textbf{0.0135}\\
			& 49 & 0.0087 & 0.0673 & 0.0186 & \textbf{0.0030} & 12 & 0.0111 & 0.0145 & 0.0074 & \textbf{0.0063}\\
			\bottomrule
		\end{tabular}
	\end{table}
	
	Table~\ref{tab:ks} gives the Kolmogorov distances. For $\chi^2_3$ fields those of the limit law and of the Kac--Rice law are of the order of their leading terms $\dK^{\rm lim}_{N,3}/u$ and $0.271/u$ (Section~\ref{sec:leading}); for instance, in five dimensions at $u=49$ they are $0.067$ and $0.009$, against $0.060$ and $0.006$. The distance of the second-order approximation decreases faster, in agreement with the rate $O(u^{-3/2})$ of Theorem~\ref{thm:chi2true}(iii), and for $N\ge3$ it is the smallest at every level. For $N=1$ the calibrated limit law is itself second-order exact. The effect of the dimension is the one predicted in Section~\ref{sec:leading}: at $u=36$ the distance of the Kac--Rice law is $0.012$, $0.012$ and $0.014$ for $N=3,4,5$, whereas that of the calibrated limit law increases from $0.013$ to $0.020$ and $0.027$, and that of the limit law from $0.055$ to $0.075$ and $0.097$.
	
	For $t_{12}$ fields the distance of the second-order approximation, multiplied by $u^3$, lies over the three levels between $0.35$ and $0.48$ for $N=1$, $0.77$ and $0.98$ for $N=2$, $2.1$ and $2.5$ for $N=3$, $5.0$ and $6.0$ for $N=4$, and $10.9$ and $13.5$ for $N=5$, which is consistent with the remainder $O(u^{-3})$ of Theorem~\ref{thm:Ftrue}(ii). At moderate levels this remainder is not smaller than the terms of order $u^{-2}$, so that for $N\le2$ other laws can be closer to the true law. The order of the Kac--Rice law and the calibrated limit law in higher dimensions depends on $\nu$, as in Section~\ref{sec:leading}: for $N=4$ and $5$ the calibrated limit law is closer for $t_{12}$ fields, but for $t_{20}$ fields at $u=8$ the Kac--Rice law is closer, with distances of $0.0026$ against $0.0079$ for $N=4$ and $0.0079$ against $0.0132$ for $N=5$.
	
	The peak-conditional law weights a cluster by its number of local maxima, whereas in applications each cluster is usually counted once (Appendix~\ref{sec:clusterlaw}). In simulations of two-dimensional $\chi^2_3$, $t_{12}$ and $t_8$ fields, at levels between $9$ and $20.25$ for $\chi^2_3$ and between $3.5$ and $5$ for the $t$ fields, the Kolmogorov distance between the two laws was at most $0.040$ and always smaller than the bound $\Pu(\mathcal H_u^c)$ of Proposition~\ref{prop:cluster}. For the $t$ fields the distance of the second-order approximation was between $0.012$ and $0.036$ for the peak-conditional law, but at most $0.005$ when each cluster was counted once, so most of its error at these levels is due to clusters with several local maxima.
	
	\section{Conclusion}\label{sec:disc}
	
	We have derived Kac--Rice laws and second-order approximations for the extent of high excursion clusters of $\chi^2$, $t$ and $F$ random fields built from smooth, possibly nonstationary Gaussian fields. As in the Gaussian case, a cluster is selected through its peak, which is unique outside an event of small peak-conditional probability, and the extent of the osculating ellipsoid of a suitably transformed field has an explicit law for every $u>0$, the Kac--Rice law. The second-order approximations correct both the error of the limit law as an approximation of the Kac--Rice law and the geometric error of the ellipsoid. Table~\ref{tab:summary} summarizes how well the limit laws, the Kac--Rice laws, the calibrated limit laws and the second-order approximations approximate the law of the true extent as $u\to\infty$, in the Kolmogorov distance. For sufficiently smooth paths the rates are those of a Gaussian field at level $\sqrt u$ for $\chi^2$ fields and at level $u$ for $t$ fields with $\nu\ge N+4$; for smaller $\nu$ nearly singular denominator gradients can make them slower. For $F$ fields replace $u$ by $\sqrt u$ and $\nu$ by $m$ (Theorem~\ref{thm:F}).
	
	\begin{table}[htbp]
		\centering\footnotesize
		\caption{Approximations of the peak-conditional law of the extent. Errors are Kolmogorov distances to the true law, $\eta$ is the exponent in Assumption~\ref{ass:smooth} ($\eta=1$ for $C^3$ paths), and $\pf=\frac{\nu-N+2}2$.}
		\label{tab:summary}
		\begin{tabular}{>{\raggedright\arraybackslash}p{3.3cm}>{\raggedright\arraybackslash}p{5.5cm}>{\raggedright\arraybackslash}p{5.8cm}}
			\toprule
			Approximation & $\chi^2_n$ fields & $t_\nu$ fields\\
			\midrule
			Limit law (Corollaries~\ref{cor:chi2limit}, \ref{cor:Flimit}, \ref{cor:lead}) & Weibull; $O(u^{-\eta/2})$; $O(u^{-1})$ for $C^4$ paths; $\dK^{\rm lim}_{N,n}u^{-1}+O(u^{-3/2})$ for $C^5$ paths, with a constant that is asymptotically linear in $n$ & Beta--$\chi^2$--Wishart mixture; $O(u^{-\min\{1+\eta,\pf\}})$; $u^{-2}\sup|\Gc|+O(u^{-\min\{3,\pf\}})$ for $C^4$ paths and $\nu\ge N+3$\\
			\midrule
			Kac--Rice law (Theorems~\ref{thm:KR}, \ref{thm:chi2true}, \ref{thm:Ftrue}, Corollary~\ref{cor:lead}) & ellipsoid of $\sqrt Y$; $O(u^{-\eta/2})$; $O(u^{-1})$ for $C^4$ paths; $4|\gN|e^{-2}u^{-1}+O(u^{-3/2})$ for $C^5$ paths & ellipsoid of $-1/\Tf^2$; $O(u^{-\min\{1+\eta,\pf\}})$; $u^{-2}\sup|\Gg|+O(u^{-\min\{3,\pf\}})$ for $C^4$ paths and $\nu\ge N+3$\\
			\midrule
			Calibrated limit law (Corollaries~\ref{cor:chi2cal}, \ref{cor:Fcal}; stationary fields) & $\dK^{\rm cal}_Nu^{-1}+O(u^{-3/2})$ for $C^5$ paths, with a constant independent of $n$ & $\dK^{\rm cal}u^{-2}+O(u^{-\min\{3,\pf\}})$ for $C^4$ paths and $\nu\ge N+3$\\
			\midrule
			Second-order approximation (Theorems~\ref{thm:chi2true}(iii), \ref{thm:Ftrue}(ii)) & $P^{\rm 2nd}_u=\exp\{-v+Q(v)/u\}$, if $a_N>0$ with the exponent continued linearly for $v>v_*\sqrt u$; $O(u^{-3/2})$ for $C^5$ paths, with relative accuracy for $v\le v_*\sqrt u$ & $P^{\rm 2nd}_u$, the clipped and monotone version of $P_\infty+u^{-2}\Gc$; $O(u^{-\min\{3,\pf\}})$ for $C^4$ paths and $\nu\ge N+3$\\
			\bottomrule
		\end{tabular}
	\end{table}

	\FloatBarrier
	\appendix
	\section{Peak conditioning and the law of a cluster}\label{sec:palmcluster}
	
	\subsection{The Rice formula for \texorpdfstring{$\chi^2$ and $t$}{chi-square and t} fields}\label{sec:rice}
	
	The Rice formula with weights of \citet[Theorem 6.4]{Azais2009} is stated for Gaussian fields and does not apply directly to the gradient of $Y=g(Z)$. We represent the critical points of $Y$ as zeros of a Gaussian vector field $\Phi$ on a larger parameter space $\mathbb M$.
	
	\emph{$\chi^2$ fields.} On $\mathbb M=T\times\mathbb S^{n-1}$ let
	\[
	\Phi(t,e)=\big(\nabla Z(t)^\top e,\ (I_n-ee^\top)Z(t)\big)\in\R^N\times e^\perp .
	\]
	If $\Phi(t,e)=0$ and $e\cdot Z(t)>0$, then $e=Z(t)/\|Z(t)\|$ and $\nabla\sqrt Y(t)=\nabla Z(t)^\top e=0$; conversely every critical point $t$ of $Y$ with $Y(t)>0$ gives such a zero.
	
	\emph{$t$ fields.} On $\mathbb M=T\times\mathbb S^{\nu-1}\times(0,\frac\pi2)$ let $\Phi(t,e,\psi)=(\Phi_1,\Phi_2,\Phi_3)$ with
	\begin{gather*}
		\Phi_1=\cos\psi\,Z_0(t)-\sin\psi\,(e\cdot D(t))\in\R,\qquad\Phi_2=\cos\psi\,\nabla Z_0(t)-\sin\psi\,\nabla D(t)^\top e\in\R^N,\\
		\Phi_3=(I_\nu-ee^\top)D(t)\in e^\perp .
	\end{gather*}
	If $\Phi=0$, $Z_0>0$ and $e\cdot D>0$, then $e=D/\|D\|$, the equation $\Phi_1=0$ reads $Z_0\cos\psi=\|D\|\sin\psi$, that is, $\tan\psi=Z_0/\|D\|$, and $\Phi_2$ is then proportional to $\nabla Z_0/Z_0-\nabla\|D\|/\|D\|=\nabla\log\Tf$. Conversely every critical point $t$ of $\Tf$ with $\Tf(t)>0$ and $\|D(t)\|>0$ gives such a zero.
	
	In both cases $\mathbb M$ and the space of values of $\Phi$ have the same dimension $N+n-1$, $\Phi$ is, in local charts and orthonormal frames of the spheres, a centred Gaussian field with $C^1$ paths, and at each point its components are independent with covariance matrices $\La(t)$ and identity matrices, so that its density at $0$ is $(2\pi)^{-(N+n-1)/2}|\La(t)|^{-1/2}$.
	
	\begin{proof}[Proof of Proposition~\ref{prop:palm}(i)]
		\emph{No degenerate zeros.} Let $\mathbf m$ be a point of $\mathbb M$ with first coordinate $t$. Given $\Phi(\mathbf m)=\mathbf v$ with $\mathbf v$ near $0$, and for almost all values of the other variables, $\det\Phi'(\mathbf m)$ is a nonconstant polynomial in the matrix $\sum_ie_i\De_i(t)$ for $\chi^2$ fields, or $\cos\psi\,\De_0(t)-\sin\psi\sum_je_j\De_j(t)$ for $t$ fields, a nondegenerate Gaussian matrix that is independent of the values and gradients of the components at $t$. Hence $\P(|\det\Phi'(\mathbf m)|<\varepsilon\mid\Phi(\mathbf m)=\mathbf v)\to0$ as $\varepsilon\to0$, uniformly for $\mathbf m$ in compact sets and $\mathbf v$ near $0$, and by \citep[Proposition 6.5]{Azais2009} almost surely $\Phi$ has no zero with $\det\Phi'=0$.
		
		\emph{Rice formula.} By \citep[Theorem 6.4]{Azais2009}, for compact subsets of $\mathbb M$ and bounded continuous weights $\Upsilon(t,Z)$ of the location and of the path with its first two derivatives, the expected sum of the weights over the zeros of $\Phi$ equals the integral over the compact set of $\E[|\det\Phi'(\mathbf m)|\Upsilon(t,Z)\mid\Phi(\mathbf m)=0]\,(2\pi)^{-(N+n-1)/2}|\La(t)|^{-1/2}$ with respect to the product of Lebesgue and surface measures. It extends to the sets $\{\mathbf m\in\mathbb M:t\in\mathcal K\}$ by monotone convergence, and to bounded Borel weights, including indicators of $\{Y(t)>u,\nabla^2Y(t)\prec0\}$ and of sign conditions, because both sides are measures in $(t,Z)$ which are finite for compact sets. It remains to identify the right-hand side.
		
		\emph{$\chi^2$ fields.} Consider a zero with $x=e\cdot Z(t)>0$, so that $Z(t)=xe$ and $x=\sqrt{Y(t)}$. The derivative of $\Phi$ in directions $(\dot t,\dot e)$, $\dot e\in e^\perp$, is $\big(\sum_ie_i\nabla^2Z_i\,\dot t+\nabla Z^\top\dot e,\ (I_n-ee^\top)\nabla Z\,\dot t-x\,\dot e\big)$, so by the Schur complement
		\[
		|\det\Phi'|=x^{n-1}\Big|\det\Big(\sum_ie_i\nabla^2Z_i+x^{-1}\nabla Z^\top(I_n-ee^\top)\nabla Z\Big)\Big|=x^{n-1}\,|\nabla^2\sqrt Y(t)| .
		\]
		Conditionally on $\Phi(t,e)=0$, $e\cdot Z(t)\sim\N(0,1)$, $Z(t)=(e\cdot Z(t))e$ and $\nabla Z(t)^\top e=0$. Hence the integral over $e$ and over the value $x>0$ of $e\cdot Z(t)$, with $x^{n-1}dx\,de=dz$, equals
		\[
		(2\pi)^{-N/2}|\La(t)|^{-1/2}\int_{\R^n}\phi_n(z)\,\E\big[|\nabla^2\sqrt Y(t)|\,\Upsilon(t,Z)\mid Z(t)=z,\ \nabla Z(t)^\top z=0\big]dz .
		\]
		Since $\|\nabla g(z)\|^{-N}|\nabla^2Y|=(2\|z\|)^{-N}(2\|z\|)^N|\nabla^2\sqrt Y|$ at a critical point, this is $\rmax(t)\E^t_u[\Upsilon(t,Z)]$ when $\Upsilon$ contains the indicator of $\{Y(t)>u,\nabla^2Y(t)\prec0\}$.
		
		\emph{$t$ fields.} At a zero with $z_0=Z_0(t)>0$ and $D(t)=\varsigma e$, $\varsigma>0$, put $x=\|Z(t)\|=(z_0^2+\varsigma^2)^{1/2}$, so $z_0=x\sin\psi$ and $\varsigma=x\cos\psi$. The derivative of $\Phi_1$ is $-x\,\dot\psi$, because its derivative in $\dot t$ is $\Phi_2\cdot\dot t=0$ and that in $\dot e\perp e$ vanishes, so $|\det\Phi'|$ is $x$ times the absolute determinant of the derivative of $(\Phi_2,\Phi_3)$ in $(\dot t,\dot e)$, which by the Schur complement is $\varsigma^{\nu-1}|\det(\cos\psi\,\nabla^2Z_0-\sin\psi\,\nabla^2\|D\|)|$. At a critical point of $\Tf$, $\nabla^2\Tf/\Tf=\nabla^2\log\Tf=\nabla^2Z_0/z_0-\nabla^2\|D\|/\varsigma$, up to terms that cancel because the gradients of $\log Z_0$ and $\log\|D\|$ agree, and $\Tf=\sqrt\nu\,z_0/\varsigma$. Hence $\cos\psi\,\nabla^2Z_0-\sin\psi\,\nabla^2\|D\|=\frac{z_0\varsigma}{x\Tf}\nabla^2\Tf=\frac{\varsigma^2}{\sqrt\nu\,x}\nabla^2\Tf$. On the other hand, $\|\nabla g(z)\|=\frac{\sqrt\nu}\varsigma(1+\frac{z_0^2}{\varsigma^2})^{1/2}=\frac{\sqrt\nu\,x}{\varsigma^2}$ for $z=(z_0,z_D)$ with $\|z_D\|=\varsigma$. Therefore
		\[
		|\det\Phi'|=x\,\varsigma^{\nu-1}\,\|\nabla g(Z(t))\|^{-N}\,|\nabla^2\Tf(t)| .
		\]
		Conditionally on $\Phi=0$ the variable $x=\sin\psi\,Z_0+\cos\psi\,(e\cdot D)$ is $\N(0,1)$, and $x\,dx\,d\psi=dz_0\,d\varsigma$ and $\varsigma^{\nu-1}d\varsigma\,de=dz_D$. This gives $\rmax(t)\E_u^t[\Upsilon(t,Z)]$ as before; the condition $\Phi_2=0$ is the one in Definition~\ref{def:palm} at the point $t$, because $\nabla g(Z(t))$ is proportional to $(\cos\psi,-\sin\psi\,e)$. The continuity of $\rmax$ is contained in Lemma~\ref{lem:contin} below, with $\Upsilon\equiv1$.
	\end{proof}
	
	\subsection{Conditioning on a peak near a point}\label{sec:nearpeak}
	
	We call $\E[\,\cdot\mid\nabla Y(t_0)=0]$ in Definition~\ref{def:palm} the regression law at $t_0$. Under it, for $t$ fields, almost surely $\|D(t)\|>0$ for all $t\in T$: at $t_0$ this is clear, and on compact sets avoiding $t_0$ the values $D(t)$ have, given the jet at $t_0$, bounded densities by Assumption~\ref{ass:basic}(ii), so that $D$ has no zero by Bulinskaya's lemma, because $\nu>N$.
	
	\begin{lemma}\label{lem:contin}
		Let the assumptions of Proposition~\ref{prop:palm} hold, let $t_0\in T$ and let $0\le\Upsilon(t,Z)\le1$ be a Borel function. If, for almost every $Z$ under the regression law at $t_0$ with $Y(t_0)>u$ and $\nabla^2Y(t_0)\prec0$, $\Upsilon$ is continuous (upper semicontinuous) at $(t_0,Z)$ with respect to locally uniform convergence of $Z$ and its derivatives of order at most two, then $t\mapsto\rmax(t)\E^t_u[\Upsilon(t,Z)]$ is continuous (upper semicontinuous) at $t_0$.
	\end{lemma}
	
	\begin{proof}
		The regression law at $t$ is a mixture over $z\sim\N(0,I_n)$ of Gaussian laws of $C^2$ paths whose means and covariances depend continuously on $(t,z)$, $\nabla g(z)\neq0$, and which are tight for $t$ near $t_0$. Hence these laws converge weakly as $t\to t_0$, and by Skorokhod's theorem we may assume almost sure convergence of the paths. The function $|\nabla^2Y(t)|\one\{Y(t)>u,\nabla^2Y(t)\prec0\}\|\nabla g(Z(t))\|^{-N}$ of $(t,Z)$ is continuous at almost every $(t_0,Z)$, since $Y(t_0)\neq u$ and $\nabla^2Y(t_0)$ is nonsingular almost surely. It remains to check uniform integrability. For $\chi^2$ fields the weight is $|\nabla^2\sqrt Y|\le C(\|\nabla^2Z\|+\|\nabla Z\|^2/\sqrt u)^N$ on $\{Y(t)>u\}$. For $t$ fields, by the computation above, it equals $|\det(\cos\psi\,\nabla^2Z_0-\sin\psi\,\nabla^2\|D\|)|$, where $\|\nabla^2\|D\|\|\le\|\nabla^2D\|+\|\nabla D\|^2/\|D\|$. It is therefore at most $C(\|\nabla^2Z\|+\|\nabla D\|^2/\|D\|)^N$, whose moment of order $1+\iota$ is bounded in $t$ because $\|D(t)\|^2\sim\chi^2_\nu$ and $\nu>N$. The claims follow by passing to the limit, with Fatou's lemma in the semicontinuous case.
	\end{proof}
	
	\begin{proof}[Proof of Proposition~\ref{prop:palm}(ii)]
		Write $\mathsf m_\varepsilon=\sup\{\|\nabla^2Y(t)-\nabla^2Y(t')\|:t,t'\in\overline{\Ba}(t_0,\varepsilon)\}$, which is finite and tends to $0$ as $\varepsilon\to0$, almost surely under $\P$ and under the regression law at $t_0$. Suppose that $t\neq t'$ are two points of $\mathcal M_u(\varepsilon)$ and let $e=(t'-t)/\|t'-t\|$. Since $\nabla Y(t)=\nabla Y(t')=0$, $\int_0^1\nabla^2Y(t+\varsigma(t'-t))e\,d\varsigma=0$, and hence $\la_{\min}(-\nabla^2Y(t))\le-e^\top\nabla^2Y(t)e\le\mathsf m_\varepsilon$. Thus, if $\#\mathcal M_u(\varepsilon)\ge2$, every point of $\mathcal M_u(\varepsilon)$ has this property, and by \eqref{eq:campbell}, for $\varepsilon\le\varepsilon_1$,
		\begin{equation}\label{eq:pairs}
			\E\big[\#\mathcal M_u(\varepsilon)\one\{\#\mathcal M_u(\varepsilon)\ge2\}\big]\le\int_{\Ba(t_0,\varepsilon)}\rmax(t)\,\P_u^t\big(\la_{\min}(-\nabla^2Y(t))\le\mathsf m_{\varepsilon_1}\big)\,dt .
		\end{equation}
		The indicator of the event on the right is upper semicontinuous at $(t_0,Z)$ for almost every $Z$, so by Lemma~\ref{lem:contin} the integral, divided by $\Leb(\Ba(t_0,\varepsilon))$, has, as $\varepsilon\to0$, a limit superior of at most $\rmax(t_0)\Pu(\la_{\min}(-\nabla^2Y(t_0))\le\mathsf m_{\varepsilon_1})$, which tends to $0$ as $\varepsilon_1\to0$. Hence the left-hand side of \eqref{eq:pairs} is $o(\varepsilon^N)$.
		
		Let now $\Upsilon(t,Z)\in\{0,1\}$ be continuous at $(t_0,Z)$ for almost every $Z$ as in Lemma~\ref{lem:contin}. If $\mathsf n$ is the number of $t\in\mathcal M_u(\varepsilon)$ with $\Upsilon(t,Z)=1$, then $0\le\mathsf n-\one\{\mathsf n\ge1\}\le\#\mathcal M_u(\varepsilon)\one\{\#\mathcal M_u(\varepsilon)\ge2\}$, and therefore, by \eqref{eq:campbell} and Lemma~\ref{lem:contin},
		\[
		\P(\mathsf n\ge1)=\E\,\mathsf n+o(\varepsilon^N)=\Leb(\Ba(t_0,\varepsilon))\big\{\rmax(t_0)\Pu(\Upsilon(t_0,Z)=1)+o(1)\big\}.
		\]
		With $\Upsilon\equiv1$ this gives $\P(\mathcal M_u(\varepsilon)\ne\emptyset)=\Leb(\Ba(t_0,\varepsilon))\{\rmax(t_0)+o(1)\}$ with $\rmax(t_0)>0$, and the ratio converges to $\Pu(\Upsilon(t_0,Z)=1)$. For $\Upsilon=\one\{(Y(t),\vech\nabla^2Y(t))\in\mathcal O\}$ the continuity holds because, under the regression law, $(Y(t_0),\vech\nabla^2Y(t_0))$ has a density: the matrices $H_u$ and $M_u$ contain the nondegenerate Gaussian matrices $\Det$ and $\sum_j\alpha_j\De_j$. This is \eqref{eq:palmlim}, and \eqref{eq:pairs} gives the asymptotic uniqueness.
	\end{proof}
	
	For the cluster extent we assume in addition that $T$ is bounded with $C^2$ boundary, that Assumptions~\ref{ass:basic} and~\ref{ass:smooth} hold on an open neighbourhood $T_1$ of $\overline T$, and that $\Cu(t)$ is the component of $\{Y\ge u\}\cap\overline T$ containing $t$; by Theorem~\ref{thm:local} this convention affects the extent only on an event of small probability.
	
	\begin{proposition}\label{prop:palmcluster}
		In this setting, let $t_0\in T$ and let $s>0$ not be an atom of the law of $S_u(t_0)$ under $\Pu$. Then
		\[
		\lim_{\varepsilon\to0}\P\big(\exists\,t\in\mathcal M_u(\varepsilon):S_u(t)>s\;\big|\;\mathcal M_u(\varepsilon)\neq\emptyset\big)=\Pu\big(S_u(t_0)>s\big).
		\]
	\end{proposition}
	
	\begin{proof}
		By the proof of Proposition~\ref{prop:palm}(ii) it suffices to show that $\Upsilon(t,Z)=\one\{S_u(t)>s\}$ is continuous at $(t_0,Z)$ for almost every $Z$ under the regression law at $t_0$ with $Y(t_0)>u$ and $\nabla^2Y(t_0)\prec0$. By \citep{CHS}, $S_u(t)$ is continuous at $(t_0,Z)$ with respect to convergence of $Y$ in $C^1(\overline T)$ if $Y$ is of class $C^2$ near $\overline T$ and $u$ is a regular value of $Y$ and of $Y|_{\partial T}$; since $s$ is not an atom, this suffices. Consider $t\in T_1\setminus\{t_0\}$. By Assumption~\ref{ass:basic}(ii), under the regression law and given $Z(t_0)$, $(Z(t),\nabla Z(t))$ is Gaussian with a covariance matrix that is bounded and uniformly nonsingular for $t$ in compact sets avoiding $t_0$. Given $Z(t)=z$, the conditional density of $\nabla Y(t)=\nabla Z(t)^\top\nabla g(z)$ is at most $C\|\nabla g(z)\|^{-N}$, so by the coarea formula the density of $(Y(t),\nabla Y(t))$ at points near $(u,0)$ is bounded by integrals of $C\|\nabla g(z)\|^{-N-1}$ over $\{g(z)=\varsigma\}$, with $\varsigma$ near $u$, against Gaussian weights. These are bounded, since on $\{g=\varsigma\}$ the function $\|\nabla g(z)\|^{-1}$ is at most $C(1+\|z\|)$. By Bulinskaya's lemma \citep[Proposition 6.11]{Azais2009}, applied on compact sets avoiding $t_0$, almost surely there is no $t\ne t_0$ with $Y(t)=u$ and $\nabla Y(t)=0$, and near $t_0$ this follows from $Y(t_0)>u$. The same argument in local charts, with the tangential gradient, shows that $u$ is a regular value of $Y|_{\partial T}$.
	\end{proof}
	
	\subsection{The law of a cluster}\label{sec:clusterlaw}
	
	Under $\Pu$ a cluster is weighted by its number of local maxima. In applications each cluster is usually counted once. Let $\mathcal H_u$ be the event that $\Cu(t_0)$ has compact closure in $T$ and that $Y(t_0)=\max_{\Cu(t_0)}Y$, and let $\Q_u^{t_0}(\cdot)=\Pu(\,\cdot\mid\mathcal H_u)$. For a stationary field on $\R^N$ whose bounded clusters almost surely attain their maxima at single points, the highest points of the bounded clusters form a stationary point process, a thinning of the process of local maxima, and by Proposition~\ref{prop:palm}(i) $\Q^{t_0}_u$ is its Palm distribution. The extent then has the law of the extent of a typical bounded cluster, each cluster counted once.
	
	\begin{proposition}\label{prop:cluster}
		Let $\varepsilon_u$ be the peak-conditional probability that $\Cu(t_0)$ does not have compact closure in $T$ or contains a local maximum of $Y$ other than $t_0$. If $\varepsilon_u<1$, then
		\[
		\sup_{\mathcal B}\big|\Q_u^{t_0}(\mathcal B)-\Pu(\mathcal B)\big|=\Pu(\mathcal H_u^c)\le\varepsilon_u,
		\]
		where the supremum is over all events $\mathcal B$, and $\varepsilon_u=O(e^{-cu})$ for $\chi^2$ fields and $\varepsilon_u=O(u^{-\pf})$ for $t$ fields.
	\end{proposition}
	
	\begin{proof}
		If $\Cu(t_0)$ has compact closure and $\mathcal H_u$ fails, then $Y$ attains its maximum over the closure of $\Cu(t_0)$ at some $t_1\neq t_0$ with $Y(t_1)>Y(t_0)>u$; a ball around $t_1$ lies in $\{Y>u\}$, hence in $\Cu(t_0)$, and $t_1$ is a local maximum of $Y$ in $\Cu(t_0)$. So $\Pu(\mathcal H_u^c)\le\varepsilon_u$. For any event $\mathcal B$, $\Pu(\mathcal B)-\Q_u^{t_0}(\mathcal B)=\Pu(\mathcal B\cap\mathcal H_u^c)-\Pu(\mathcal B\cap\mathcal H_u)\Pu(\mathcal H_u^c)/\Pu(\mathcal H_u)$. Both terms lie in $[0,\Pu(\mathcal H_u^c)]$, and $\mathcal B=\mathcal H_u^c$ gives equality. The bounds on $\varepsilon_u$ are Theorem~\ref{thm:local}.
	\end{proof}
	
	Hence all approximations of this paper hold for the law of a cluster counted once, with an additional error $\varepsilon_u$. This error is negligible for $\chi^2$ fields, and for $t$ fields it is of the order $u^{-\pf}$, which does not exceed the order of the error bounds in Theorem~\ref{thm:Ftrue}. 
	
	\emph{The volume identity.} Let the components be stationary on $T=\R^N$, and suppose that the bounded clusters almost surely attain their maxima at single points. If every point of a bounded cluster sends unit mass to the highest point of its cluster, then by stationarity the mean mass sent out of the unit cube equals the mean mass received in it. By Proposition~\ref{prop:palm}(i), extended to unbounded $\Upsilon\ge0$ by monotone convergence, this means that
	\begin{equation}\label{eq:volid}
		\P\big(Y(0)\ge u,\ \mathcal C_u(0)\text{ is bounded}\big)=\rmax(0)\,\E_u^0\big[S_u(0)\,\one_{\mathcal H_u}\big].
	\end{equation}
	The right-hand side is the intensity $\rmax(0)\,\P_u^0(\mathcal H_u)$ of the bounded clusters times their mean extent under $\Q_u^0$. Without the indicator a cluster would be counted once for each of its local maxima.
	
	\section{Proofs}\label{sec:proofs}
	
	\subsection{Proofs for Section~\ref{sec:decomp}}\label{sec:proofs-idea}
	
	\begin{proof}[Proof of Lemma~\ref{lem:chi2dec}]
		Fix $z$ with $\|z\|=x>0$ and let $e=z/x$, so that the first row of $\mathbf R=\mathbf R(z)$ is $e^\top$. Applying $\mathbf R=(R_{ji})$ across the index $i$ to \eqref{eq:slepdec} for $Z_i$ gives the stated decomposition with $\widehat G_j=\sum_iR_{ji}\nabla Z_i(t_0)$, $\widehat\De_j=\sum_iR_{ji}\De_i(t_0)$ and $\widehat X_j^\circ=\sum_iR_{ji}Z_i^\circ$, where $\De_i$ is the Hessian fluctuation of $Z_i$, and with the additional term $\varrho_1(t)^\top\mathbf G^\top e$ in $\widehat X_1$. Given $Z(t_0)=z$, the families $(\nabla Z_i(t_0))_i$, $(\De_i(t_0))_i$ and $(Z_i^\circ)_i$ are independent and consist of i.i.d.\ elements; since $\mathbf R$ is orthogonal and depends only on $z$, the same holds for the rotated families. The regression law given $\mathbf G^\top e=0$ removes the additional term and does not change the law of the other variables.
		
		At a critical point $\nabla^2\sqrt Y=\nabla^2Y/(2x)$, and by \eqref{eq:chainrule} and \eqref{eq:hessrep},
		\[
		\tfrac12\nabla^2Y(t_0)=\mathbf G^\top\mathbf G+\sum_iz_i\nabla^2Z_i(t_0)=\widehat G^\top\widehat G-x^2\La+\Xi_{t_0}[\mathbf G^\top z]+x\widehat\De_1,
		\]
		where $\mathbf G^\top z=x\,\mathbf G^\top e=0$. Hence $-\nabla^2\sqrt Y(t_0)=x\La-\widehat\De_1-x^{-1}\widehat G^\top\widehat G$, which is \eqref{eq:chi2hess} because $x=\sqrt u\,(1+y/u)$. The weight in \eqref{eq:palm} is $(2x)^{-N}|\nabla^2Y(t_0)|=|\nabla^2\sqrt Y(t_0)|=|\La|u^{N/2}\det(H_u)$ on the event $\{H_u\succ0,\ y>0\}$ and $0$ otherwise, a function of $(y,\widehat\De_1,\widehat G)$ only. Under the regression law $x$ has a density proportional to $x^{n-1}e^{-x^2/2}$, and $x^2/2=\frac u2+y+\frac{y^2}{2u}$. This gives \eqref{eq:chi2palm} and the independence. The total mass is finite because $\det(H_u)\one\{H_u\succ0\}\le(1+u^{-1}y+u^{-1/2}\|\Det\|)^N$, and positive because the integrand is positive on an open set.
	\end{proof}
	
	\begin{proof}[Proof of Lemma~\ref{lem:tFpalm}]
		At a critical point the gradients of $\log\|D\|$ and $\log Z_0$ agree, that is,
		\begin{equation}\label{eq:critF}
			\frac{G^\top D(t_0)}{\|D(t_0)\|^2}=\frac{G_0}{z_0}=\gamma .
		\end{equation}
		Differentiating $1/\Tf^2=\|D\|^2/(\nu Z_0^2)$ twice, the terms with first derivatives of $\|D\|^2$ and $Z_0^2$ cancel at a critical point, and with $\|D(t_0)\|^2=u^{-2}\|\alpha\|^2$
		\begin{align*}
			\nabla^2(1/\Tf^2)(t_0)&=\frac1{\nu A}\Big(\nabla^2\|D\|^2-\frac{\|D\|^2}{Z_0^2}\nabla^2Z_0^2\Big)(t_0)\\
			&=\frac2{\nu A}\Big\{G^\top G+\frac1u\sum_j\alpha_j\nabla^2D_j(t_0)-\frac{\|\alpha\|^2}{u^2}\Big(\gamma\gamma^\top+\frac1{z_0}\nabla^2Z_0(t_0)\Big)\Big\}.
		\end{align*}
		Insert \eqref{eq:hessrep}. The terms with $\La$ are $-u^{-2}\|\alpha\|^2\La$ and $+u^{-2}\|\alpha\|^2\La$ and cancel, and the terms with $\Xi_{t_0}$ are $\Xi_{t_0}[G^\top D(t_0)]$ and $-u^{-2}\|\alpha\|^2z_0^{-1}\Xi_{t_0}[G_0]$ and cancel by \eqref{eq:critF}. Moreover \eqref{eq:critF} reads $G^\top\alpha=u^{-1}\|\alpha\|^2\gamma$, so $G=\Gp+u^{-1}\alpha\gamma^\top$ and $G^\top G=W+u^{-2}\|\alpha\|^2\gamma\gamma^\top$, and the terms with $\gamma\gamma^\top$ cancel. This proves \eqref{eq:Mw}.
		
		For the density, note that $\nabla g(z_0,z_D)=\sqrt\nu\,(\|z_D\|^{-1},\,-z_0\|z_D\|^{-3}z_D)$, so at $(z_0,z_D)=(z_0,\alpha/u)$
		\[
		\nabla\Tf(t_0)=\mathbf G^\top\nabla g=-\mathsf d\,\mathbf q,\qquad\mathbf q=\frac{G^\top\alpha}{\|\alpha\|}-\frac{\|\alpha\|}u\,\gamma,\qquad\mathsf d=\frac{\sqrt\nu\,z_0u^2}{\|\alpha\|^2}.
		\]
		Given $Z(t_0)=(z_0,\alpha/u)$ with $z_0>0$, the vector $G^\top\alpha/\|\alpha\|\sim\N(0,\La)$ is independent of $\vartheta_*=(\widehat G,G_0,\De_0,\dots,\De_\nu)$, and $\gamma$ is a function of $G_0$. Hence the conditional law of $\vartheta_*$ given $\mathbf q=0$, in the version continuous in the conditioning value, has density $\phi_\La(u^{-1}\|\alpha\|\gamma)/p_{\mathbf q}(0)$ with respect to its unconditional law, where $p_{\mathbf q}$ is the density of $\mathbf q$, and $p_{\mathbf q}(0)=\mathsf d^N(2\pi)^{-N/2}|\La|^{-1/2}\|\nabla g\|^{-N}$ by Lemma~\ref{lem:gradient}. Moreover $\nabla^2(1/\Tf^2)=-2\Tf^{-3}\nabla^2\Tf$ at a critical point and $\Tf(t_0)=\sqrt\nu\,z_0u/\|\alpha\|$, so $\nabla^2\Tf(t_0)=-\frac{\sqrt\nu\,z_0u^3}{\|\alpha\|^3}M_u$ and $\mathsf d^{-N}|\nabla^2\Tf(t_0)|=(u/\|\alpha\|)^N\det(M_u)$ if $M_u\succ0$. The numerator of \eqref{eq:palm} is therefore
		\[
		(2\pi)^{N/2}|\La|^{1/2}\int_{\{z_0>0,\,\|\alpha\|^2<\nu A\}}\phi_1(z_0)\phi_\nu(z_D)\|z_D\|^{-N}\E\big[\det(M_u)\one\{M_u\succ0\}\phi_\La(u^{-1}\|\alpha\|\gamma)\Upsilon\big]\,dz_0\,dz_D
		\]
		with $\alpha=uz_D$. Substituting $z_D=\alpha/u$ gives \eqref{eq:qw}, and also
		\begin{equation}\label{eq:lamF}
			\rmax(t_0)=u^{-(\nu-N)}(2\pi)^{-(\nu+N)/2}|\La|^{-1/2}\int\pu\,d\mu .
		\end{equation}
		The total mass is finite, since $\int\|\alpha\|^{-N}\one\{\|\alpha\|^2<\nu A\}d\alpha=CA^{(\nu-N)/2}$ for $\nu>N$, and since $\|\alpha\|^2/z_0\le\nu z_0$ on $\{\|\alpha\|^2<\nu A\}$, so that the entries of $M_u$ are bounded by polynomials in $z_0$ and the entries of $\widehat G$ and the fluctuations; and it is positive.
	\end{proof}
	
	\subsection{Localization for \texorpdfstring{$\chi^2$}{chi-square} fields}\label{sec:proofs-local}
	
	\begin{proof}[Proof of Theorem~\ref{thm:local}(i)] (Part (ii) is proved in Appendix~\ref{sec:proofs-Fgeom}.)
		By \eqref{eq:slepdec} applied to the components, $\|\nabla^j(Z(t_0+t)-Z(t_0)\varrho(t))\|\le CK_1$ for $\|t\|\le2R_1$ and $j=0,1,2$, where $K_1$ is the sum of $\|\mathbf G\|$, $\sum_i\|\De_i(t_0)\|$ and the suprema over $\{\|t\|\le2R_1\}$ of $\|Z^\circ\|$ and its first two derivatives. With $x=\|Z(t_0)\|$, $\nabla^2Y=2(\nabla Z^\top\nabla Z+\sum_iZ_i\nabla^2Z_i)$ gives
		\[
		\nabla^2Y(t_0+t)=2x^2\big(\nabla\varrho\nabla\varrho^\top+\varrho\nabla^2\varrho\big)(t)+O(xK_1+K_1^2).
		\]
		Since $\varrho(0)=1$, $\nabla\varrho(0)=0$ and $\nabla^2\varrho(0)=-\La$, we may choose $R_1$ so small that $\nabla\varrho\nabla\varrho^\top+\varrho\nabla^2\varrho\preceq-\frac12\La$ for $\|t\|\le2R_1$. Then $\nabla^2Y\prec0$ there if $K_1\le\iota x$ and $\iota$ is small. By Assumption~\ref{ass:basic}(ii), $|\varrho(t)|<1$ for $t\neq0$, so $|\varrho|\le1-3\iota$ on the annulus $R_1\le\|t\|\le2R_1$ if $\iota$ is small, and there $\sqrt{Y(t_0+t)}\le(1-3\iota)x+CK_1$. Hence $\mathcal L_u\supset\{x\le(1+\iota)\sqrt u,\ K_1\le c\,\iota\sqrt u\}$ for a constant $c$. By Lemma~\ref{lem:chi2dec} the density of the jets under $\Pu$ with respect to $dy$ and Gaussian laws that do not depend on $u$ is bounded by $C(1+y)^{C}(1+K_1)^{C}e^{-y}$, and $K_1$ has a Gaussian tail under the Gaussian laws; hence $\Pu(\mathcal L_u^c)\le\Pu(y>\iota u)+\Pu(K_1>c\,\iota\sqrt u)=O(e^{-cu})$.
		
		On $\mathcal L_u$, $Y$ is strictly concave on $\Ba(t_0,2R_1)$, so $\mathcal D_u=\{t\in\Ba(t_0,2R_1):Y(t)\ge u\}$ is convex, and it is contained in $\Ba(t_0,R_1)$. The connected set $\Cu(t_0)$ cannot cross the sphere $\|t-t_0\|=R_1$, so $\Cu(t_0)\subset\mathcal D_u$, and $\mathcal D_u$ is connected and contains $t_0$, so $\Cu(t_0)=\mathcal D_u$. A strictly concave function has at most one critical point, and along every ray from $t_0$ it is strictly decreasing, which gives the remaining statements.
	\end{proof}
	
	\subsection{Proofs for Section~\ref{sec:rate}}\label{sec:proofs-rate}
	
	\begin{proof}[Proof of Theorem~\ref{thm:peaklimit}]
		(i) The density \eqref{eq:chi2palm} converges pointwise to $e^{-y}$, and for $u\ge1$ it is at most $(1+y)^{n-1+N}(1+\|\Det\|)^Ne^{-y}$, which is integrable. By dominated convergence and Scheff\'e's lemma the normalized densities converge in $L^1$. (ii) As $u\to\infty$, $\pu\to\mathsf p_\infty$ $\mu$-almost everywhere, since $W\succ0$ almost surely for $\nu-1\ge N$. By the bounds following \eqref{eq:lamF}, for $u\ge1$ the densities $\pu$ are dominated by $\phi_1(z_0)\|\alpha\|^{-N}\one\{z_0>0,\|\alpha\|^2<\nu A\}$ times a polynomial in $z_0$ and the norms of $\widehat G$ and the fluctuations, which is $\mu$-integrable. Scheff\'e's lemma gives the convergence. The description of $\Pi_\infty$ follows as in the proof of Theorem~\ref{thm:KR}; the law $\Wish_N(\nu-1,\La)$ of $W$ under $\mu$, tilted by $\det W$, is $\Wish_N(\nu+1,\La)$, and since the law of $\widehat G$ under $\mu$ is invariant under left multiplication by orthogonal matrices and the tilt depends only on $W$, given $W$ the matrix $\widehat G$ has the law of $UW^{1/2}$. Finally $\Pu(\Tf(t_0)>\varsigma u)=\Pu(1-B<\varsigma^{-2})\to\varsigma^{-(\nu-N)}$.
	\end{proof}
	
	\begin{lemma}\label{lem:reltail}
		Let $Y$ be a $\chi^2_n$ field and let Assumptions~\ref{ass:basic} and~\ref{ass:smooth} hold. Let $K\ge1+\|\Det\|+\|\Wt\|^{1/2}$ be a function of $\widehat\De_1$, $\widehat G$ and of variables independent of $(y,\widehat\De_1,\widehat G)$ under $\Pu$ whose law does not depend on $u$, which is unchanged under $\widehat\De_1\mapsto-\widehat\De_1$ and has a Gaussian tail under the reference measure of Lemma~\ref{lem:chi2dec}. Let $\mathsf a_1,\mathsf a_2\in\R$ and
		\[
		V_*=\Vt\Big(1+\mathsf a_1\frac yu+\mathsf a_2\frac{y^{3/2}+yK}{u^{3/2}}\Big).
		\]
		Then, for every $v_*>0$, uniformly in $0\le v\le v_*\sqrt u$,
		\[
		\Pu(V_*>v)=\exp\Big\{-v+\frac{c_{N,n}(v)+\mathsf a_1v^2}u\Big\}\bigg(1+O\Big(\frac{(1+v)^{5/2}}{u^{3/2}}\Big)\bigg),
		\]
		and if $\mathsf a_2=0$ the error term may be replaced by $O((1+v)^3u^{-2})$.
	\end{lemma}
	
	\begin{proof}
		The proof extends the argument for Gaussian fields in \citep{CHS} to the additional variable $\Wt$ and the factor $(1+y/u)^{n-1}$. The events $\{y>\iota u\}$ and $\{K>\iota\sqrt u\}$ have probability $O(e^{-cu})$, which is negligible relative to $e^{-v}$ for $v\le v_*\sqrt u$. Fix the variables other than $y$ with $K\le\iota\sqrt u$. For $0<y\le\iota u$, $H_u$ is uniformly positive definite, $V_*\ge y/2$, and $\partial_y\log V_*\ge y^{-1}-C/u\ge(2y)^{-1}$, so $\partial_yV_*\ge\frac14$. Hence $\{V_*>v\}$ is there the event $\{y>y_v\}$ for a unique $y_v\le2v$, and $\Pu(V_*>v)$ is, up to negligible terms, the ratio of $\E[\one\{K\le\iota\sqrt u\}\mathsf T(y_v)]$ and $\E[\one\{K\le\iota\sqrt u\}\mathsf T(0)]$, where $\E$ refers to the reference measure and
		\[
		\begin{gathered}
			\mathsf T(y)=\int_y^\infty\mathsf D\big(u^{-1/2}\Det,u^{-1}\Wt,u^{-1}\varsigma\big)\,e^{-\varsigma-\varsigma^2/(2u)}\,d\varsigma,\\
			\mathsf D(\mathsf M_1,\mathsf M_2,\mathsf s)=(1+\mathsf s)^{n-1}\det\Big((1+\mathsf s)I_N-\mathsf M_1-\frac{\mathsf M_2}{1+\mathsf s}\Big).
		\end{gathered}
		\]
		
		\emph{Expansion.} Let $\mathsf u_1=\tr\Det$, $\mathsf u_2=\tr(\Det^2)$, $\mathsf u_3=\tr\Wt$ and $\mathsf l=u^{-1/2}(\frac vN-1)$, so $|\mathsf l|\le C$. Let first $\mathsf a_2=0$. Up to terms of higher order,
		\begin{align*}
			\log\det H_u&=-u^{-1/2}\mathsf u_1+u^{-1}\big(Ny-\tfrac12\mathsf u_2-\mathsf u_3\big)+\cdots,\\
			\log\mathsf T(y)&=-y-\tfrac12u^{-1}y^2+\log\det H_u+u^{-1}\big((n-1)y+N+n-2-y\big)+\cdots,\\
			y_v&=v\Big\{1-\frac{\mathsf u_1}{Nu^{1/2}}+\frac1u\Big[\frac{\mathsf u_1^2}{2N^2}-\frac{\mathsf u_2}{2N}-\frac{\mathsf u_3}N+(1-\mathsf a_1)v\Big]+\cdots\Big\},
		\end{align*}
		where the second line uses $\int_0^\infty e^{-\varsigma}\{(N+n-1-y)\varsigma-\frac12\varsigma^2\}d\varsigma=N+n-2-y$. Together, $\log\mathsf T(y_v)=-v+\mathsf l\,\mathsf u_1+\mathsf L+\mathsf R$ with a remainder $\mathsf R$ and
		\[
		\mathsf L=\frac1u\Big[v^2\big(\mathsf a_1-\tfrac32\big)+v\Big(N+n-2+\frac{\mathsf u_2}{2N}-\frac{\mathsf u_1^2}{2N^2}+\frac{\mathsf u_3}N\Big)+N+n-2-\frac{\mathsf u_2}2-\mathsf u_3\Big].
		\]
		To bound $\mathsf R$, put $\mathsf M_1=u^{-1/2}\Det$, $\mathsf M_2=u^{-1}\Wt$, $\mathsf s_1=v/u$, $\mathsf s_2=1/u$ and $y_v=v\mathsf X$. The equation $V_*=v$ defines, by the implicit function theorem, $\mathsf X$ as a smooth function of $(\mathsf M_1,\mathsf M_2,\mathsf s_1)$ near $0$ with $\mathsf X(0)=1$, and
		\[
		\log\mathsf T(y_v)=-v\Big(\mathsf X+\frac{\mathsf s_1\mathsf X^2}2\Big)+\log\mathsf D(\mathsf M_1,\mathsf M_2,\mathsf s_1\mathsf X)+\log\mathsf J(\mathsf M_1,\mathsf M_2,\mathsf s_1\mathsf X,\mathsf s_2),
		\]
		where $\mathsf J(\mathsf M_1,\mathsf M_2,\mathsf s,\mathsf s_2)=\int_0^\infty e^{-\varsigma-\mathsf s\varsigma-\mathsf s_2\varsigma^2/2}\mathsf D(\mathsf M_1,\mathsf M_2,\mathsf s+\mathsf s_2\varsigma)/\mathsf D(\mathsf M_1,\mathsf M_2,\mathsf s)\,d\varsigma$ is smooth near $0$, with right derivatives at $\mathsf s_2=0$. Expand to third degree in $\mathsf M_1$ and to first degree in $(\mathsf M_2,\mathsf s_1,\mathsf s_2)$, keeping the mixed terms that are linear in $\mathsf M_1$ and in $(\mathsf M_2,\mathsf s_1,\mathsf s_2)$. The terms of order $u^{-3/2}$ at fixed $v$ are cubic in $\mathsf M_1$ or linear in $\mathsf M_1$ and in $(\mathsf M_2,\mathsf s_1,\mathsf s_2)$; their sum $\mathsf R_1$ is odd in $\Det$. With $\mathsf R_2=\mathsf R-\mathsf R_1$ and $\mathsf s_0=\mathsf s_1+\mathsf s_2+\|\mathsf M_2\|\le(1+v+K^2)/u$,
		\begin{align*}
			|\mathsf R_1|&\le C(1+v)\{\|\mathsf M_1\|^3+\mathsf s_0\|\mathsf M_1\|\}\le C(1+v)^2K^3u^{-3/2},\\
			|\mathsf R_2|&\le C(1+v)\{\|\mathsf M_1\|^4+\mathsf s_0\|\mathsf M_1\|^2+\mathsf s_0^2\}\le C(1+v)^3K^4u^{-2}.
		\end{align*}
		Since $\|\mathsf M_1\|\le u^{-1/2}K\le\iota$, $\|\mathsf M_2\|\le K^2/u$ and $1+v\le C\sqrt u$, the first bounds also give $|\mathsf R|\le C(1+u^{-1/2}K^2)$. If $\mathsf a_2\ne0$, let $y_v^0$ be the value of $y_v$ for $\mathsf a_2=0$. Since $y_v\le2v$ and $\partial_yV_*\ge\frac14$, $|y_v-y_v^0|\le C(v^{5/2}+v^2K)u^{-3/2}$, and since the derivative of $\log\mathsf T$ is bounded, $|\mathsf R|\le C(1+v)^{5/2}K^4u^{-3/2}$, and again $|\mathsf R|\le C(1+u^{-1/2}K^2)$.
		
		\emph{Integration.} Under the reference measure $\mathsf u_1\sim\N(0,\sigma^2)$ is independent of $\Wt$, $\E\mathsf u_1^2=\sigma^2$, $\E\mathsf u_2=\tau^2$ and $\E\mathsf u_3=N(n-1)$. Collecting terms,
		\[
		\tfrac12\mathsf l^2\sigma^2+\E\mathsf L=\frac{c_{N,n}(v)+\mathsf a_1v^2+\mathsf u_0}u,\qquad\mathsf u_0=N+n-2+\tfrac12(\sigma^2-\tau^2)-N(n-1).
		\]
		Let $\mathsf L^\circ=\mathsf L-\E\mathsf L$, which is even in $\Det$ and at most $C(1+v)K^2/u$ in absolute value, and let $\mathsf r=(1+v)^{5/2}u^{-3/2}$, or $\mathsf r=(1+v)^3u^{-2}$ if $\mathsf a_2=0$. By $|e^{\varsigma}-1-\varsigma|\le\frac12\varsigma^2e^{|\varsigma|}$ with $\varsigma=\mathsf L^\circ+\mathsf R$, by $(\mathsf L^\circ)^2+\mathsf R^2\le C\mathsf rK^8(1+u^{-1/2}K^2)$, and because $\E[\one\{K\le\iota\sqrt u\}K^{12}e^{|\mathsf l\mathsf u_1|+C(1+u^{-1/2}K^2)}]$ is bounded for large $u$,
		\[
		\E\big[\one\{K\le\iota\sqrt u\}e^{\mathsf l\mathsf u_1+\mathsf L^\circ+\mathsf R}\big]=\E e^{\mathsf l\mathsf u_1}+\E\big[e^{\mathsf l\mathsf u_1}\mathsf L^\circ\big]+\E\big[\one\{K\le\iota\sqrt u\}e^{\mathsf l\mathsf u_1}\mathsf R\big]+O(\mathsf r).
		\]
		Here $\E e^{\mathsf l\mathsf u_1}=e^{\mathsf l^2\sigma^2/2}$. Since $\mathsf L^\circ$ is even in $\Det$ with mean zero, $\E[e^{\mathsf l\mathsf u_1}\mathsf L^\circ]=\E[(\cosh(\mathsf l\mathsf u_1)-1)\mathsf L^\circ]=O(\mathsf l^2(1+v)/u)=O((1+v)^3u^{-2})$. The last expectation is $O(\mathsf r)$ by the bounds on $\mathsf R$ if $\mathsf a_2\ne0$. If $\mathsf a_2=0$, this holds for $\mathsf R_2$, and since $\mathsf R_1$ is odd and $K$ even in $\Det$, $e^{\mathsf l\mathsf u_1}$ may be replaced by $\sinh(\mathsf l\mathsf u_1)$ in the term with $\mathsf R_1$, which gives $O(|\mathsf l|(1+v)^2u^{-3/2})=O(\mathsf r)$. Hence $\E[\one\{K\le\iota\sqrt u\}\mathsf T(y_v)]=\exp\{-v+(c_{N,n}(v)+\mathsf a_1v^2+\mathsf u_0)/u\}(1+O(\mathsf r))$. The normalizing constant is the case $v=0$, $y_v=0$, with error $O(u^{-2})$, and the lemma follows by division.
	\end{proof}
	
	\begin{proof}[Proof of Theorem~\ref{thm:chi2rate}]
		The first bound is Lemma~\ref{lem:reltail} with $\mathsf a_1=\mathsf a_2=0$. For $0\le v\le v_*\sqrt u$, $c_{N,n}(v)/u$ and $(1+v)^3e^{-v}$ are bounded, so the absolute error is $O(u^{-2})$. If the coefficient of $v^2$ is not positive and $v>\sqrt u$, then $\Pu(\Vt>v)\le\Pu(\Vt>\sqrt u)$ and the exponential are both $O(e^{-c\sqrt u})$. The last statement follows from \eqref{eq:lin}, since for $v>\sqrt u$ every term is $O(e^{-c\sqrt u})$.
	\end{proof}
	
	\begin{lemma}[Nearly singular Wishart matrices]\label{lem:wishart}
		Let $W\sim\Wish_N(d,\La)$ with $d\ge N$ and let $q\ge0$. There is $C$ such that for all $\varepsilon>0$
		\[
		\E\big[(1+\|W\|)^q\,\one\{\la_{\min}(W)\le\varepsilon(1+\|W\|)\}\big]\le C\varepsilon^{(d-N+1)/2}.
		\]
	\end{lemma}
	
	\begin{proof}
		It suffices to take $\La=I_N$ and $\varepsilon\le\frac12$. The ordered eigenvalues $\la_1>\dots>\la_N>0$ of $W$ have joint density proportional to $\prod_i\la_i^{(d-N-1)/2}e^{-\la_i/2}\prod_{i<j}(\la_i-\la_j)$ \citep[Section 3.2.5]{Muirhead1982}. For $N=1$ the event is contained in $\{\la_1\le2\varepsilon\}$, and the bound is immediate. For $N\ge2$ bound $\la_i-\la_N\le\la_i$ for $i<N$. The integral over $\la_N\le\varepsilon(1+\la_1)$ is at most $C(\varepsilon(1+\la_1))^{(d-N+1)/2}$, because $(d-N-1)/2>-1$, and the remaining integral over $\la_1,\dots,\la_{N-1}$ is finite.
	\end{proof}
	
	In the rest of this subsection and in Appendices~\ref{sec:proofs-Fgeom} and~\ref{sec:proofs-Ftrue} we use whitened coordinates, so that $\La=I_N$; replacing $X(t)$ by $X(t_0+\La^{-1/2}(t-t_0))$ multiplies extents by $|\La|^{1/2}$. In these places and in Appendix~\ref{sec:proofs-EC} we write $\la_W=\la_{\min}(W)$, $\vartheta_1$ for the variables of $\vartheta$ other than $\widehat G$, $\mu_1$ for their base measure, and
	\begin{equation}\label{eq:psibar}
		\bar{\mathsf p}=\phi_1(z_0)\|\alpha\|^{-N}\one\{z_0>0,\,\|\alpha\|^2<\nu A\},\qquad\int\bar{\mathsf p}\,(1+z_0)^q\,dz_0\,d\alpha<\infty\quad(q\ge0).
	\end{equation}
	
	\begin{proof}[Proof of Theorem~\ref{thm:Frate}]
		\emph{Representation.} The density $\pu$ depends on $\widehat G$ only through $W$, which under $\mu$ has the $\Wish_N(\nu-1,I_N)$ density $p_W(M)=c\det(M)^{\beta}e^{-\tr M/2}$ on the cone $\mathrm{Sym}_N^+$ of positive definite matrices, with $\beta=\frac{\nu-N-2}2$. By \eqref{eq:Stexpl}, for $s\ge0$ the event $\{\cSo>s\}$ is $\{\det M_u<\mathsf b_s\}$ with $\mathsf b_s=\omega_N^2(\nu AB)^N/s^2$ ($\mathsf b_0=\infty$), which does not depend on $u$. For $\varsigma\in\R$ let $J(\varsigma)=\varsigma J_1+\varsigma^2J_2$, so $M_u=W+J(1/u)$. Substituting $M=W+J(1/u)$, a translation of the space of symmetric matrices, we get $\Pu(\cSo>s)=\mathsf I_{1/u}(s)/\mathsf I_{1/u}(0)$ with
		\begin{gather*}
			\mathsf I_\varsigma(s)=\int\mu_1(d\vartheta_1)\int_{\mathrm{Sym}_N^+}\mathsf i_\varsigma(M)\,\one\{\det M<\mathsf b_s\}\,\one\{M-J(\varsigma)\succ0\}\,dM,\\
			\mathsf i_\varsigma(M)=\bar{\mathsf p}\,e^{-\varsigma^2\|\alpha\|^2(1+\|\gamma\|^2)/2}\,\det(M)\,p_W(M-J(\varsigma)).
		\end{gather*}
		
		\emph{Truncation.} Let $\mathsf j=\|J_1\|+\|J_2\|$, let $\mathcal R=\{\la_{\min}(M)\ge4(1+\mathsf j)/u\}$, and let $\mathsf I^{\mathcal R}_\varsigma(s)$ be the integral restricted to $\mathcal R$. We show that $\mathsf I_\varsigma(s)=\mathsf I^{\mathcal R}_\varsigma(s)+O(u^{-\pf})$ for $\varsigma\in\{0,1/u\}$, uniformly in $s$. For $\varsigma=1/u$ return to $W=M-J(1/u)$. On $\mathcal R^c$, $\la_W\le5(1+\mathsf j)/u$ and $\det M\le4u^{-1}(1+\mathsf j)(\|W\|+\mathsf j)^{N-1}$, so by Lemma~\ref{lem:wishart} with $d=\nu-1$ the integral over $\mathcal R^c$ is at most
		\[
		C\int\mu_1(d\vartheta_1)\,\bar{\mathsf p}\,\frac{(1+\mathsf j)^{N}}u\Big(\frac{1+\mathsf j}u\Big)^{(\nu-N)/2}=O(u^{-\pf}),
		\]
		since $\mathsf j$ has moments of every order. For $\varsigma=0$ the density $\det(M)p_W(M)$ is that of $\Wish_N(\nu+1,I_N)$ up to a constant, and Lemma~\ref{lem:wishart} with $d=\nu+1$ gives the same bound.
		
		\emph{Expansion.} For $|\varsigma|\le1/u\le1$ and $M\in\mathcal R$, $\|J(\varsigma)\|\le\mathsf j/u\le\frac14\la_{\min}(M)$. Therefore $M-J(\varsigma)\succeq\frac34M$, $\tr J(\varsigma)\le\frac14\tr M$, and $\mathsf i_\varsigma(M)$ is a smooth function of $\varsigma$ with
		\[
		\big|\partial^j_\varsigma\mathsf i_\varsigma(M)\big|\le C\bar{\mathsf j}^{\,j}\big(1+\la_{\min}(M)^{-1}\big)^j\,\bar{\mathsf p}\,\det(M)^{(\nu-N)/2}e^{-3\tr(M)/8},\qquad0\le j\le4,
		\]
		where $\bar{\mathsf j}=1+\mathsf j+\|\alpha\|^2(1+\|\gamma\|^2)$. The density $\det(M)^{(\nu-N)/2}e^{-3\tr(M)/8}$ is, up to scaling, that of a Wishart matrix with $\nu+1$ degrees of freedom, so by Lemma~\ref{lem:wishart} the integral of $\la_{\min}(M)^{-j}$ over $\mathcal R$ with respect to it is $O(1)$, $O(\log u)$ or $O(u^{j-\pf})$ for $j<\pf$, $j=\pf$ and $j>\pf$, uniformly in $\vartheta_1$. The map $(G_0,\De_1,\dots,\De_\nu)\mapsto-(G_0,\De_1,\dots,\De_\nu)$ preserves $\mu_1$, changes the sign of $J_1$ and $\gamma$ and leaves $J_2$, $\mathsf b_s$ and $\mathcal R$ unchanged. Hence $\mathsf I^{\mathcal R}_{-\varsigma}(s)=\mathsf I^{\mathcal R}_\varsigma(s)$, and Taylor's formula of order four, with an improvement for $\pf=4$ proved below, gives
		\[
		\mathsf I^{\mathcal R}_{1/u}(s)=\mathsf I^{\mathcal R}_0(s)+\frac1{2u^2}\,\partial_\varsigma^2\mathsf I^{\mathcal R}_\varsigma(s)\big|_{\varsigma=0}+O(u^{-\min\{4,\pf\}}),
		\]
		and of order two, with an improvement for $\pf=2$, $\mathsf I^{\mathcal R}_{1/u}(s)=\mathsf I^{\mathcal R}_0(s)+O(u^{-\min\{2,\pf\}})$, uniformly in $s$. With $\mathsf I_0(s)/\mathsf I_0(0)=P_\infty(s)$ the latter proves the first claim of the theorem.
		
		\emph{The borderline cases.} The bound for the integral of $\la_{\min}(M)^{-j}$ would give the remainders $O(u^{-2}\log u)$ for $\pf=2$ and $O(u^{-4}\log u)$ for $\pf=4$. In these two cases $\beta=\pf-2$ is $0$ or $2$, so $\det(M-J(\varsigma))^\beta$ is a polynomial in $\varsigma$ and in the entries of $M$, $J_1$ and $J_2$, and on $\mathcal R$
		\[
		\big|\partial^j_\varsigma\mathsf i_\varsigma(M)\big|\le C\bar{\mathsf j}^{\,C}\,\bar{\mathsf p}\,(1+\|M\|)^C\det(M)\,e^{-3\tr(M)/8},\qquad0\le j\le4,
		\]
		without negative powers of $\la_{\min}(M)$. For $\pf=2$, for instance,
		\[
		\mathsf i_\varsigma(M)=c\,\bar{\mathsf p}\,\det(M)\,e^{-\tr(M)/2}\exp\big\{\tfrac12\tr J(\varsigma)-\tfrac12\varsigma^2\|\alpha\|^2(1+\|\gamma\|^2)\big\}.
		\]
		The right-hand side of the bound is integrable, so the remainder is $O(u^{-2})$ for $\pf=2$ and $O(u^{-4})$ for $\pf=4$.
		
		\emph{The coefficient.} Expanding
		\[
		\log\mathsf i_\varsigma(M)=\mathrm{const}-\tfrac12\varsigma^2\|\alpha\|^2(1+\|\gamma\|^2)+\beta\log\det(M-J(\varsigma))-\tfrac12\tr(M-J(\varsigma)),
		\]
		where the constant does not depend on $\varsigma$, gives $\mathsf i_\varsigma(M)=\mathsf i_0(M)\exp(\varsigma\ell_1+\varsigma^2\ell_2+O(\varsigma^3))$, with $\ell_1,\ell_2$ as in \eqref{eq:ell} and $M$ in place of $W$, so $\partial_\varsigma^2\mathsf i_\varsigma(M)|_{\varsigma=0}=\mathsf i_0(M)(2\ell_2+\ell_1^2)$. For $\pf>2$, $|2\ell_2+\ell_1^2|\le C\bar{\mathsf j}^2(1+\la_{\min}(M)^{-1})^2$ is integrable with respect to $\mathsf i_0(M)\,dM\,\mu_1(d\vartheta_1)$, and removing the truncation from the second derivative changes it by $O(u^{2-\pf})$, by Lemma~\ref{lem:wishart}. Under $\mathsf i_0(M)\,dM\,\mu_1(d\vartheta_1)/\mathsf I_0(0)$ the variables have the law $\Pi_\infty$, with $M$ in the role of $W$. Hence $\mathsf I_{1/u}(s)/\mathsf I_0(0)=P_\infty(s)+u^{-2}\E_{\Pi_\infty}[(\ell_2+\frac12\ell_1^2)\one\{\cSi>s\}]+O(u^{-\min\{4,\pf\}})$, and dividing by the same expression for $s=0$ gives the theorem.
	\end{proof}
	
	\subsection{Proofs of Theorems~\ref{thm:chi2geom} and~\ref{thm:chi2true}}\label{sec:proofs-chi2geom}
	
	\begin{proof}[Proof of Theorem~\ref{thm:chi2geom}]
		We use whitened coordinates, $\La=I_N$. Then $\Psi(t_0+t)=\sqrt{Y(t_0+t)}=\|\widehat X(t)\|$, $x=\Psi(t_0)$ and $x-\sqrt u=y/\sqrt u$. Let $j_*$ be the order of differentiability assumed ($2$, $4$ or $5$).
		
		\emph{Setting.} Fix $R_0\in(0,1]$ such that $\overline{\Ba}(t_0,R_0)\subset T$ and $\varrho(t)\ge\frac34$ for $\|t\|\le R_0$, and let
		\[
		K=1+\sum_{j=1}^n\|\widehat\De_j\|+\|\widehat G\|+\sum_{j=1}^n\sum_{i\le j_*}\sup_{\|t\|\le R_0}\|\nabla^i\widehat X_j^\circ(t)\|,
		\]
		and $\mathcal G_u=\{y\le\iota u,\ K\le\iota\sqrt u\}$. By the density bound in the proof of Theorem~\ref{thm:local}(i), $\Pu(\mathcal G_u^c)=O(e^{-cu})$ and $K$ has a Gaussian tail uniformly in $u$. On $\mathcal G_u$ we have $K\le\iota x$. By Lemma~\ref{lem:chi2dec}, for $\|t\|\le R_0$,
		\begin{equation}\label{eq:Xhatbounds}
			\|\widehat X(t)-x\varrho(t)\mathbf e_1\|\le CK,\qquad\|\nabla^i\widehat X(t)\|\le C(x+K)\le Cx\quad(i\le j_*),
		\end{equation}
		so $\|\widehat X\|\ge x/2$. The norm $\mathsf N(z)=\|z\|$ on $\R^n\setminus\{0\}$ satisfies $\|\nabla^l\mathsf N(z)\|\le C\|z\|^{1-l}$, and the chain rule expresses $\nabla^j\Psi(t_0+t)$ as a sum of terms $\nabla^l\mathsf N(\widehat X)[\nabla^{i_1}\widehat X,\dots,\nabla^{i_l}\widehat X]$ with $i_1+\dots+i_l=j$. Hence $\|\nabla^j\Psi\|\le Cx$ on $\overline{\Ba}(t_0,R_0)$ for $j\le j_*$.
		
		By \eqref{eq:chi2hess}, $-\nabla^2\Psi(t_0)=x(I_N-\Det/x-\Wt/x^2)$. Let $L=(\frac{2y}{u+y})^{1/2}(I_N-\Det/x-\Wt/x^2)^{-1/2}$. Since $\frac{y}{u+y}x=y/\sqrt u$, $-L^\top\nabla^2\Psi(t_0)L=2yu^{-1/2}I_N$, and $\ff(\xi)=\sqrt u\,(\Psi(t_0+L\xi)-\sqrt u)/y$ as in \eqref{eq:ff}. On $\mathcal G_u$ we have $\|L\|\le2(y/u)^{1/2}\le2\iota^{1/2}$ and $L=(\frac{2y}{u+y})^{1/2}(I_N+O(K/x))$, since $\|\Wt\|\le K^2\le\iota xK$. In particular $\|L\xi\|\le R_0$ for $\|\xi\|\le2$, and for $3\le j\le j_*$
		\[
		\sup_{\|\xi\|\le2}\|\nabla^j\ff(\xi)\|\le\frac{C\sqrt u}y\Big(\frac yu\Big)^{j/2}x\le C\Big(\frac yu\Big)^{(j-2)/2}.
		\]
		
		(ii) For $j_*=4$, Taylor's formula gives $\ff(\xi)=1-\|\xi\|^2+\mathsf h_3(\xi)+\mathsf h_*(\xi)$ with $\mathsf h_3(\xi)=\frac16\nabla^3\ff(0)[\xi^{\otimes3}]=O((y/u)^{1/2})$ and $\mathsf h_*=O(y/u)$, and $\|\nabla^2(\ff+\|\cdot\|^2)\|\le C(y/u)^{1/2}\le\frac14$ for small $\iota$. By Lemma~\ref{lem:cap}(i) the component of $\{\ff\ge0\}$ containing $0$ is $\cc$, because it cannot leave $\{\|\xi\|<\frac32\}$. Hence $S_u(t_0)/\St_u(t_0)=\Leb(\cc)/\omega_N$, and Lemma~\ref{lem:cap}(ii) gives the claim.
		
		(iii) For $j_*=5$, $\ff(\xi)=1-\|\xi\|^2+\mathsf h_3(\xi)+\mathsf h_4(\xi)+O((y/u)^{3/2})$ with $\mathsf h_4(\xi)=\frac1{24}\nabla^4\ff(0)[\xi^{\otimes4}]$. Let $\zeta\in\R^N$ with $\|\zeta\|\le2$ and consider the curve $\mathbf x(\varsigma)=\widehat X(\varsigma\zeta)$ in $\R^n$. Then $\mathbf x(0)=x\mathbf e_1$, $\mathbf x_1'(0)=0$, $\|\mathbf x'(0)\|\le CK$, and by Lemma~\ref{lem:chi2dec} $\mathbf x_1^{(i)}(0)=x\nabla^i\varrho(0)[\zeta^{\otimes i}]+O(K)$ and $\mathbf x^{(i)}_j(0)=O(K)$ for $j\ge2$, $i\le4$. At $x\mathbf e_1$ and for $\mathbf a,\mathbf b,\mathbf c\in\R^n$, $\nabla\mathsf N[\mathbf a]=\mathbf a_1$, $\nabla^2\mathsf N[\mathbf a,\mathbf b]=x^{-1}(\mathbf a\cdot\mathbf b-\mathbf a_1\mathbf b_1)$, $\nabla^3\mathsf N[\mathbf a,\mathbf b,\mathbf c]=-x^{-2}\{(\mathbf a\cdot\mathbf b)\mathbf c_1+(\mathbf a\cdot\mathbf c)\mathbf b_1+(\mathbf b\cdot\mathbf c)\mathbf a_1-3\mathbf a_1\mathbf b_1\mathbf c_1\}$ and $\|\nabla^4\mathsf N\|\le Cx^{-3}$. Hence, with all derivatives of $\mathbf x$ taken at $0$,
		\begin{align*}
			\nabla^3\Psi(t_0)[\zeta^{\otimes3}]&=\mathbf x_1'''+3\nabla^2\mathsf N[\mathbf x'',\mathbf x']+\nabla^3\mathsf N[\mathbf x',\mathbf x',\mathbf x']=x\nabla^3\varrho(0)[\zeta^{\otimes3}]+O(K),\\
			\nabla^4\Psi(t_0)[\zeta^{\otimes4}]&=\mathbf x_1''''+4\nabla^2\mathsf N[\mathbf x''',\mathbf x']+3\nabla^2\mathsf N[\mathbf x'',\mathbf x'']+6\nabla^3\mathsf N[\mathbf x'',\mathbf x',\mathbf x']+\nabla^4\mathsf N[\mathbf x',\mathbf x',\mathbf x',\mathbf x']\\
			&=x\nabla^4\varrho(0)[\zeta^{\otimes4}]+O(K),
		\end{align*}
		because $\nabla^3\mathsf N[\mathbf x',\mathbf x',\mathbf x']=0$, the terms with $\nabla^2\mathsf N$ are $O(K^2/x)$, $\nabla^3\mathsf N[\mathbf x'',\mathbf x',\mathbf x']=-x^{-2}\|\mathbf x'\|^2\mathbf x_1''=O(K^2/x)$ and $K\le x$. Insert $\zeta=L\xi$. Since $\sqrt u\,x=u+y$, $\frac y{u+y}=\frac yu(1+O(\frac yu))$ and $(y/u)^2\le(y/u)^{3/2}$,
		\begin{align*}
			\mathsf h_3(\xi)^2&=\frac u{36y^2}\Big(\frac{2y}{u+y}\Big)^3\big(x\nabla^3\varrho(0)[\xi^{\otimes3}]+O(K)\big)^2=\frac{2y}{9u}\big(\nabla^3\varrho(0)[\xi^{\otimes3}]\big)^2+O\Big(\frac{y^{3/2}+yK}{u^{3/2}}\Big),\\
			\mathsf h_4(\xi)&=\frac{\sqrt u}{24y}\Big(\frac{2y}{u+y}\Big)^2\big(x\nabla^4\varrho(0)[\xi^{\otimes4}]+O(K)\big)=\frac y{6u}\nabla^4\varrho(0)[\xi^{\otimes4}]+O\Big(\frac{y^{3/2}+yK}{u^{3/2}}\Big).
		\end{align*}
		In whitened coordinates $\varrho=\tilde r$, so Lemma~\ref{lem:cap}(iii) and \eqref{eq:kappa4} give
		\[
		\frac{S_u(t_0)}{\St_u(t_0)}=1+\Big(\frac{N(N+4)}8\cdot\frac{2\bar\varkappa_3^2}9+\frac N2\cdot\frac{\bar\varkappa_4}6\Big)\frac yu+O\Big(\frac{y^{3/2}+yK}{u^{3/2}}\Big),
		\]
		and the coefficient of $y/u$ is $\frac N2\gN$.
		
		(i) Let $j_*=2$. For $0<\varepsilon\le R_0$ let $\mathsf H^\circ(\varepsilon)=\varepsilon^{-\eta}\sup_{\|t\|\le\varepsilon}\|\nabla^2\widehat X^\circ(t)\|$. By Lemma~\ref{lem:slepdec}, the entries of $\nabla^2\widehat X^\circ$ vanish at $0$ and their increments have standard deviations of at most $C\|t-t'\|^\eta$. Hence the standard deviations on $\{\|t\|\le\varepsilon\}$ and, by Dudley's entropy bound, the expected supremum are $O(\varepsilon^\eta)$, and by the Borell--TIS inequality $\mathsf H^\circ(\varepsilon)$ has a Gaussian tail uniformly in $\varepsilon\le R_0$. For $\|t\|\le\varepsilon\le R_0$, on $\mathcal G_u$, \eqref{eq:Xhatbounds} and the H\"older continuity of the second derivatives of $\varrho$, $\varrho_1$ and $\varrho_2$ give
		\[
		\|\widehat X(t)-x\mathbf e_1\|+\|\nabla\widehat X(t)-\nabla\widehat X(0)\|\le Cx\varepsilon,\qquad\|\nabla^2\widehat X(t)-\nabla^2\widehat X(0)\|\le\big(Cx+\mathsf H^\circ(\varepsilon)\big)\varepsilon^\eta,
		\]
		and, since $\nabla^2\Psi(t_0+t)=\nabla\mathsf N(\widehat X)[\nabla^2\widehat X]+\nabla^2\mathsf N(\widehat X)[\nabla\widehat X,\nabla\widehat X]$ and $\nabla^l\mathsf N$ is bounded by $Cx^{1-l}$ and has Lipschitz constant $Cx^{-l}$ on $\{\|z\|\ge x/2\}$, $\|\nabla^2\Psi(t_0+t)-\nabla^2\Psi(t_0)\|\le C(x+\mathsf H^\circ(\varepsilon))\varepsilon^\eta$. Put $R_*=\min\{2\|L\|,R_0\}$, which equals $2\|L\|$ on $\mathcal G_u$ for small $\iota$ and is a function of the jets and hence independent of $\widehat X^\circ$, and replace $\mathcal G_u$ by its intersection with $\{\mathsf H^\circ(R_*)\le\sqrt u\}$, whose complement again has probability $O(e^{-cu})$. Then, for $\|\xi\|\le2$, $\|\nabla^2\ff(\xi)+2I_N\|\le y^{-1}\sqrt u\,\|L\|^2CxR_*^\eta\le C(y/u)^{\eta/2}\le\frac14$ for small $\iota$, and Lemma~\ref{lem:cap}(i) gives (i).
	\end{proof}
	
	\begin{proof}[Proof of Theorem~\ref{thm:chi2true}]
		On $\mathcal G_u$ the ratio $S_u/\St_u$ lies in a compact subinterval of $(0,\infty)$, so the bounds of Theorem~\ref{thm:chi2geom} may be raised to the power $2/N$.
		
		(i), (ii) We have $|V-\Vt|\le C(y/u)^{\eta_*}\Vt$ on $\mathcal G_u$ with $\eta_*=\eta/2$ and $\eta_*=1$, respectively, and claim that this implies $\sup_v|\Pu(V>v)-\Pu(\Vt>v)|=O(u^{-\eta_*})$. Restrict to the event $\mathcal G_u^*=\mathcal G_u\cap\{y\le u^\iota,K\le u^\iota\}$, whose complement has probability $O(u^{-q})$ for every $q$. There $\Vt/2\le y\le2\Vt$, $\partial_y\Vt\ge\frac12$, and only one of $V>v$ and $\Vt>v$ can hold only if $|\Vt-v|\le Cv^{1+\eta_*}u^{-\eta_*}$ and $\frac34v\le\Vt\le\frac54v$. For fixed values of the other variables the density of $\Vt$ on $\mathcal G_u^*$ at a point $\varsigma>0$ is at most $C(1+\varsigma)^{C}(1+K)^{C}e^{-\varsigma/2}$. Hence the probability is at most $Cu^{-\eta_*}v^{1+\eta_*}(1+v)^{C}e^{-3v/8}+O(u^{-\eta_*})=O(u^{-\eta_*})$, uniformly in $v$.
		
		(iii) By Theorem~\ref{thm:chi2geom}(iii), on $\mathcal G_u$ the variable $V$ lies between the two variables $\Vt\{1+\gN yu^{-1}\pm C(y^{3/2}+yK)u^{-3/2}\}$, because the second-order term of the power is $O((y/u)^2)=O((y/u)^{3/2})$. The variable $K$ defined in the proof of Theorem~\ref{thm:chi2geom} is invariant under $\widehat\De_1\mapsto-\widehat\De_1$ and satisfies $K\ge1+\|\Det\|+\|\Wt\|^{1/2}$. By Lemma~\ref{lem:reltail} with $\mathsf a_1=\gN$ the tail functions of both variables satisfy \eqref{eq:chi2tail}, and since $\Pu(\mathcal G_u^c)=O(e^{-cu})$ is negligible relative to $e^{-v}$ for $v\le v_*\sqrt u$, so does that of $V$. For $0\le v\le v_*\sqrt u$, $Q(v)/u$ and $(1+v)^{5/2}e^{-v}$ are bounded, so the absolute error is $O(u^{-3/2})$. Let $v>v_*\sqrt u$. Then $\Pu(V>v)\le\Pu(V>v_*\sqrt u)=O(e^{-c\sqrt u})$. If $a_N\le0$, the exponent of $P^{\rm 2nd}_u(v)$ is at most $-v/2$ for large $u$. If $a_N>0$, it is linear in $v$ with slope $-1+O(u^{-1/2})$ and equals $-v_*\sqrt u+O(1)$ at $v_*\sqrt u$. In both cases $P^{\rm 2nd}_u(v)=O(e^{-c\sqrt u})$.
	\end{proof}
	
	\subsection{Proofs of Theorems~\ref{thm:local}(ii) and~\ref{thm:Fgeom}}\label{sec:proofs-Fgeom}
	
	We use whitened coordinates. Let $j_*$ be the order of smoothness assumed ($2$, $3$ or $4$), fix $R_0\in(0,1]$ with $\overline{\Ba}(t_0,R_0)\subset T$, and let $\Theta^\circ_{\rm res}$ be the sum over the components of the suprema over $\{\|t\|\le R_0\}$ of the derivatives of order at most $j_*$ of their residual fields. By Lemma~\ref{lem:slepdec} the residual fields are independent of $\vartheta$, the law of $\Theta^\circ_{\rm res}$ does not depend on $u$, and it has a Gaussian tail. For $j_*\ge3$ let $\Theta^\circ=\Theta^\circ_{\rm res}$. For $j_*=2$ a variable $\Theta^\circ\ge\Theta^\circ_{\rm res}$ is constructed below; until then we only use that $\Theta^\circ\ge\Theta^\circ_{\rm res}$, that $\Theta^\circ$ is independent of $\vartheta$ for each $u$, and that it has a fixed law with a Gaussian tail. Let $\Theta$ and $K$ be as in Theorem~\ref{thm:Fgeom}, let $\mathsf g=\|\widehat G\|_{\rm F}$, and recall that $\la_W=\la_{\min}(W)\le\mathsf g^2$; then $K=\Theta^2(1+\mathsf g)^2/\la_W\ge\Theta^2\ge1$. In this and the next subsection we write $\bar K=K/u$. Since $\|\alpha\|^2\le\nu z_0^2$, we have $\|\alpha\|\le C\Theta$, $\|\alpha\|\|\gamma\|\le C\|G_0\|\le C\Theta$ and $\|J_1\|+\|J_2\|\le C\Theta^2$.
	
	\emph{Setting.} Suppose that $\bar K\le c_0$ with a small constant $c_0$. Then $\Theta^2/u\le c_0\la_W$, hence $\|M_u-W\|\le C\Theta^2/u\le\frac14\la_W$ and $M_u\succeq\frac34W$. Let
	\[
	L=\frac{(\nu AB)^{1/2}}u\,W^{-1/2}\big(I_N+W^{-1/2}(M_u-W)W^{-1/2}\big)^{-1/2},
	\]
	so that $L^\top M_uL=u^{-2}\nu AB\,I_N$ and
	\begin{equation}\label{eq:Lbound}
		L=\frac{(\nu AB)^{1/2}}u\,W^{-1/2}(I_N+O(\bar K)),\qquad\|L\|\le\frac2u\Big(\frac{\nu AB}{\la_W}\Big)^{1/2}.
	\end{equation}
	Since $\nabla^2(1/\Tf^2)(t_0)=\frac2{\nu A}M_u$ and $u^{-2}-\Tf(t_0)^{-2}=B/u^2$, $L$ is a matrix as in \eqref{eq:ff}. For $\|\xi\|\le2$, $\|L\xi\|\le C\Theta\la_W^{-1/2}/u\le C\bar K\le R_0$, because $\la_W^{-1/2}\le\mathsf g\la_W^{-1}$. Define
	\begin{equation}\label{eq:dq}
		\bar D(\xi)=\frac{u\,D(t_0+L\xi)}{(\nu A)^{1/2}},\qquad\bar Z_0(\xi)=\frac{Z_0(t_0+L\xi)}{z_0},\qquad\text{so that }\ \ff(\xi)=\frac1B\Big(1-\frac{\|\bar D(\xi)\|^2}{\bar Z_0(\xi)^2}\Big),
	\end{equation}
	since $(u/\Tf)^2=u^2\|D\|^2/(\nu Z_0^2)$.
	
	\emph{The variable $\Theta^\circ$ for $j_*=2$.} For $0<\varepsilon\le R_0$ let $\mathsf H^\circ(\varepsilon)$ be the sum of $\varepsilon^{-\eta}\sup_{\|t\|\le\varepsilon}\|\nabla^2X^\circ(t)\|$ over the residual fields $X^\circ$ of the components; it has a Gaussian tail uniformly in $\varepsilon$, as in the proof of Theorem~\ref{thm:chi2geom}(i). The matrix $L$ is defined by the formula above whenever $W\succ0$ and $M_u\succ0$, hence almost surely under $\Pu$. Let $R_*=\min\{2\|L\|,R_0\}$, a function of $\vartheta$ that equals $2\|L\|$ on $\{\bar K\le c_0\}$ for small $c_0$. We need one variable that dominates the whole envelope $\Theta^\circ_{\rm res}+\mathsf H^\circ(R_*)$. This envelope need not be independent of $\vartheta$, because its conditional law given $\vartheta$ may depend on $R_*$. However, the residual fields are independent of $\vartheta$, so by a union bound, for $\varsigma\ge0$,
	\begin{equation}\label{eq:envelope}
		\Pu\big(\Theta^\circ_{\rm res}+\mathsf H^\circ(R_*)>\varsigma\,\big|\,\vartheta\big)\le\P\big(\Theta^\circ_{\rm res}>\tfrac\varsigma2\big)+\sup_{0<\varepsilon\le R_0}\P\big(\mathsf H^\circ(\varepsilon)>\tfrac\varsigma2\big)\le\min\{1,Ce^{-c\varsigma^2}\}.
	\end{equation}
	The conditional quantile transform of the envelope, randomized at atoms on an extended probability space, is uniform on $(0,1)$ given $\vartheta$, hence independent of $\vartheta$. Let $\Theta^\circ$ be the quantile function of the law with tail $\min\{1,Ce^{-c\varsigma^2}\}$ evaluated at this uniform variable. Then $\Theta^\circ\ge\Theta^\circ_{\rm res}+\mathsf H^\circ(R_*)$, $\Theta^\circ$ has a fixed law with a Gaussian tail, and for each $u$ it is independent of $\vartheta$. It need not be independent of $\vartheta$ jointly with the residual fields, and we do not use such a property.
	
	\begin{lemma}\label{lem:dq}
		On $\{\bar K\le c_0\}$ and for $\|\xi\|\le2$, $\|\bar D(\xi)\|\le C$, $\frac12\le\bar Z_0(\xi)\le2$ and
		\[
		\|\nabla^j\bar D(\xi)\|\le CB^{j/2}\bar K^{j-1},\qquad\|\nabla^j\bar Z_0(\xi)\|\le CB^{j/2}\bar K^j,\qquad1\le j\le j_* .
		\]
		Consequently $\|\nabla^j(\|\bar D\|^2)\|\le CB^{j/2}\bar K^{(j-2)_+}$ and $\|\nabla^j(\bar Z_0^{-2})\|\le CB^{j/2}\bar K^j$ for $1\le j\le j_*$, where $\bar K^{(j-2)_+}=1$ for $j\le2$, and $\|\nabla^j\ff\|\le C\bar K^{j-2}$ for $3\le j\le j_*$.
	\end{lemma}
	
	\begin{proof}
		By Lemma~\ref{lem:slepdec}, the derivatives of $D$ of order at most $j_*$ are bounded on $\overline{\Ba}(t_0,R_0)$ by $C(u^{-1}\|\alpha\|+\|G\|+\sum_{j\ge1}\|\De_j\|+\Theta^\circ)\le C(\Theta+\mathsf g)$, since $\|G\|\le\mathsf g+u^{-1}\|\alpha\|\|\gamma\|$, and those of $Z_0$ by $C(z_0+\|G_0\|+\|\De_0\|+\Theta^\circ)\le C\Theta$. By \eqref{eq:Lbound}, for $j\ge2$,
		\[
		\|\nabla^j\bar D\|\le\frac{Cu(\Theta+\mathsf g)\|L\|^j}{z_0}\le\frac{C(\Theta+\mathsf g)\Theta^{j-1}B^{j/2}}{u^{j-1}\la_W^{j/2}}\le CB^{j/2}\Big(\frac{\Theta^2(1+\mathsf g)}{u\la_W}\Big)^{j-1}(1+\mathsf g)^{j-1},
		\]
		where we used $z_0\le\Theta$, $\la_W^{-j/2}\le\mathsf g^{j-2}\la_W^{-(j-1)}$, $\Theta+\mathsf g\le\Theta(1+\mathsf g)$ and $j\le2(j-1)$. For $j=1$, $\nabla\bar D(0)=u(\nu A)^{-1/2}GL$ and $G^\top G=W+u^{-2}\|\alpha\|^2\gamma\gamma^\top\preceq2W$, so $\|\nabla\bar D(0)\|\le C\sqrt B$, and the bound on $\nabla^2\bar D$ extends this to $\|\xi\|\le2$. Similarly, for $j\ge1$, $\|\nabla^j\bar Z_0\|\le C\Theta\|L\|^jz_0^{-1}\le C\Theta^ju^{-j}B^{j/2}\la_W^{-j/2}\le CB^{j/2}(\Theta\mathsf g/(u\la_W))^j$. Since $\|\bar D(0)\|^2=1-B$ and $\bar Z_0(0)=1$, the first claims follow. The bounds for $\|\bar D\|^2$ and $\bar Z_0^{-2}$ follow by the product and chain rules; for $j\ge3$ the largest terms of $\nabla^j\|\bar D\|^2$ are $\nabla^i\bar D\cdot\nabla^{j-i}\bar D$ with $1\le i\le j-1$, of order $B^{j/2}\bar K^{j-2}$, while $\bar D\cdot\nabla^j\bar D=O(B^{j/2}\bar K^{j-1})$. Finally $B\,\nabla^j\ff$ is a combination of products $\nabla^i(\|\bar D\|^2)\nabla^{j-i}(\bar Z_0^{-2})$, which are $O(B^{j/2}\bar K^{j-2})$ for $j\ge3$, and $B^{j/2}\le B$.
	\end{proof}
	
	\begin{proof}[Proof of Theorem~\ref{thm:local}(ii) and of the probability bound in Theorem~\ref{thm:Fgeom}]
		\emph{Probability.} On $\{M_u\succ0\}$, by Weyl's inequality,
		\begin{equation}\label{eq:qwbound}
			\pu\le\bar{\mathsf p}\,\det(M_u)\le C\bar{\mathsf p}\,\Theta^{C}(\la_W+u^{-1})(1+\mathsf g)^{2N-2}.
		\end{equation}
		On $\{\bar K>c_0\}$, $\la_W\le Cu^{-1}\Theta^2(1+\|W\|)$. Integrating first over $\widehat G$, Lemma~\ref{lem:wishart} with $d=\nu-1$ and $\varepsilon=C\Theta^2/u$ gives $\int\pu\one\{\bar K>c_0\}d\mu\le C\int\bar{\mathsf p}\,\Theta^{C}\,u^{-1}(\Theta^2/u)^{(\nu-N)/2}d\mu_1$, where the expectation over $\Theta^\circ$, which is independent of $\vartheta$, is included; this is $O(u^{-\pf})$. Since $\int\pu\,d\mu\to\int\mathsf p_\infty\,d\mu>0$, $\Pu(\bar K>c_0)=O(u^{-\pf})$ for every fixed $c_0>0$.
		
		\emph{Localization.} Let $\mathcal L_u=\{\bar K\le c_0\}$ with $j_*=2$. Only derivatives of order at most two are used here, so for Theorem~\ref{thm:local}(ii) we may take $\Theta^\circ=\Theta^\circ_{\rm res}$ in the definition of $K$, and $\mathcal L_u$ is then determined by the field $Z$. In the product rule for $B\,\nabla^2\ff=-\nabla^2(\|\bar D\|^2\bar Z_0^{-2})$ all terms are $O(B\bar K)$ except $2\nabla\bar D^\top\nabla\bar D\,\bar Z_0^{-2}$, by Lemma~\ref{lem:dq}, and this term varies by $O(B\bar K)$ over $\{\|\xi\|\le2\}$. Hence $\|\nabla^2\ff(\xi)+2I_N\|\le C\bar K\le\frac14$ if $c_0$ is small, and Lemma~\ref{lem:cap}(i) applies. The map $\xi\mapsto t_0+L\xi$ sends $\{\|\xi\|\le c\}$ to $\mathcal E_u^{(c)}(t_0)$, on $\mathcal E_u^{(2)}(t_0)$ we have $Z_0>0$ because $\bar Z_0\ge\frac12$, and $\ff=(1-u^2/\Tf^2)/B$. So the claims of Theorem~\ref{thm:local}(ii) and the statements about $\Cu(t_0)$ on $\mathcal L_u$ are those of Lemma~\ref{lem:cap}(i): a connected subset of $\{\Tf\ge u\}$ containing $t_0$ cannot leave $\mathcal E_u^{(3/2)}(t_0)$, so $\Cu(t_0)$ is the image of $\cc$, and since $\ff$ is strictly concave, $t_0$ is its only critical point in $\mathcal E_u^{(2)}(t_0)$.
	\end{proof}
	
	\begin{proof}[Proof of Theorem~\ref{thm:Fgeom}]
		On $\{\bar K\le c_0\}$, $S_u(t_0)/\St_u(t_0)=\Leb(\cc)/\omega_N$ by the preceding proof. Let $\mathsf h(\xi)=\ff(\xi)-1+\|\xi\|^2$.
		
		(i) \emph{Paths of class $C^3$} ($\eta=1$, $j_*=3$). Let $\mathsf h_3(\xi)=\frac16\nabla^3\ff(0)[\xi^{\otimes3}]=O(\bar K)$. The terms of $B\,\nabla^3\ff$ of order $B\bar K$ are $\nabla\bar D\cdot\nabla^2\bar D\,\bar Z_0^{-2}$ and $\nabla\bar D\cdot\nabla\bar D\,\nabla(\bar Z_0^{-2})$ (symmetrized, with constants); they are differentiable with derivatives $O(B\bar K^2)$. All other terms, in particular $\bar D\cdot\nabla^3\bar D$, are $O(B\bar K^2)$. Hence $\|\nabla^3\ff(\xi)-\nabla^3\ff(0)\|\le C\bar K^2$ and $|\mathsf h-\mathsf h_3|\le C\bar K^2$, and Lemma~\ref{lem:cap}(ii) gives the bound $C\bar K^2$.
		
		\emph{General case} ($0<\eta\le1$ as in Assumption~\ref{ass:smooth}, $j_*=2$). On $\{\bar K\le c_0\}$ we have $R_*=2\|L\|$, and $\|\nabla^2X^\circ(t)\|\le\mathsf H^\circ(R_*)R_*^\eta\le\Theta^\circ R_*^\eta$ for $\|t\|\le R_*$ and each residual field $X^\circ$. Let $\bar D^{(2)}$ and $\bar Z_0^{(2)}$ be the second-order Taylor polynomials of $\bar D$ and $\bar Z_0$ at $0$. As in the proof of Lemma~\ref{lem:dq}, with $\la_W^{-1-\eta/2}\le\mathsf g^\eta\la_W^{-1-\eta}$,
		\[
		\|\bar D-\bar D^{(2)}\|\le\frac{Cu(\Theta+\mathsf g)\|L\|^{2+\eta}}{z_0}\le CB^{1+\eta/2}\bar K^{1+\eta},\qquad|\bar Z_0-\bar Z_0^{(2)}|\le CB^{1+\eta/2}\bar K^{2+\eta}.
		\]
		Let $\ff^{(2)}$ be defined by \eqref{eq:dq} with $\bar D^{(2)}$ and $\bar Z_0^{(2)}$. Then $|\ff-\ff^{(2)}|\le C\bar K^{1+\eta}$. The bounds of Lemma~\ref{lem:dq} hold for $\bar D^{(2)}$ and $\bar Z_0^{(2)}$ and all $j$, and $\ff^{(2)}$ has the same $2$-jet at $0$ as $\ff$; so $\ff^{(2)}(\xi)=1-\|\xi\|^2+\mathsf h_3(\xi)+O(\bar K^2)$ with a homogeneous cubic polynomial $\mathsf h_3=O(\bar K)$. Lemma~\ref{lem:cap}(ii) gives the bound $C(\bar K^2+\bar K^{1+\eta})\le C\bar K^{1+\eta}$.
		
		(ii) Let the paths be of class $C^4$, $j_*=4$, and $\mathsf h_4(\xi)=\frac1{24}\nabla^4\ff(0)[\xi^{\otimes4}]=O(\bar K^2)$. The terms of $B\,\nabla^4\ff$ of order $B\bar K^2$ are products of $\nabla\bar D\cdot\nabla^3\bar D$, $\nabla^2\bar D\cdot\nabla^2\bar D$, $\nabla\bar D\cdot\nabla^2\bar D$ or $\nabla\bar D\cdot\nabla\bar D$ with derivatives of $\bar Z_0^{-2}$ of order at most two, and are differentiable with derivatives $O(B\bar K^3)$; all other terms, in particular $\bar D\cdot\nabla^4\bar D$, are $O(B\bar K^3)$. Hence $|\mathsf h-\mathsf h_3-\mathsf h_4|\le C\bar K^3$, and Lemma~\ref{lem:cap}(iii) gives
		\begin{equation}\label{eq:SFexp}
			\frac{S_u(t_0)}{\St_u(t_0)}=1+\frac{N(N+4)}8\int\mathsf h_3(\theta)^2\,\Unif(d\theta)+\frac N2\int\mathsf h_4(\theta)\,\Unif(d\theta)+O(\bar K^3).
		\end{equation}
		It remains to identify $\mathsf h_3$ to order $\bar K$ and $\mathsf h_4$ to order $\bar K^2$. Put $\zeta=W^{-1/2}\xi$ and write $\bar D_{[j]}$ and $\bar Z_{0,[j]}$ for the Taylor terms of degree $j$ of $\bar D$ and $\bar Z_0$ at $0$, evaluated at $\xi$. By \eqref{eq:Lbound}, $G=\Gp+u^{-1}\alpha\gamma^\top$ and \eqref{eq:p23},
		\begin{gather*}
			\bar D_{[1]}=\sqrt B\,\Gp\zeta+O(\sqrt B\,\bar K),\qquad\bar D_{[2]}=u^{-1}(\nu A)^{1/2}B\,D_{[2]}(\zeta)+O(B\bar K^2),\\
			\bar D_{[3]}=u^{-2}\nu AB^{3/2}\,D_{[3]}(\zeta)+O(B^{3/2}\bar K^3),\\
			\bar Z_{0,[1]}=u^{-1}(\nu AB)^{1/2}\,\gamma\cdot\zeta+O(\sqrt B\,\bar K^2),\qquad\bar Z_{0,[2]}=\tfrac12u^{-2}\nu AB\,z_0^{-1}\zeta^\top\nabla^2Z_0(t_0)\zeta+O(B\bar K^3);
		\end{gather*}
		the terms of $\nabla^2D(t_0)$ and $\nabla^3D(t_0)$ that are proportional to $D(t_0)=u^{-1}\alpha$ or to $G-\Gp$ contribute only to the error terms. Moreover $\bar D(0)=(\nu A)^{-1/2}\alpha$, $\bar Z_0(0)=1$, and $\bar D(0)\cdot\bar D_{[1]}=u(\nu A)^{-1}\alpha\cdot GL\xi=O(\sqrt B\,\bar K)$, since $\alpha^\top\Gp=0$. With $\bar Z_0^{-2}=1-2\bar Z_{0,[1]}+\{3\bar Z_{0,[1]}^2-2\bar Z_{0,[2]}\}+O(B^{3/2}\bar K^3)$, the cubic and quartic terms of $\|\bar D\|^2\bar Z_0^{-2}$ are
		\begin{gather*}
			2\bar D_{[1]}\cdot\bar D_{[2]}-2\bar Z_{0,[1]}\|\bar D_{[1]}\|^2+O(B^{3/2}\bar K^2),\\
			\|\bar D_{[2]}\|^2+2\bar D_{[1]}\cdot\bar D_{[3]}-4\bar Z_{0,[1]}(\bar D_{[1]}\cdot\bar D_{[2]})+\|\bar D_{[1]}\|^2\big\{3\bar Z_{0,[1]}^2-2\bar Z_{0,[2]}\big\}+O(B^2\bar K^3),
		\end{gather*}
		where the omitted terms contain a factor $\bar D(0)\cdot\bar D_{[j]}=O(B^{j/2}\bar K^{(j-1)\vee1})$, or the factor $\|\bar D(0)\|^2$ and the term of degree $3$ or $4$ of $\bar Z_0^{-2}$, and are of the stated order. Comparison with \eqref{eq:c34} shows that they equal $u^{-1}(\nu A)^{1/2}B^{3/2}\mathsf c_3(\zeta)+O(B^{3/2}\bar K^2)$ and $u^{-2}\nu AB^2\mathsf c_4(\zeta)+O(B^2\bar K^3)$, that is,
		\[
		\mathsf h_3(\xi)=-\frac{(\nu AB)^{1/2}}u\,\mathsf c_3(W^{-1/2}\xi)+O(\bar K^2),\qquad\mathsf h_4(\xi)=-\frac{\nu AB}{u^2}\,\mathsf c_4(W^{-1/2}\xi)+O(\bar K^3).
		\]
		Inserting this into \eqref{eq:SFexp} gives (ii) with $\cG$ as in \eqref{eq:cG}. Finally, $|\cG|\le CK^2$: for $\zeta=W^{-1/2}\theta$ one has $\|\Gp\zeta\|=1$ and $\|\zeta\|^2\le1/\la_W$, and $z_0\le\Theta$, $z_0\|\gamma\|=\|G_0\|\le\Theta$ and $\la_W\le\mathsf g^2$ give $z_0|\mathsf c_3(\zeta)|\le C\Theta(\Theta+\mathsf g)/\la_W+C\Theta\la_W^{-1/2}\le CK$, and similarly $z_0^2|\mathsf c_4(\zeta)|\le CK^2$.
	\end{proof}
	
	\subsection{Proofs of Theorem~\ref{thm:Ftrue} and Proposition~\ref{prop:explicit}}\label{sec:proofs-Ftrue}
	
	We continue with the notation of Appendix~\ref{sec:proofs-Fgeom}. Write $\widehat G=\mathsf g\,\bar G$ with $\mathsf g=\|\widehat G\|_{\rm F}$. Under $\mu$, $\bar G$ is uniform on the unit sphere of $\R^{(\nu-1)\times N}$, $\mathsf g$ has a density proportional to $\mathsf g^{n_G-1}e^{-\mathsf g^2/2}$ with $n_G=(\nu-1)N$, and $\mathsf g$ is independent of $\bar G$ and of the other components of $\vartheta$. Let $\vartheta_2$ consist of $\bar G$, the components of $\vartheta$ other than $\widehat G$, and $\Theta^\circ$; for $C^4$ paths, where $\Theta^\circ=\Theta^\circ_{\rm res}$ is a function of the residual fields and these are independent of $\vartheta$, let $\vartheta_2$ also contain the residual fields. In both cases the joint law of $\vartheta$ and the additional variables under $\Pu$ has a density proportional to $\pu$ with respect to the product of $\mu$ and the law of the additional variables, and under this base measure $\mathsf g$ is independent of $\vartheta_2$. For $C^2$ paths the residual fields are not included, because conditioning on them and on $\Theta^\circ$ could change the law of $\mathsf g$. Let $\la_{\bar G}=\la_{\min}(\bar G^\top\bar G)$, so $\la_W=\mathsf g^2\la_{\bar G}$. Since $\{\la_{\bar G}<\varepsilon\}=\{\la_W<\varepsilon\tr W\}$, Lemma~\ref{lem:wishart} with $d=\nu-1$ gives $\P(\la_{\bar G}<\varepsilon)\le C\varepsilon^{(\nu-N)/2}=C\varepsilon^{\pf-1}$. For fixed $\vartheta_2$,
	\[
	K(\mathsf g)=\frac{\Theta^2(1+\mathsf g)^2}{\mathsf g^2\la_{\bar G}}
	\]
	is decreasing in $\mathsf g$, so, with $\bar K(\mathsf g)=K(\mathsf g)/u$, the good set $\{\mathsf g:\bar K(\mathsf g)\le c_0\}$ is a half-line $[\mathsf g_0,\infty)$ or empty. If it is empty, which happens when $\Theta^2/\la_{\bar G}\ge c_0u$, we put $\mathsf g_0=\infty$, and the suprema and integrals over $[\mathsf g_0,\infty)$ below are zero. On the good set $\la_W\ge1/u$, so by \eqref{eq:qwbound} $\mathsf g$ times the density of $\mathsf g$ times $\pu$ is at most
	\begin{equation}\label{eq:Xi}
		\mathsf e(\mathsf g)=C\bar{\mathsf p}\,\Theta^{C}\la_{\bar G}\,\mathsf g^{n_G+2}(1+\mathsf g)^{C}e^{-\mathsf g^2/2}.
	\end{equation}
	
	\begin{lemma}\label{lem:anti}
		Let $0<q\le3$, $c>0$ and $C_1\ge1$, and for $s>0$ and fixed $\vartheta_2$ let $\mathcal Z_s=\{\mathsf g\ge\mathsf g_0:C_1^{-1}s\le\cSo\le C_1s\}$, where $\cSo$ is regarded as a function of $\mathsf g$.
		\begin{enumerate}[label=(\roman*),leftmargin=2em]
			\item $\sup_{s>0}\E_{\vartheta_2}\big[\sup_{\mathsf g\in\mathcal Z_s}\bar K(\mathsf g)^q\,\mathsf e(c\,\mathsf g)\big]=O(u^{-\min\{q,\pf\}})$, where $\E_{\vartheta_2}$ denotes integration over $\vartheta_2$ with respect to its base measure and the supremum over the empty set is zero.
			\item Let $\cS_*>0$ be a random variable that is, for fixed $\vartheta_2$ and on $[\mathsf g_0,\infty)$, a $C^1$ function of $\mathsf g$ with $-C\le\partial_{\log\mathsf g}\log\cS_*\le-\frac N4$ and $|\log\cS_*-\log\cSo|\le C$. Then
			\[
			\sup_{s>0}\Pu\big(|\log\cS_*-\log s|\le C\bar K^q,\ \bar K\le c_0\big)=O(u^{-\min\{q,\pf\}}).
			\]
			The variable $\cS_*=\cSo$ satisfies this condition if $c_0$ is small.
		\end{enumerate}
	\end{lemma}
	
	\begin{proof}
		(i) \emph{Reduction to an integral.} On $[\mathsf g_0,\infty)$ we have $\frac34W\preceq M_u\preceq\frac54W$, so by \eqref{eq:Stexpl} $\cSo$ lies between constant multiples of $(AB)^{N/2}\det(W)^{-1/2}$. Let $\mathsf g\in\mathcal Z_s$ and $\mathsf g\le\varsigma\le2\mathsf g$. Then $\bar K(\mathsf g)\le4\bar K(\varsigma)$, $\mathsf e(c\,\mathsf g)\le C\mathsf e(\frac c2\varsigma)$, and for $\widehat G=\varsigma\bar G$ the variable $(AB)^{N/2}\det(W)^{-1/2}$ lies in $[C_2^{-1}s,C_2s]$ for a constant $C_2$. The supremum in (i) is therefore at most $C$ times the integral of $\bar K(\varsigma)^q\,\mathsf e(\frac c2\varsigma)$ with respect to $d\varsigma/\varsigma$ over the points $\varsigma\ge\mathsf g_0$ with this property. On $[\mathsf g_0,\infty)$, $\bar K^q=u^{-q}\Theta^{2q}(1+\varsigma)^{2q}\la_W^{-q}$ and $\la_W=\varsigma^2\la_{\bar G}\ge1/u$. Moreover, $\varsigma^{n_G-1}e^{-c^2\varsigma^2/8}d\varsigma$ is, up to a constant, the law of the norm of a Gaussian matrix, and under the normalized density $\bar{\mathsf p}$ the variables $A$ and $B\sim\Beta(1,\frac{\nu-N}2)$ are independent, as in the proof of Theorem~\ref{thm:KR}. Hence the expectation in (i) is at most
		\begin{equation}\label{eq:antired}
			Cu^{-q}\,\E\Big[\Theta^{C}(1+\|W\|)^{C}\la_W^{1-q}\,\one\{\la_W\ge\tfrac1u\}\,\one\big\{C_2^{-1}s\le(AB)^{N/2}\det(W)^{-1/2}\le C_2s\big\}\Big],
		\end{equation}
		where $(A,\Theta)$, $B$ and $W$ are independent and $W$ is a constant multiple of a $\Wish_N(\nu-1,I_N)$ matrix.
		
		\emph{Integration over $B$.} The last event in \eqref{eq:antired} means that $B$ lies between constant multiples of $\mathsf z=s^{2/N}\det(W)^{1/N}/A$. Since $B\le1$ and $\P(B\le\varepsilon)\le C\varepsilon$ for $\varepsilon>0$, its conditional probability given the other variables is at most $C\mathsf z\one\{\mathsf z\le C\}$. Let $\la_1\ge\dots\ge\la_N=\la_W$ be the eigenvalues of $W$. As in the proof of Lemma~\ref{lem:wishart}, with $d=\nu-1$ and $\frac{d-N-1}2=\pf-2$, their joint density is at most $\la_N^{\pf-2}e^{-c\la_N}$ times a function of $\la_1,\dots,\la_{N-1}$ whose product with any polynomial is integrable. For fixed $A$, $\Theta$ and $\la_1,\dots,\la_{N-1}$, $\mathsf z$ is a constant multiple of $\la_N^{1/N}$, and it remains to bound
		\[
		\int_{1/u}^\infty\la_N^{\pf-1-q}(1+\la_N)^{C}e^{-c\la_N}\,\mathsf z\,\one\{\mathsf z\le C\}\,d\la_N .
		\]
		Since $\mathsf z\one\{\mathsf z\le C\}\le C$, this is $O(1)$ if $q<\pf$ and $O(u^{q-\pf})$ if $q>\pf$. If $q=\pf$, then $\la_N^{\pf-1-q}d\la_N=N\,d\mathsf z/\mathsf z$, and the integral is at most $C\int_0^Cd\mathsf z=O(1)$. These bounds are uniform in $s$ and in the fixed variables, and multiplication by $u^{-q}$ gives (i).
		
		(ii) Fix $\vartheta_2$ and $s$, and let $\mathsf g_*$ be the smallest $\mathsf g\ge\mathsf g_0$ in the closed set where $|\log\cS_*-\log s|\le C\bar K^q$, if it is not empty. Since $\bar K\le c_0$, $\mathsf g_*\in\mathcal Z_s$ if $C_1$ is large, and $\log\cS_*$ varies by at most a constant over this set. So $\log\mathsf g$ varies by at most a constant, and $K(\mathsf g)\le K(\mathsf g_*)$ there because $K$ is decreasing; hence $|\log\mathsf g-\log\mathsf g_*|\le C\bar K(\mathsf g_*)^q$ on the set. Its mass under the density of $\mathsf g$ times $\pu$ is therefore at most $C\bar K(\mathsf g_*)^q\,\mathsf e(c\,\mathsf g_*)$ for some $c>0$, and (i) applies.
		
		For $\cS_*=\cSo$, $\log\cSo=\mathrm{const}-\frac12\log\det(\mathsf g^2\bar G^\top\bar G+u^{-1}J_1+u^{-2}J_2)$ for fixed $\vartheta_2$, so $\partial_{\log\mathsf g}\log\cSo=-\tr(M_u^{-1}W)=-N+\tr(M_u^{-1}(M_u-W))$, and $\|M_u^{-1}\|\|M_u-W\|\le C\Theta^2/(u\la_W)\le Cc_0$ on $\{\bar K\le c_0\}$.
	\end{proof}
	
	\begin{proof}[Proof of Theorem~\ref{thm:Ftrue}]
		(i) By Theorem~\ref{thm:Fgeom}(i), $|\log\cS-\log\cSo|\le C\bar K^{1+\eta}$ on $\{\bar K\le c_0\}$. Hence $|\Pu(\cS>s)-\Pu(\cSo>s)|\le\Pu(\bar K>c_0)+\Pu(|\log\cSo-\log s|\le C\bar K^{1+\eta},\bar K\le c_0)$, which is $O(u^{-\min\{1+\eta,\pf\}})$ by Theorem~\ref{thm:Fgeom} and Lemma~\ref{lem:anti}(ii). The lemma applies because the two events on the right-hand side are determined by $\vartheta$ and $\Theta^\circ$: $\cSo$ is a function of $\vartheta$, and the residual fields enter only through $\Theta^\circ$.
		
		(ii) Let $\pf>2$. \emph{Step 1.} Since $|u^{-2}\cG|\le C\bar K^2$ on $\{\bar K\le c_0\}$, $1+u^{-2}\cG\ge\frac12$ there if $c_0$ is small. Let $\cS_*=\cSo(1+u^{-2}\cG)$ on $\{\bar K\le c_0\}$ and $\cS_*=\cSo$ on the complement, so that $\cS_*>0$; the complement has probability $O(u^{-\pf})$. By Theorem~\ref{thm:Fgeom}(ii), $|\log\cS-\log\cS_*|\le C\bar K^3$ on $\{\bar K\le c_0\}$. For fixed $\vartheta_2$, $\cG$ is a Laurent polynomial in $\mathsf g$: in \eqref{eq:cG}, $W^{-1/2}=\mathsf g^{-1}(\bar G^\top\bar G)^{-1/2}$, $\Gp W^{-1/2}\theta$ does not depend on $\mathsf g$, and $D_{[2]}$ and $D_{[3]}$ are affine in $\Gp$. The proof of the bound $|\cG|\le CK^2$ applies to each term, so $|\partial^j_{\log\mathsf g}\cG|\le CK^2$ for $j\le2$. Hence, for small $c_0$, $\cS_*$ satisfies the condition of Lemma~\ref{lem:anti}(ii), and as in (i)
		\[
		\sup_s\big|\Pu(\cS>s)-\Pu(\cS_*>s)\big|=O(u^{-\min\{3,\pf\}}).
		\]
		
		\emph{Step 2.} Fix $s>0$ and $\vartheta_2$ with $\mathsf g_0<\infty$. On $[\mathsf g_0,\infty)$ both $\cSo$ and $\cS_*$ are strictly decreasing in $\mathsf g$ and tend to $0$; let $\mathsf g_1$ and $\mathsf g_2$ be the points where they reach the value $s$, or $\mathsf g_0$ if they are smaller than $s$ on the whole half-line. Then $|\log\mathsf g_2-\log\mathsf g_1|\le C\bar K(\mathsf g_1)^2$. If $\bar K(\mathsf g_1)\ge c_0/2$, the interval between $\mathsf g_1$ and $\mathsf g_2$ is contained in $\{\bar K\ge c_0/4\}$ for small $c_0$; the total mass of this set is $O(u^{-\pf})$. Otherwise both values $s$ are attained and, since $\partial_{\log\mathsf g}\log\cSo=-N+O(\bar K)$,
		\[
		\log\mathsf g_2-\log\mathsf g_1=\frac{\cG(\mathsf g_1)}{Nu^2}+O\big(\bar K(\mathsf g_1)^3\big),
		\]
		where $\cG(\mathsf g)$ is $\cG$ as a function of $\mathsf g$. Let $\mathsf k_u(\mathsf g)$ be the density of $\mathsf g$ times $\pu$. By \eqref{eq:Xi} and $\partial_{\log\mathsf g}\log\det M_u=O(1)$, $\mathsf g\,\mathsf k_u$ and its derivative with respect to $\log\mathsf g$ are bounded by functions of the form $\mathsf e$. Therefore $\int_{\mathsf g_1}^{\mathsf g_2}\mathsf k_u\,d\mathsf g=\frac1Nu^{-2}\cG(\mathsf g_1)\,\mathsf g_1\mathsf k_u(\mathsf g_1)+O(\bar K(\mathsf g_1)^3\mathsf e(c\,\mathsf g_1))$, and, since $\cSo=s$ at $\mathsf g_1$, by Lemma~\ref{lem:anti}(i) with $q=3$
		\begin{equation}\label{eq:step2}
			\begin{split}
				\Pu(\cS_*>s)-\Pu(\cSo>s)&=\frac1{Nu^2\int\pu\,d\mu}\,\E_{\vartheta_2}\big[\cG(\mathsf g_1)\,\mathsf g_1\mathsf k_u(\mathsf g_1)\,\one\{\bar K(\mathsf g_1)<\tfrac12c_0\}\big]\\
				&\quad+O(u^{-\min\{3,\pf\}}).
			\end{split}
		\end{equation}
		
		\emph{Step 3.} Let $\mathsf g_s$ be the solution of $\omega_N(\nu AB)^{N/2}\mathsf g^{-N}\det(\bar G^\top\bar G)^{-1/2}=s$, that is, the point where the limit of $\cSo$ as $u\to\infty$ equals $s$. Suppose that $\bar K(\mathsf g_1)<c_0/2$. Since $|\log\det M_u-\log\det W|\le C\bar K$ on $\{\bar K\le c_0\}$ and the limit of $\cSo$ is proportional to $\mathsf g^{-N}$, a comparison at $\mathsf g_1$, where $\cSo=s$, gives $|\log\mathsf g_1-\log\mathsf g_s|\le C\bar K(\mathsf g_1)$. As $\partial_{\log\mathsf g}\log K=-2/(1+\mathsf g)$, it follows that $\bar K\le\frac12c_0e^{Cc_0}\le c_0$ between $\mathsf g_1$ and $\mathsf g_s$ if $c_0$ is small. Hence $\mathsf g_s\ge\mathsf g_0$, the whole interval between $\mathsf g_1$ and $\mathsf g_s$ lies in the good set, and $\cSo$ lies between constant multiples of $s$ on it. Therefore $|\cG(\mathsf g_1)-\cG(\mathsf g_s)|\le CK(\mathsf g_s)^3/u$ by the bound on $\partial_{\log\mathsf g}\cG$, and similarly $|\mathsf g_1\mathsf k_u(\mathsf g_1)-\mathsf g_s\mathsf k_\infty(\mathsf g_s)|\le C\bar K(\mathsf g_s)\,\mathsf e(c\,\mathsf g_s)$; here the factor $\exp\{-\frac{\|\alpha\|^2}{2u^2}(1+\|\gamma\|^2)\}=1+O(\Theta^2/u^2)$ is included, since $K\ge\Theta^2$. By Lemma~\ref{lem:anti}(i), $\mathsf g_1$ and $\mathsf k_u$ may be replaced by $\mathsf g_s$ and $\mathsf k_\infty$ in \eqref{eq:step2}, with an error $O(u^{-\min\{3,\pf\}})$. The expectation in \eqref{eq:step2} is $O(1)$ by Lemma~\ref{lem:anti}(i) with $q=2$, and $\int\pu\,d\mu=(1+O(u^{-2}))\int\mathsf p_\infty\,d\mu$ by the proof of Theorem~\ref{thm:Frate}, so $\int\pu\,d\mu$ may be replaced by $\int\mathsf p_\infty\,d\mu$ with an error $O(u^{-4})$. The indicator may be omitted: on its complement either $\mathsf g_0=\infty$, or $\bar K(\mathsf g_1)\ge c_0/2$ and $\mathsf g_s\le C\mathsf g_1$, so $K(\mathsf g_s)\ge cu$ for a constant $c>0$, that is, $\la_{\bar G}\,\mathsf g_s^2(1+\mathsf g_s)^{-2}\le\varepsilon$ with $\varepsilon=C\Theta^2/u$, and we claim that
		\begin{equation}\label{eq:step3}
			\frac1{u^2}\,\E_{\vartheta_2}\big[\sup\big\{K(\mathsf g)^2\,\mathsf e(c\,\mathsf g):\la_{\bar G}\,\mathsf g^2(1+\mathsf g)^{-2}\le\varepsilon\big\}\big]=O(u^{-\pf}).
		\end{equation}
		The expression in the brackets is at most $\bar{\mathsf p}\,\Theta^{C}\la_{\bar G}^{-1}\sup\mathsf g^{n_G-2}(1+\mathsf g)^{C}e^{-c\,\mathsf g^2}$, and the event $\{\varepsilon>\frac18\}$ is negligible because of the Gaussian-type tail of $\Theta$. For $N=1$, $\la_{\bar G}=1$, $n_G-2=2(\pf-2)$ and $\mathsf g^2\le C\varepsilon$, which gives $O(u^{-2}\varepsilon^{\pf-2})$. For $N\ge2$ we have $n_G\ge4$. The part $\la_{\bar G}\le4\varepsilon$ contributes $\E[\la_{\bar G}^{-1}\one\{\la_{\bar G}\le4\varepsilon\}]\le C\varepsilon^{\pf-2}$. For $\la_{\bar G}>4\varepsilon$ the constraint gives $\mathsf g\le2(\varepsilon/\la_{\bar G})^{1/2}$, and the contribution is at most $C\varepsilon^{(n_G-2)/2}\E[\la_{\bar G}^{-n_G/2}\one\{\la_{\bar G}>4\varepsilon\}]\le C\varepsilon^{\pf-2}$, because $n_G/2=(\nu-1)N/2>(\nu-N)/2=\pf-1$. This proves \eqref{eq:step3}. Moreover, since $\E[\la_{\bar G}^{-1}]<\infty$ for $\pf>2$, the bound for the expression in the brackets, without the constraint on $\mathsf g$, gives
		\begin{equation}\label{eq:step3dom}
			\E_{\vartheta_2}\Big[\sup_{\mathsf g>0}K(\mathsf g)^2\,\mathsf e(c\,\mathsf g)\Big]<\infty .
		\end{equation}
		
		\emph{Step 4.} Let $s>0$. Since $|d\mathsf g_s/ds|=\mathsf g_s/(Ns)$, $\E_{\vartheta_2}[\cG(\mathsf g_s)\,\mathsf g_s\mathsf k_\infty(\mathsf g_s)]/(N\int\mathsf p_\infty\,d\mu)=-s\frac d{ds}\E_{\Pi_\infty}[\cG\one\{\cSi>s\}]=\Gg(s)$, where $\Pi_\infty$ is extended by the law of the residual fields; as $\cG$ is affine in $\nabla^3D_j^\circ(0)$, which are centred and independent of $\vartheta$, these terms may be omitted. The integrand is at most $CK(\mathsf g_s)^2\,\mathsf e(c\,\mathsf g_s)$. Hence $\Gg$ is bounded by \eqref{eq:step3dom}, and since $\mathsf g_s\to\infty$ and the integrand tends to $0$ for fixed $\vartheta_2$ as $s\downarrow0$, dominated convergence gives $\Gg(s)\to0=\Gg(0)$. Together with Step 1, \eqref{eq:step2} and Theorem~\ref{thm:Frate}, whose remainder is $O(u^{-\min\{3,\pf\}})$, $\Pu(\cS>s)=P_\infty(s)+u^{-2}(\Gl(s)+\Gg(s))+O(u^{-\min\{3,\pf\}})$ uniformly in $s>0$. For $s=0$ both sides of \eqref{eq:Ftrue} are trivial, because $\Pu(\cS>0)=P_\infty(0)=1$ and $\Gc(0)=0$.
	\end{proof}
	
	\begin{proof}[Proof of Proposition~\ref{prop:explicit}]
		For isotropic fields $\Xi_{t_0}=0$ and $\E[\Det_{i_1i_2}\Det_{i_3i_4}]=\kappa^{-2}(\delta_{i_1i_2}\delta_{i_3i_4}+\delta_{i_1i_3}\delta_{i_2i_4}+\delta_{i_1i_4}\delta_{i_2i_3})-\delta_{i_1i_2}\delta_{i_3i_4}$, so for symmetric matrices $M$
		\begin{equation}\label{eq:Dmom}
			\begin{split}
				\E[(\tr M\Det)^2]&=(\kappa^{-2}-1)(\tr M)^2+2\kappa^{-2}\tr M^2,\\
				\E\tr\big((M\Det)^2\big)&=(2\kappa^{-2}-1)\tr M^2+\kappa^{-2}(\tr M)^2 .
			\end{split}
		\end{equation}
		Under $\Pi_\infty$ and given $(A,B,W)$, the variables $\alpha/\|\alpha\|$, $U$, $G_0$ and the fluctuations are independent, $\|\alpha\|^2=\nu A(1-B)$, $J_1$ has the law of $\|\alpha\|\Det$, $\E[\|\gamma\|^2]=N/A$ and $\E[J_2]=0$. Inserting this into \eqref{eq:ell} and using \eqref{eq:Dmom} with $M=\frac12I_N-\beta W^{-1}$, for which $\tr M=\frac N2-\beta\mathsf t_1$ and $\tr M^2=\frac N4-\beta\mathsf t_1+\beta^2\mathsf t_2$, and with $M=W^{-1}$ gives $\E_{\Pi_\infty}[\ell_2+\frac12\ell_1^2\mid A,B,W]=\bar\ell(A,B,W)$.
		
		For $\cG$, let $\zeta=W^{-1/2}\theta$. Then $\Gp\zeta$ is a unit vector that is a function of $(\alpha,U,\theta)$, and the $\De_j$ are independent of it. Hence $2\Gp\zeta\cdot D_{[2]}(\zeta)=\sum_j(\Gp\zeta)_j\zeta^\top\De_j\zeta$ has mean zero and variance $\E(\zeta^\top\Det\zeta)^2=(3\kappa^{-2}-1)\|\zeta\|^4$, $\gamma\cdot\zeta$ is independent of it with mean zero and variance $\|\zeta\|^2/A$, and $\E\|D_{[2]}(\zeta)\|^2=\frac\nu4(3\kappa^{-2}-1)\|\zeta\|^4$. Moreover $\varrho_2$ is even and $\varrho_1=-\nabla\tilde r$, so $\nabla^3\varrho_2(0)=0$ and
		\[
		2\Gp\zeta\cdot D_{[3]}(\zeta)=-\tfrac13\nabla^4\tilde r(0)[\zeta,\zeta,\zeta,W\zeta]+\cdots=-\kappa^{-2}\|\zeta\|^2(\zeta^\top W\zeta)+\cdots=-\kappa^{-2}\|\zeta\|^2+\cdots,
		\]
		where the dots stand for the centred residual term. Finally $-z_0^{-1}\zeta^\top\nabla^2Z_0(t_0)\zeta=\|\zeta\|^2$ plus a centred term, by \eqref{eq:hessrep}. Therefore the conditional means of $\mathsf c_3(\zeta)^2$ and $\mathsf c_4(\zeta)$ are
		\[
		(3\kappa^{-2}-1)\|\zeta\|^4+\frac{4\|\zeta\|^2}A\qquad\text{and}\qquad\frac\nu4(3\kappa^{-2}-1)\|\zeta\|^4+(1-\kappa^{-2})\|\zeta\|^2+\frac{3\|\zeta\|^2}A .
		\]
		With $\int\|W^{-1/2}\theta\|^2\,\Unif(d\theta)=\mathsf t_1/N$ and $\int\|W^{-1/2}\theta\|^4\,\Unif(d\theta)=(\mathsf t_1^2+2\mathsf t_2)/(N(N+2))$, \eqref{eq:cG} gives $\E_{\Pi_\infty}[\cG\mid A,B,W]=\bar\cG(A,B,W)$. Since $A$ is independent of $(B,W)$ under $\Pi_\infty$ and $\cSi>s$ if and only if $A>A_s$, with $dA_s/ds=2A_s/(Ns)$, the formulas for $P_\infty$, $sf_\infty$, $\Gl$ and $\Gg$ follow.
	\end{proof}
	
	\subsection{Proof of Lemma~\ref{lem:EC}}\label{sec:proofs-EC}
	
	(i) For $\chi^2$ fields, by Lemma~\ref{lem:chi2dec} and its proof,
	\[
	\rho_N(u)=(2\pi)^{-N/2}|\La|^{1/2}\int_{\sqrt u}^\infty p_{\chi_n}(x)\,x^N\,\E\det\big(I_N-\Det/x-\Wt/x^2\big)\,dx,
	\]
	with $p_{\chi_n}$ the density of $\|Z(t_0)\|$, and $\rmax(t_0)$ is the same integral with the additional indicator that the matrix is positive definite. The indicator changes the expectation by at most $C\E[(1+\|\Det\|+\|\Wt\|)^{2N}\one\{\|\Det\|\ge\frac x2\text{ or }\|\Wt\|\ge\frac{x^2}2\}]\le Ce^{-cx^2}$, while the expectation tends to $1$. For $t$ fields, by \eqref{eq:lamF}, $\rho_N(u)-\rmax(t_0)$ is $u^{-(\nu-N)}(2\pi)^{-(\nu+N)/2}|\La|^{-1/2}$ times the integral of the expression \eqref{eq:qw} with $\one\{M_u\succ0\}$ replaced by $\one\{M_u\not\succ0\}$. In whitened coordinates and with $\mathsf j=\|J_1\|+\|J_2\|$, $M_u\not\succ0$ implies $\la_W\le\mathsf j/u$ and then $|\det M_u|\le Cu^{-1}\mathsf j(\|W\|+\mathsf j)^{N-1}$, so by Lemma~\ref{lem:wishart} with $d=\nu-1$ this integral is $O(u^{-1}\cdot u^{-(\nu-N)/2})=O(u^{-\pf})$.
	
	(ii) For a symmetric matrix $M$ let $\dett(M)=\frac12((\tr M)^2-\tr M^2)$ be the sum of its principal $2\times2$ minors. Expanding the determinant, the terms with an odd number of factors $\Det/x$ have mean zero, so $\E\det(I_N-\Det/x-\Wt/x^2)=1-x^{-2}\{\E\tr\Wt-\E\dett(\Det)\}+O(x^{-4})$. Here $\E\tr\Wt=N(n-1)$ and $\E\dett(\Det)=\frac12(\sigma^2-\tau^2)=-\frac12N(N-1)$ for stationary fields. With $x^2=\varsigma$, integration by parts gives $\int_u^\infty\varsigma^{q}e^{-\varsigma/2}(1+\mathsf v_1/\varsigma+O(\varsigma^{-2}))d\varsigma=2u^{q}e^{-u/2}\{1+(2q+\mathsf v_1)/u+O(u^{-2})\}$. We apply this with $q=\frac{n+N}2-1$, $\mathsf v_1=-N(n-1)-\frac12N(N-1)$ to $\rho_N(u)$ and with $q=\frac n2-1$, $\mathsf v_1=0$ to $\P(\chi^2_n\ge u)$. The ratio is $(2\pi)^{-N/2}|\La|^{1/2}u^{N/2}\{1+(N+\mathsf v_1)/u+O(u^{-2})\}$ with $N+\mathsf v_1=\frac N2(5-2n-N)$ for the first $\mathsf v_1$.
	
	(iii) We use whitened coordinates. Substituting $z_D=\alpha/u$,
	\begin{align*}
		\P(\Tf(t_0)\ge u)&=u^{-\nu}(2\pi)^{-\nu/2}\int\phi_1(z_0)\one\{z_0>0,\|\alpha\|^2\le\nu A\}e^{-\|\alpha\|^2/(2u^2)}dz_0\,d\alpha\\
		&=u^{-\nu}(2\pi)^{-\nu/2}\mathsf v_0\Big\{1-\frac{\bar{\E}\|\alpha\|^2}{2u^2}+O(u^{-4})\Big\},
	\end{align*}
	where $\mathsf v_0$ is the limit of the integral as $u\to\infty$ and $\bar{\E}$ refers to the density proportional to $\phi_1(z_0)\one\{z_0>0,\|\alpha\|^2\le\nu A\}$, under which $A=z_0^2\sim\chi^2_{\nu+1}$ and $\|\alpha\|^2/(\nu A)\sim\Beta(\frac\nu2,1)$ are independent; so $\bar{\E}\|\alpha\|^2=\frac{\nu^2(\nu+1)}{\nu+2}$. On the other hand, as in \eqref{eq:lamF},
	\[
	\rho_N(u)=u^{-(\nu-N)}(2\pi)^{-(\nu+N)/2}\int\bar{\mathsf p}\,e^{-\|\alpha\|^2(1+\|\gamma\|^2)/(2u^2)}\det(W+u^{-1}J_1+u^{-2}J_2)\,d\mu ,
	\]
	where the integrand is a smooth function of $1/u$ with derivatives dominated by integrable functions, and the integral is even in $1/u$ by the symmetry used in the proof of Theorem~\ref{thm:Frate}. Hence it equals $\int\mathsf p_\infty\,d\mu\,\{1+\mathsf v_2u^{-2}+O(u^{-4})\}$ with
	\[
	\mathsf v_2=\E_{\Pi_\infty}\Big[\tr(W^{-1}J_2)+\tfrac12\big((\tr W^{-1}J_1)^2-\tr((W^{-1}J_1)^2)\big)-\tfrac12\|\alpha\|^2(1+\|\gamma\|^2)\Big].
	\]
	For stationary fields $\E[\Det_{i_1i_2}\Det_{i_3i_4}]=\nabla^4\tilde r(0)_{i_1i_2i_3i_4}-\delta_{i_1i_2}\delta_{i_3i_4}$ with a symmetric first term, so $\E[(\tr M\Det)^2-\tr((M\Det)^2)]=\tr M^2-(\tr M)^2=-2\dett(M)$ for symmetric $M$. Since $\E[J_2\mid A,B,W]=0$, $\|\alpha\|^2=\nu A(1-B)$ and $\E[\|\gamma\|^2\mid A,B,W]=N/A$ under $\Pi_\infty$,
	\[
	\mathsf v_2=-\nu\,\E_{\Pi_\infty}\big[(1-B)\big\{A\dett(W^{-1})+\tfrac12A+\tfrac12N\big\}\big].
	\]
	For $W\sim\Wish_N(\nu+1,I_N)$ the principal $2\times2$ minors of $W^{-1}$ are reciprocals of determinants of $\Wish_2(\nu-N+3,I_2)$ matrices, so $\E\dett(W^{-1})=\binom N2/((\nu-N)(\nu-N+1))$. With $\E(1-B)=\frac{\nu-N}{\nu-N+2}$ and $\E A=\nu-N+1$,
	\[
	\mathfrak m=-\tfrac12\bar{\E}\|\alpha\|^2-\mathsf v_2=\frac\nu2\bigg\{\frac{(\nu-N)(\nu+1)+N(N-1)}{\nu-N+2}-\frac{\nu(\nu+1)}{\nu+2}\bigg\}=\frac{\nu N\{(N-3)\nu+2(N-2)\}}{2(\nu+2)(\nu-N+2)} .
	\]
	
	It remains to identify the constant $(2\pi)^{N/2}\mathsf v_0/\int\mathsf p_\infty\,d\mu$. By the formulas for the volume of the ball and for moments of $\chi^2$ laws, $(2\pi)^{-\nu/2}\mathsf v_0=\frac12\nu^{\nu/2}\Gamma(\frac{\nu+1}2)/(\Gamma(\frac12)\Gamma(\frac\nu2+1))$, and with $\E\det W=\Gamma(\nu)/\Gamma(\nu-N)$ for $W\sim\Wish_N(\nu-1,I_N)$ and Legendre's duplication formula, $(2\pi)^{-(\nu+N)/2}\int\mathsf p_\infty\,d\mu=\frac12\pi^{-N/2}\nu^{(\nu-N)/2}\Gamma(\frac{\nu+1}2)/(\Gamma(\frac12)\Gamma(\frac{\nu-N}2+1))$. The quotient is \eqref{eq:ESinf}. \qed
	
	\subsection{Proof of Theorem~\ref{thm:F}}\label{sec:proofs-F}
	
	The proofs for $t$ fields apply, with $\sqrt u$ in place of $u$, $m$ in place of $\nu$ and $mA/k$ in place of $\nu A$, and with the following changes.
	
	\emph{Rice formula and jets.} In Appendix~\ref{sec:rice} a point $e'\in\mathbb S^{k-1}$ is added to the parameters, $Z_0$ is replaced by $e'\cdot Z'$, and $(I_k-e'e'^\top)Z'(t)$ is added to the components of $\Phi$. A zero with $e'\cdot Z'>0$ then has $e'=Z'/\|Z'\|$, and $|\det\Phi'|$ has the additional factor $\|Z'\|^{k-1}$, which together with $de'$ and $d\|Z'\|$ gives $dz'$; the remaining factor is computed as for $t$ fields, because $\log F=2\log\|Z'\|-2\log\|D\|+\mathrm{const}$. In the proof of Lemma~\ref{lem:contin} the additional term $\|\nabla Z'\|^2/\|Z'\|$ is bounded by $C\|\nabla Z'\|^2/\|D\|$ on $\{F>u\}$. At a critical point the gradients of $\log\|D\|^2$ and $\log\|Z'\|^2$ agree, which gives $G=\Gp+u^{-1/2}\alpha\gamma^\top$, and differentiating $1/F$ twice gives \eqref{eq:MF}. As in the proof of Lemma~\ref{lem:tFpalm}, under $\Pu$ the variables $(z',\alpha,\widehat G,G',(\De_j),(\De'_i))$ have density proportional to
	\begin{equation}\label{eq:qwF}
		\phi_k(z')\,\|\alpha\|^{-N}\one\{\|\alpha\|^2<\tfrac mkA\}\,\exp\Big\{-\frac{\|\alpha\|^2}{2u}\big(1+\gamma^\top\La^{-1}\gamma\big)\Big\}\det(M_u)\,\one\{M_u\succ0\}
	\end{equation}
	with respect to the product of Lebesgue measure in $(z',\alpha)$ and of the unconditional Gaussian laws of the other variables. Polar coordinates in $z'$ and $\alpha$ give (ii).
	
	\emph{Law error.} In Appendix~\ref{sec:proofs-rate} the numerator enters only through $\|\alpha\|^2\le mA/k$, through $\sqrt A\,\|\gamma\|\le\|G'\|$ and through the symmetry under $(G',(\De_j))\mapsto-(G',(\De_j))$, which changes the sign of $J_1$ and $\gamma$ and leaves $J_2$ and $W$ unchanged. The proof of Theorem~\ref{thm:Frate} with $\varsigma=u^{-1/2}$, $\beta=\frac{m-N-2}2$ and \eqref{eq:qwF} gives the last claim of (iii), and for $m\ge N+3$ an expansion of $\Pu(\cSo>s)$ with a bounded coefficient of $u^{-1}$ and the remainder $O(u^{-\min\{4,\pf\}/2})$.
	
	\emph{Geometric error.} Let $K$ be defined as in Theorem~\ref{thm:Fgeom} with $\Theta=1+\sqrt A+\|G'\|+\sum_j\|\De_j\|+\sum_i\|\De'_i\|+\Theta^\circ$, where $\Theta^\circ$ is constructed from all $k+m$ residual fields, and let $\bar K=K/\sqrt u$. Since $\|\alpha\|^2\le mA/k$ and $\sqrt A\,\|\gamma\|\le\|G'\|$, \eqref{eq:MF} again gives $\|J_1\|+\|J_2\|\le C\Theta^2$. On $\{\bar K\le c_0\}$ choose $L$ as in Appendix~\ref{sec:proofs-Fgeom}, now with $L^\top M_uL=\frac{mAB}{ku}I_N$, and replace \eqref{eq:dq} by
	\[
	\bar D(\xi)=\frac{\sqrt u\,D(t_0+L\xi)}{(mA/k)^{1/2}},\qquad\bar Z'(\xi)=\frac{Z'(t_0+L\xi)}{\sqrt A},\qquad\ff(\xi)=\frac1B\Big(1-\frac{\|\bar D(\xi)\|^2}{\|\bar Z'(\xi)\|^2}\Big).
	\]
	The first two estimates in the proof of Lemma~\ref{lem:dq} apply to each component of $\bar D$ and $\bar Z'$. In particular $\|\bar Z'(\xi)-\bar Z'(0)\|\le C\sqrt B\,\bar K$ for $\|\xi\|\le2$, and since $\|\bar Z'(0)\|=1$, $\frac12\le\|\bar Z'(\xi)\|\le2$ if $c_0$ is small. Hence the bounds of Lemma~\ref{lem:dq} for $\bar Z_0^{-2}$ hold for $\|\bar Z'\|^{-2}$, and the proofs of Theorems~\ref{thm:local}(ii) and~\ref{thm:Fgeom} apply; $\cG$ has the form \eqref{eq:cG}, with $\mathsf c_3$ and $\mathsf c_4$ computed from the Taylor terms of $\|\bar Z'\|^{-2}$ instead of those of $\bar Z_0^{-2}$.
	
	\emph{Distributional error.} In Appendix~\ref{sec:proofs-Ftrue} the variables $z'$, $G'$, $\De'_i$ and $\Theta^\circ$ belong to $\vartheta_2$, and $\cG$ is again a Laurent polynomial in $\mathsf g=\|\widehat G\|_{\rm F}$, which is independent of $\vartheta_2$ under the base measure. Lemma~\ref{lem:anti} holds with $\sqrt u$ in place of $u$, because $\Theta$ is independent of $B\sim\Beta(1,\frac{m-N}2)$ under the base measure. The proof of Theorem~\ref{thm:Ftrue}, with $\cS_*=\cSo(1+u^{-1}\cG)$ on $\{\bar K\le c_0\}$, then gives (iii) and (iv). \qed

	\section*{Acknowledgments}
	The author was supported by NSF Grant DMS-2220523 and by the Simons Grant (Award ID: 854127).

\end{document}